\documentclass[reqno]{amsart}

\usepackage[T1]{fontenc}
\usepackage[type1,tt=false]{libertine}
\usepackage[margin=1.2in]{geometry}
\usepackage{amsthm,amsmath,amsfonts,amssymb,mathtools}
\usepackage[dvipsnames]{xcolor}
\usepackage{bookmark}
\usepackage[varbb]{newpxmath}
\let\savedbigtimes\bigtimes
\let\bigtimes\relax
\usepackage{mathabx}
\let\bigtimes\savedbigtimes
\usepackage{mathrsfs}
\usepackage{anyfontsize}
\usepackage{tikz}
\usetikzlibrary{arrows.meta,patterns,calc,positioning}

\allowdisplaybreaks[1]
\hypersetup{colorlinks=true,linkcolor=NavyBlue,citecolor=OliveGreen,urlcolor=black,
 pdftitle={The sharp integrability threshold for the three-dimensional viscous primitive equations. Part I: Non-uniqueness of Leray-Hopf weak solutions},
 pdfauthor={Jinkai Li, Lintao Liu, Edriss S. Titi, Dong Wang},bookmarksnumbered=true,bookmarksopen=true,bookmarksdepth=2}
\newtheorem{theorem}{Theorem}[section]
\newtheorem{lemma}[theorem]{Lemma}
\newtheorem{proposition}[theorem]{Proposition}
\newtheorem{corollary}[theorem]{Corollary}
\theoremstyle{remark}
\newtheorem*{remark}{Remark}
\theoremstyle{definition}
\newtheorem*{definition}{Definition}
\numberwithin{equation}{section}
\newcommand{\Prh}{\mathbb P}
\makeatletter
\renewcommand{\subsubsection}{\@startsection{subsubsection}{3}
  \z@{.8\linespacing\@plus.7\linespacing}{-.5em}{\normalfont\bfseries}}
\makeatother

\title[The primitive equations. Part I: Non-uniqueness]
{The sharp integrability threshold for the three-dimensional\\
viscous primitive equations. Part I: Non-uniqueness\\
of Leray--Hopf weak solutions}

\author[J. Li]{Jinkai~Li}
\address[Jinkai~Li]{South China Research Center for Applied Mathematics and Interdisciplinary Studies, School of Mathematical Sciences,
South China Normal University, Guangzhou 510631, China}
\email{jklimath@gmail.com; jklimath@m.scnu.edu.cn}

\author[L. Liu]{Lintao~Liu}
\address[Lintao~Liu]{The Institute of Mathematical Sciences, The Chinese University of Hong Kong, Hong Kong}
\email{ltliu@math.cuhk.edu.hk}

\author[E. S. Titi]{Edriss S.~Titi}
\address[Edriss S.~Titi]{Department of Mathematics, Texas A$\&$M University, College Station, TX 77843, USA.
Department of Applied Mathematics and Theoretical Physics, University of Cambridge,
Cambridge CB3 0WA, UK. Department of Computer Science and Applied Mathematics,
Weizmann Institute of Science, Rehovot 76100, Israel.}
\email{titi@math.tamu.edu; Edriss.Titi@maths.cam.ac.uk}

\author[D. Wang]{Dong~Wang}
\address[Dong~Wang]{South China Research Center for Applied Mathematics and Interdisciplinary Studies, School of Mathematical Sciences,
South China Normal University, Guangzhou 510631, China}
\email{WDongter@m.scnu.edu.cn}
\date{}

\begin{document}

\begin{abstract}
For the unforced three-dimensional viscous primitive equations in a
horizontally periodic channel with impermeable, stress-free walls,
two initial horizontal velocities are constructed, each giving rise
to a continuum and thus nonuniqueness of Leray--Hopf weak solutions.
In Part~\ref{part:s}, high-frequency vertical oscillations
throughout the depth yield nonuniqueness in $L^p$ for $2\leqslant p<4$ and in
$L_H^pL_z^q$ for $1\leqslant p<4$, $1\leqslant q\leqslant\infty$, and the full velocity is strongly continuous up to $t=0$ in all these spaces.
Its initial value can be made arbitrarily small in $L^3$ and then
determines a unique global Leray--Hopf weak solution of the Navier--Stokes
equations in the same channel with the same viscosity. In Part~\ref{part:e}, oscillations
concentrated in layers near both walls yield nonuniqueness in $L_H^pL_z^q$ for $2/p+1/q>1$
and at $(p,q)=(\infty,1)$, and the horizontal velocity is strongly continuous
up to $t=0$ in the former range while at the endpoint it remains bounded in
$L_H^\infty L_z^1$ near $t=0$ but does not have a strong initial trace.

Under the scaling $u(t,x)\mapsto\lambda u(\lambda^2t,\lambda x)$,
$L_H^pL_z^q$ is subcritical, critical or supercritical according as
$2/p+1/q<1$, $2/p+1/q=1$ or $2/p+1/q>1$. The sharp thresholds
of integrability on the initial data in either $L^p$ or mixed-norm
space $L^p_HL^q_z$ as shown in Figure~\ref{fig:range} are obtained
by combining these nonuniqueness results with the uniqueness theorem
of Li, Liu, Titi and Wang in the companion paper~\cite{LLTW3}, to be
posted in the next few days, which states that the uniqueness of
Leray--Hopf weak solutions to the three dimensional primitive equations
holds for all compatible initial horizontal velocities in
$L^2\cap L^p_HL^q_z$ with $4\leqslant p<\infty$, $q>1$ and $2/p+1/q=1$;
in particular, the sharp threshold of integrability on the initial
datum in $L^p$ is $p=4$ rather than the scaling-critical number $3$.
\end{abstract}

\maketitle

\pdfbookmark[1]{Contents}{contents}
\begingroup
\small
\setlength{\baselineskip}{11.5pt}
\makeatletter
\def\l@section{\@tocline{1}{1.5pt}{1pc}{}{}}
\def\l@subsection{\@tocline{2}{0pt}{3pc}{4pc}{}}
\makeatother
\tableofcontents
\par\removelastskip
\endgroup
\section{Introduction}\label{sec:intro}

\subsection{The equations}

This paper concerns the nonuniqueness of Leray--Hopf weak solutions
to the three-dimensional viscous primitive equations. In the hydrostatic
approximation, the unforced motion of an incompressible fluid in a
channel with impermeable, stress-free walls is governed by
\begin{equation}\label{eq:pe}
 \left\{
 \begin{aligned}
 &\partial_tu+(u\cdot\nabla_H)u+w\partial_z u
       -\nu\Delta u+\nabla_H p_{\mathrm s}=0,\\
 &\partial_z p_{\mathrm s}=0,\qquad
             \operatorname{div}_H u+\partial_z w=0,\\
 &\partial_z u=0,\qquad w=0 \qquad\text{at }z=\pm1,\\
 &u|_{t=0}=U_0 .
 \end{aligned}
 \right.
\end{equation}
Here $u\in\mathbb R^2$ and $w$ denote the horizontal and vertical
velocities, respectively, and $p_{\mathrm s}$ is the surface pressure,
normalized to have zero horizontal mean. The constant $\nu>0$ is the
viscosity and $U_0$ is the prescribed initial horizontal velocity.

For simplicity, we work in the cube $(-1,1)^3$ with period $2$ in
each horizontal direction. Write
\[
 \Omega_H=(\mathbb R/2\mathbb Z)^2,\qquad
 \Omega=\Omega_H\times(-1,1),\qquad x=(x_H,z),\quad x_H=(x_1,x_2).
\]

Put $\nabla_H=(\partial_1,\partial_2)$, $\Delta_H=\partial_1^2+\partial_2^2$,
$\nabla=(\nabla_H,\partial_z)$ and $\Delta=\Delta_H+\partial_z^2$.
Let
\[
 \bar f(x_H)=\frac12\int_{-1}^1 f(x_H,z)\,dz,
 \qquad
 \mathcal H=\{u\in L^2(\Omega;\mathbb R^2):\operatorname{div}_H\bar u=0\}.
\]
A horizontal field is compatible if its vertical mean is divergence free.
Indeed, the boundary conditions and incompressibility give
\[
 2\operatorname{div}_H\bar u
 =-\int_{-1}^1\partial_z w\,dz
 =w|_{z=-1}-w|_{z=1}=0 .
\]
Conversely, for $u\in H^1\cap\mathcal H$, integration from either wall gives
\begin{equation}\label{eq:diagnostic}
 w[u](x_H,z)
 =-\int_{-1}^z\operatorname{div}_H u(x_H,z')\,dz'
 =\int_z^1\operatorname{div}_H u(x_H,z')\,dz'.
\end{equation}
For $u\in\mathcal H$, \eqref{eq:diagnostic} holds in distributions.
For $1\leqslant p,q\leqslant\infty$ put
\[
 \|f\|_{L_H^pL_z^q}=\big\|\,\|f(x_H,\cdot)\|_{q,z}\,\big\|_{p,H}.
\]
The subscripts $z$ and $H$ indicate the variables of integration. The norm
$\|\cdot\|_p$ refers to $\Omega$ for fields in the channel and to
$\Omega_H$ for functions of $x_H$ alone. The symbol $\sim$ denotes
two-sided bounds up to positive constants, $(\cdot,\cdot)$ the $L^2$
inner product and $C_w$ weak continuity. A bar denotes the vertical
mean and a superscript $*$ complex conjugation. The divergence acts
on the first index of $(u\otimes v)_{ki}=u_kv_i$.
For $u\in H^1\cap\mathcal H$, Cauchy--Schwarz in \eqref{eq:diagnostic}
and Parseval in $x_H$ yield
\[
 \|w[u]\|_2\leqslant2\|\operatorname{div}_Hu\|_2
              \leqslant2\|\nabla_Hu\|_2 .
\]

The Leray--Hopf weak solutions considered in this paper are defined as:

\begin{definition}
Let $U_0\in\mathcal H$ and $S>0$. A Leray--Hopf weak solution of
\eqref{eq:pe} on $[0,S]$ with initial velocity $U_0$ is a horizontal
velocity field
\[
 u\in C_w([0,S];\mathcal H)\cap L^2(0,S;H^1(\Omega)),\qquad u(0)=U_0,
\]
satisfying the weak formulation
\begin{equation}\label{eq:weak}
 \int_0^S\!\big[-(u,\partial_t\varphi)+\nu(\nabla u,\nabla\varphi)
      -(u\otimes u,\nabla_H\varphi)
      -(w[u]u,\partial_z\varphi)\big]\,dt
      =(U_0,\varphi(0))
\end{equation}
for every smooth horizontally periodic test field $\varphi$
satisfying $\operatorname{div}_H\bar\varphi=0$ and $\varphi(S)=0$,
and the energy inequality \cite{Leray,HopfW}
\begin{equation}\label{eq:energy}
 \tfrac12\|u(t)\|_2^2+\nu\int_s^t\|\nabla u(\tau)\|_2^2\,d\tau
          \leqslant\tfrac12\|u(s)\|_2^2
\end{equation}
for $s=0$, for almost every $s\in(0,S)$ and for all
$t\in[s,S]$. A solution is global if this holds on every finite
interval.
\end{definition}

The change of variables
\begin{equation}\label{eq:units}
 t'=\nu t,\qquad (u',w')(t',x)=\nu^{-1}(u,w)(t,x),\qquad
 p'_{\mathrm s}(t',x)=\nu^{-2}p_{\mathrm s}(t,x)
\end{equation}
reduces \eqref{eq:pe} to unit viscosity on the same channel.
Indeed, $w[u']=\nu^{-1}w[u]$ at corresponding times. For
$\varphi'(t',x)=\varphi(t,x)$ each term of \eqref{eq:weak} acquires
the factor $\nu^{-1}$, while
\[
 \tfrac12\|u'(t')\|_2^2+\int_{\nu s}^{\nu t}\|\nabla u'(\tau)\|_2^2\,d\tau
 =\nu^{-2}\left(\tfrac12\|u(t)\|_2^2
   +\nu\int_s^t\|\nabla u(\tau)\|_2^2\,d\tau\right).
\]
Henceforth $\nu=1$. For either construction the initial value and
solution at viscosity $\nu>0$ are $\nu U_0$ and $\nu u(\nu t,x)$.

Let $e^{t\Delta}$ denote the heat semigroup with Neumann conditions
at the walls and set
$\Prh f=f-\nabla_H\Delta_H^{-1}\operatorname{div}_H\bar f$,
where $\Delta_H^{-1}$ vanishes on constants.

\begin{remark}[Rectangular channels]
The results hold for arbitrary fixed horizontal periods and depth.
A translation and a common dilation put the walls at $z=\pm1$.
In Part~\ref{part:s} the horizontal period lattice and its dual
determine the periodization and the Fourier sums, respectively.
In Part~\ref{part:e} the outermost horizontal scale is $N^{-2}$
times the shorter period, where $N$ is the large integer in
\eqref{data}. Planar interpolation, restriction of the pressure
multiplier to the dual lattice and periodization of the heat kernel
give the same estimates here and in \cite{LLTW3}, with constants
depending on the fixed channel.
\end{remark}

\subsection{The range of exponents}

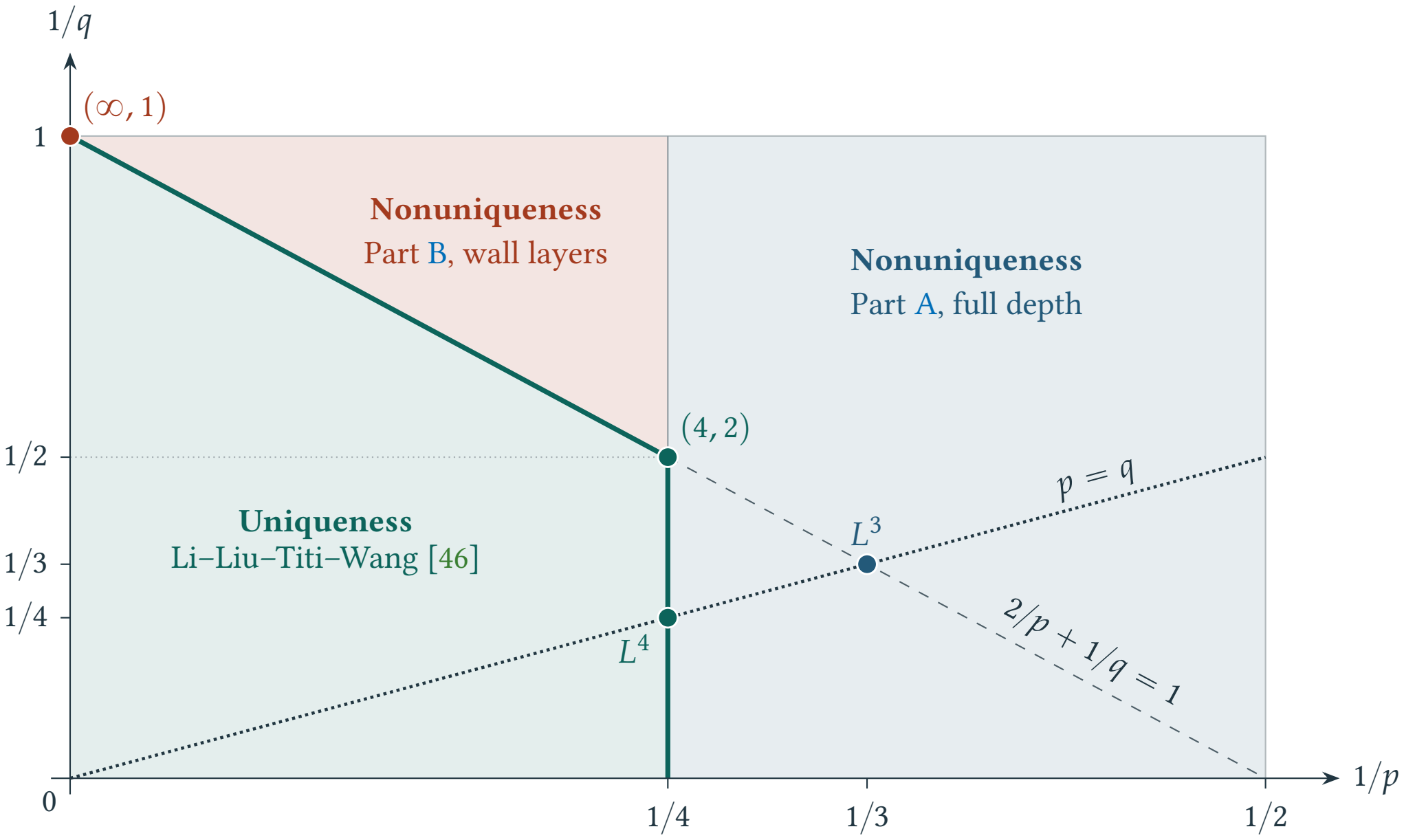
\begin{figure}[!ht]
\centering
\begingroup
\definecolor{ink}{HTML}{213641}
\definecolor{depth}{HTML}{235979}
\definecolor{wall}{HTML}{A33A1E}
\definecolor{unique}{HTML}{0C645B}
\begin{tikzpicture}[x=23cm,y=6.18cm,>=Stealth,font=\small,text=ink]
 \fill[depth!11] (.25,0) rectangle (.5,1);
 \fill[wall!13] (0,1)--(.25,1)--(.25,.5)--cycle;
 \fill[unique!11] (0,0)--(.25,0)--(.25,.5)--(0,1)--cycle;
 \draw[ink!35] (0,1)--(.5,1)--(.5,0);
 \draw[ink!40,densely dotted] (0,.5)--(.25,.5);
 \draw[ink!80,dashed] (.25,.5)--(.5,0);
 \draw[ink!50] (.25,.5)--(.25,1);
 \draw[unique,line width=1.35pt] (0,1)--(.25,.5)--(.25,0);
 \draw[ink,densely dotted,line width=.85pt] (0,0)--(.5,.5);
 \draw[->,ink] (-.008,0)--(.531,0) node[right] {$1/p$};
 \draw[->,ink] (0,-.025)--(0,1.13) node[above] {$1/q$};
 \node[below left] at (0,0) {$0$};
 \foreach \x/\n in {.25/4,.333333/3,.5/2}
   \draw[ink] (\x,0)--++(0,-.016) node[below] {$1/\n$};
 \foreach \y/\n in {.5/2,.333333/3,.25/4}
   \draw[ink] (0,\y)--++(-.004,0) node[left] {$1/\n$};
 \node[left] at (-.004,1) {$1$};
 \node[unique,align=center] at (.107,.367)
      {\bfseries Uniqueness\\[-1pt] Li--Liu--Titi--Wang \cite{LLTW3}};
 \node[wall,align=center] at (.174,.847)
      {\bfseries Nonuniqueness\\[1pt] Part~\ref{part:e}, wall layers};
 \node[depth,align=center] at (.375,.768)
      {\bfseries Nonuniqueness\\[1pt] Part~\ref{part:s}, full depth};
 \node[rotate=-28.25,above,inner sep=3pt] at (.422,.156) {$2/p+1/q=1$};
 \node[rotate=15.04,above,inner sep=2pt] at (.432,.432) {$p=q$};
 \filldraw[fill=wall,draw=white,line width=.55pt] (0,1) circle (2.7pt);
 \node[wall,above right,inner sep=3pt] at (0,1) {$(\infty,1)$};
 \filldraw[fill=unique,draw=white,line width=.55pt] (.25,.5) circle (2.7pt);
 \node[unique,above right,inner sep=3pt] at (.25,.5) {$(4,2)$};
 \filldraw[fill=unique,draw=white,line width=.55pt] (.25,.25) circle (2.7pt);
 \node[unique,below left,inner sep=4.3pt] at (.25,.25) {$L^4$};
 \filldraw[fill=depth,draw=white,line width=.55pt] (.333333,.333333) circle (2.7pt);
 \node[depth,above,inner sep=5pt] at (.333333,.333333) {$L^3$};
\end{tikzpicture}
\endgroup
\caption{Sharp thresholds in $L_H^pL_z^q$. The marked pairs are $(p,q)$.
The solid green boundary gives uniqueness except at $(\infty,1)$.
The isotropic line leaves the uniqueness region at $L^4$ and meets
the scaling line at $L^3$. Part~\ref{part:s} covers all $p<4$,
including $p<2$ outside the figure. Part~\ref{part:e} covers $(\infty,1)$
and all of $2/p+1/q>1$, overlapping Part~\ref{part:s} above the dashed line.}
\label{fig:range}
\end{figure}

Throughout, $1\leqslant p,q\leqslant\infty$ and $1/\infty=0$.
Under the scaling of the primitive equations, with the norm on the
left taken on the rescaled channel,
\[
 \|\lambda U_0(\lambda\,\cdot)\|_{L_H^pL_z^q}
 =\lambda^{1-2/p-1/q}\|U_0\|_{L_H^pL_z^q},\qquad \lambda>0.
\]
Figure~\ref{fig:range} shows the two regions of nonuniqueness
treated in this paper and the region of uniqueness established by
Li, Liu, Titi and Wang in the companion paper \cite{LLTW3}, which
we plan to post in the next few days.

\begin{samepage}
No single datum can cover both regions of nonuniqueness in
Figure~\ref{fig:range}. Indeed, by Cauchy--Schwarz in $z$,
\[
 \|U_0\|_{L_H^4L_z^2}^4
 =\int\left(\int |U_0|^2\,dz\right)^2dx_H
 \leqslant\int\left(\int |U_0|\,dz\right)
              \left(\int |U_0|^3\,dz\right)dx_H
 \leqslant\|U_0\|_{L_H^\infty L_z^1}\|U_0\|_{L^3}^3 .
\]
Thus, if the same initial velocity belonged to $L^3$ and
$L_H^\infty L_z^1$, it would belong to $L_H^4L_z^2$ and uniqueness
would follow from \cite[Theorem~1.1]{LLTW3}.
\end{samepage}

\subsection{Main results}\label{intro:results}

The two constructions in Figure~\ref{fig:range} have independent
parameters. In each case $U_0$ denotes the initial horizontal velocity.
Throughout, we use the Fourier convention
\[
 \varphi(Y)=\int_{\mathbb R^2}\widehat\varphi(\xi)e^{\mathrm iY\cdot\xi}\,d\xi,
 \qquad Y=(Y_1,Y_2),\qquad \mathrm i^2=-1,
\]
and write $e_1=(1,0)$ and $e_2=(0,1)$.

\subsubsection{Oscillations throughout the channel}\label{intro:full-data}
An oscillation of amplitude $2^{j/2}$
on a horizontal scale $2^{-j}$ has $L_H^pL_z^\infty$ norm of order
$2^{j/2}(2^{-2j})^{1/p}=2^{j(1/2-2/p)}$, summable in $j$ precisely
for $p<4$.

Fix $0<\delta<10^{-3}$ and a nonnegative even function
$\psi_\delta\in C_c^\infty(\mathbb R^2)$ supported in
$\{|\xi|\leqslant\delta\}$, with integral one and
$\psi_\delta\geqslant c/\delta^2$ on $\{|\xi|\leqslant\delta/2\}$.
For $\phi\in\mathbb R$ set
\[
 \binom{f(Y)}{g(Y)}
 =\left(\int_{\mathbb R^2}\psi_\delta(\xi)\cos(Y\cdot\xi)\,d\xi\right)
   \binom{\cos(3Y_1/8+\phi)}{\cos(Y_1/8+\phi)} .
\]
For the cosine expansion put
\[
 \tilde x_H=\tfrac\pi2 x_H,\qquad \tilde z=\tfrac\pi2(z+1).
\]
The horizontal periods are then $\pi$ and the walls are at
$\tilde z=0,\pi$. For each positive integer $j$ set
\begin{equation}\label{s-eq:periodic}
 \binom{f_j}{g_j}(Y)=\sum_{m\in\mathbb Z^2}
   \binom{f}{g}\big(2^j(Y+\pi m)\big).
\end{equation}
Since $f$ and $g$ are Schwartz functions, the series and all their
derivatives converge locally uniformly. For $j\geqslant0$ put
\[
 h_{j,l}=2^j+l\lfloor 2^{j/2}\rfloor,\qquad l=0,1,2,3.
\]
For $\beta\in\mathbb R\setminus\{0\}$ and a sufficiently large
integer $j_0$, the initial velocity on $\Omega$ is
\begin{equation}\label{s-eq:datum-paper}
 \begin{aligned}
 U_0(x_H,z)=\tfrac\pi2\sqrt{|\beta|}\sum_{j\geqslant j_0}2^{j/2}
 \Biggl[&f_j(\tilde x_H)
 \begin{pmatrix}
  \cos((2^j+1)\tilde z)+\cos((h_{j,1}-1)\tilde z)\\[2pt]
  \sqrt{2}\cos(h_{j,2}\tilde z)
 \end{pmatrix}\\[4pt]
 &+\operatorname{sgn}(\beta)g_j(\tilde x_H)
 \begin{pmatrix}
  \cos((2^j-1)\tilde z)-\cos((h_{j,1}+1)\tilde z)\\[2pt]
  \sqrt{2}\cos(h_{j,3}\tilde z)
 \end{pmatrix}\Biggr].
 \end{aligned}
\end{equation}
In the square of the first component, the pairs $2^j\pm1$ and
$h_{j,1}\pm1$ give cross terms with the common factor
$(\pi/2)^2\beta 2^jf_j(\tilde x_H)g_j(\tilde x_H)$. Since
\begin{align*}
 2\cos((2^j+1)\tilde z)\cos((2^j-1)\tilde z)
 &=\cos(2\tilde z)+\cos(2^{j+1}\tilde z),\\
 -2\cos((h_{j,1}-1)\tilde z)\cos((h_{j,1}+1)\tilde z)
 &=-\cos(2\tilde z)-\cos(2h_{j,1}\tilde z),
\end{align*}
the coefficients of $\cos(2\tilde z)$ cancel at each scale.
Section~\ref{sec:full} describes the effect of a vertical displacement
on this cancellation.

The notation $f\in L_H^{4,s}L_z^q$ means that
$\|f(x_H,\cdot)\|_{q,z}$ belongs to the Lorentz space
$L^{4,s}(\Omega_H)$ \cite{ONeil}. The case $s=\infty$ corresponds
to weak $L^4$ in the horizontal variables.

\begin{theorem}\label{s-thm:main}
There exist real numbers $\beta\ne0$ and $\phi$ such that, for
every sufficiently large $j_0$, the initial velocity $U_0$ in
\eqref{s-eq:datum-paper} gives rise to a continuum of global
Leray--Hopf weak solutions of \eqref{eq:pe}. These solutions are smooth and pairwise distinct
at every positive time and satisfy \eqref{eq:energy} with equality
for all $0\leqslant s\leqslant t<\infty$.

\smallskip
\noindent{\rm (i)} The initial velocity is nonzero and satisfies
\[
 U_0\in\mathcal H\cap L_H^{4,\infty}L_z^\infty,\qquad
 U_0\notin H^{1/2}(\Omega),\qquad
 U_0\notin L_H^{4,s}L_z^1\quad(1\leqslant s<\infty).
\]
Moreover, for every $1\leqslant p<4$,
\[
 \|(U_0,w[U_0])\|_{L_H^pL_z^\infty}\longrightarrow0
 \qquad\text{as }j_0\to\infty .
\]

\smallskip
\noindent{\rm (ii)} For every $S>0$, $1\leqslant p<4$ and $0\leqslant\sigma<1/2$,
each solution in the family satisfies
\begin{equation}\label{s-eq:main-sobolev}
 (u,w[u])\in C([0,S];L_H^pL_z^\infty)\cap C([0,S];H^\sigma)\cap L^2(0,S;H^{1+\sigma}),
\end{equation}
where $(u,w[u])|_{t=0}=(U_0,w[U_0])$. There are $T_*>0$ and
$0<c<C$, common to the family, such that
\[
 c\,t^{-1/4}\leqslant\|u(t)\|_{L^\infty(\Omega)}\leqslant C\,t^{-1/4}
 \qquad (0<t\leqslant T_*).
\]
\smallskip
\noindent{\rm (iii)} At some time $T>0$ the real or imaginary part of one
Fourier coefficient of a fixed component of $u(T)$ ranges over a
nondegenerate interval. Its horizontal frequency is nonzero and its
vertical mode is $\cos(\pi(z+1))$. Keeping $U_0$
fixed, one can choose such families for arbitrarily small $T>0$.
\end{theorem}

For $2<p<4$ the full velocity in Theorem~\ref{s-thm:main} attains
its initial value strongly in $L_H^pL_z^q$ both in the critical case
$q=p/(p-2)$ and in the subcritical range $q>p/(p-2)$. For instance,
$L_H^3L_z^6$ and $L_H^4L_z^3$ have the same scaling, since
\[
  \frac23+\frac16=\frac24+\frac13=\frac56 .
\]
Theorem~\ref{s-thm:main} gives nonuniqueness in the former space.
Uniqueness in the latter follows from $L_H^4L_z^3\subset L_H^4L_z^2$
and \cite[Theorem~1.1]{LLTW3}.

\begin{remark}[Comparison with the Navier--Stokes equations]
By \eqref{s-eq:small-tail},
\[
 \|(U_0,w[U_0])\|_3\leqslant C\sqrt{|\beta|}\,2^{-j_0/6}.
\]
For all sufficiently large $j_0$ the unforced three-dimensional
Navier--Stokes equations with unit viscosity and the same boundary
conditions have a unique global Leray--Hopf weak solution with initial
velocity $(U_0,w[U_0])$. The scaling \eqref{eq:units} applies to
both systems. For the primitive equations even the full velocities
of the distinct solutions in Theorem~\ref{s-thm:main} satisfy the
Prodi--Serrin condition \cite{Prodi,Serrin}. Indeed, for every $S>0$,
\[
 (u,w[u])\in C([0,S];L^{7/2})\subset L^{14}(0,S;L^{7/2}),
 \qquad \frac2{14}+\frac3{7/2}=1 .
\]
For the Navier--Stokes equations the dissipation controls the
gradient of the full velocity difference. For the primitive
equations it controls only the gradient of the horizontal
difference. For the datum in Theorem~\ref{s-thm:main} the resulting
loss of control of the vertical transport can be seen from
\[
 \sup_{\substack{\varphi\in C^\infty(\overline\Omega;\mathbb R^2),\,
                  \bar\varphi=0\\ \|\nabla\varphi\|_2\leqslant1}}
 \left|\big((\varphi\cdot\nabla_H+w[\varphi]\partial_z)\varphi,U_0\big)\right|
 =\infty .
\]
Subsection~\ref{intro:full} gives the proof of this assertion and of
uniqueness for the Navier--Stokes equations.
\end{remark}

\begin{corollary}\label{s-cor:full-velocity}
For the family in Theorem~\ref{s-thm:main} and every $S>0$,
\[
 (u,w[u])\in L^q(0,S;L^\infty)\qquad(1\leqslant q<4).
\]
Moreover, for $1\leqslant p<4$ and $0\leqslant\sigma<1$,
\begin{gather*}
 \sqrt t\,\|\nabla u(t)\|_{L_H^pL_z^\infty}\longrightarrow0
       \qquad(t\downarrow0),\\
 u-e^{t\Delta}U_0\in C([0,S];H^\sigma)
                   \cap L^2(0,S;H^{1+\sigma}).
\end{gather*}
At the horizontal endpoint,
\[
 \sup_{0<t\leqslant S}\|u(t)\|_{L_H^{4,\infty}L_z^\infty}<\infty,\qquad
 \inf_{0<t\leqslant S}\|u(t)-U_0\|_{L_H^{4,\infty}L_z^1}>0 .
\]
For any fixed positive time the strong solution map on compatible
smooth data has no continuous extension at $U_0$ in
$L^2\cap L_H^pL_z^q$ for $1\leqslant p<4$, $1\leqslant q\leqslant\infty$,
even with values in distributions.
\end{corollary}

\subsubsection{Oscillations near the walls}\label{intro:wall-data}
For the second construction the integral of the speed along each
vertical column must be bounded uniformly in $x_H$. Set
\[
 X=L_H^\infty L_z^1,\qquad
 \|f\|_X=\mathop{\rm ess\,sup}_{x_H}\int_{-1}^1 |f(x_H,z)|\,dz .
\]
The oscillations now concentrate in layers accumulating at both walls.
Their horizontal supports lie in annuli of bounded overlap. Hence
each vertical column meets only a bounded number of layers.

Let $\psi_0\in C_c^\infty(B(0,1/128))$ be even, nonnegative and of
integral one. Choose $B$ with real even Fourier transform
$\widehat B\in C_c^\infty(\mathbb R^2)$ supported in $|\xi|<2$
and equal to one for $|\xi|\leqslant3/2$. For $\phi\in\mathbb R$ put
\[
 \binom{f_\phi}{g_\phi}(Y)
 =\frac{\sqrt2}{\|\psi_0\|_2}
 \left(\int_{\mathbb R^2}\psi_0(\xi)e^{\mathrm iY\cdot\xi}\,d\xi\right)
 \binom{\cos(Y_1/8-\phi)}{\cos(Y_1+\phi)} .
\]

For each integer $H\geqslant2$ choose a smooth radial cutoff $0\leqslant\rho_H\leqslant1$,
equal to one on $3/(2H)\leqslant |Y|\leqslant H$ and zero for
$|Y|\leqslant1/H$ or $|Y|\geqslant H^2$. On $H<|Y|<H^2$ take a fixed
smooth transition in $\log|Y|/\log H$ from one to zero.
List the points $\pi j/2$, $j\in\mathbb Z^2$, $|j|_\infty\leqslant H^2$,
in lexicographic order as $y_k$, $1\leqslant k\leqslant(2H^2+1)^2$.
For $\gamma>0$ take one complex amplitude and, for each point of the
list, one real amplitude,
\begin{align*}
 a_{H,0}&=\sqrt\gamma\,\rho_H(f_\phi+\mathrm i g_\phi),\\
 a_{H,k}&=\tfrac14\sqrt\gamma\,\rho_H
 \big(B(\cdot-y_k)-f_\phi(y_k)f_\phi-g_\phi(y_k)g_\phi\big)
 \qquad(k\geqslant1).
\end{align*}
Put $a_H=(a_{H,k})_{k=0}^{(2H^2+1)^2}$, where $H$ is the cutoff
parameter. Only the complex amplitude contributes to the first
variation of the stress under a relative change of phase between
two columns. The real amplitudes adjust the stress without changing
this variation.

Take a real function $\chi\in C_c^\infty((1,4))$ with $\int\chi^2=1$
and a sufficiently large perfect square $N$ with
$\sqrt N>(2H^2+1)^2$. Set
\[
 r_0=2N^{-2},\qquad r_i=8^{-i}r_0\quad(i\geqslant0),
 \qquad n_k=N+k\sqrt N .
\]
In layer $i$ the distance to the nearer wall in units of $10Nr_i$ is
\[
 D=\frac{1-|z|}{10Nr_i}.
\]
On the centered horizontal period cell set
\begin{equation}\label{data}
 \begin{aligned}
 U_0(x_H,z)&=\sum_{i\geqslant0}V_i(x_H,z),\\
 V_i(x_H,z)&=\frac{e_1}{\sqrt N r_i}\operatorname{Re}
 \sum_k a_{H,k}(x_H/r_i)
 \left(\chi(D)+\frac{\mathrm i}{n_k}\chi'(D)\right)e^{-\mathrm i n_kD}.
 \end{aligned}
\end{equation}
Here $0\leqslant k\leqslant(2H^2+1)^2$. Take $N$ so large that
$H^2/N^2<1/8$ and $50Nr_0<1$, and extend $U_0$ periodically
in $x_H$. Since
\[
 \left(\chi(D)+\frac{\mathrm i}{n_k}\chi'(D)\right)e^{-\mathrm i n_kD}
 =\frac{d}{dD}\left(\frac{\mathrm i}{n_k}\chi(D)e^{-\mathrm i n_kD}\right),
 \qquad \operatorname{supp}\chi\subset(1,4),
\]
integration on each half-column gives
\[
 \int_{-1}^0 V_i\,dz=\int_0^1 V_i\,dz=0,\qquad
 \overline{V_i}=0 .
\]

Both the $X$ norm and the weak $L^3$ quasi-norm are invariant under
the scaling $u(t,x)\mapsto\lambda u(\lambda^2t,\lambda x)$ on the
correspondingly rescaled channel. Here
\[
 \|f\|_{L^{3,\infty}}=\sup_{\alpha>0}
             \alpha\,|\{x\in\Omega:|f(x)|>\alpha\}|^{1/3}.
\]
A real Fourier mode here has only one nonzero
component, given by a horizontal sine or cosine times a vertical
Neumann eigenfunction. The latter is odd about the midplane precisely
when its index is odd.

\begin{theorem}\label{main}
\clubpenalty=10000
One can choose
$\gamma>0$, $|\phi|<\pi/2$ and an integer $H\geqslant2$ so that,
for every sufficiently large perfect square $N$, the initial
velocity $U_0$ in \eqref{data} gives rise to a continuum
$\{u_\lambda\}_{-a\leqslant\lambda\leqslant a}$, $a>0$, of global
Leray--Hopf weak solutions of \eqref{eq:pe}. These solutions are smooth
and pairwise distinct at every positive time and satisfy
\eqref{eq:energy} with equality for all $0\leqslant s\leqslant t<\infty$.

\smallskip
\noindent{\rm (i)} The initial velocity $U_0\in\mathcal H\cap X$ is nonzero
and even in $z$. Its second component and its vertical mean vanish.
Moreover, $w[U_0]\in L^2$ and, for $1\leqslant p,q\leqslant\infty$,
\[
 U_0\in L_H^pL_z^q\quad\Longleftrightarrow\quad
 2/p+1/q>1\quad\text{or}\quad(p,q)=(\infty,1).
\]
If $2/p+1/q>1$, every solution in the family belongs to
$C([0,\infty);L_H^pL_z^q)$. At the endpoint $(\infty,1)$,
every Leray--Hopf weak solution $u$ with this initial velocity satisfies
\[
 \|u(t)-U_0\|_X\geqslant c\sqrt N\qquad(t>0).
\]
\smallskip
\noindent{\rm (ii)} Each solution in the family belongs to
$C([0,\infty);L^2)\cap C((0,\infty);X)$. There exists $T_*>0$,
common to the family, such that
\begin{equation}\label{thm:bounds}
 \begin{aligned}
 \sup_{0<t\leqslant T_*}\big(\|u(t)\|_X+\sqrt t\|\nabla u(t)\|_X\big)
      &\leqslant C\sqrt N,\\
 \sup_{0\leqslant t\leqslant T_*}\|u(t)\|_{L^{3,\infty}}
      &\leqslant CN^{-1/6}.
 \end{aligned}
\end{equation}
Here $\sqrt{T_*}/r_0$ can be chosen greater than $64$ and
independent of $N$.

\smallskip
\noindent{\rm (iii)} There exist $0<t_0<T_*$ and an $L^2$-normalized
real Fourier mode $e$ with nonzero horizontal frequency and odd
vertical Neumann index such that, for all $\lambda,\mu\in[-a,a]$,
\begin{align*}
 (u_\lambda(t_0),e)&=\lambda,\\
 \|u_\lambda(t)-u_\mu(t)\|_2
 &\geqslant|\lambda-\mu|(t/t_0)^{CN}\qquad(0<t\leqslant t_0).
\end{align*}
The two solutions $u_{-a}$ and $u_a$ have the same pressure and
satisfy $u_{-a}(t,x_H,z)=u_a(t,x_H,-z)$.
The constants $c,C>0$ in {\rm (i)--(iii)} are independent of $N$
and of the solutions.
\end{theorem}

\begin{remark}[Symmetry about the midplane]
The initial velocity is even in $z$. For $\lambda\ne0$ the solution
$u_\lambda$ loses this symmetry at every positive time. Indeed,
reflection across the midplane preserves \eqref{eq:pe}, whereas
\[
 (u_\lambda(t_0,x_H,-z),e(x_H,z))
 =(u_\lambda(t_0,x_H,z),e(x_H,-z))=-\lambda .
\]
By Proposition~\ref{prop:restart}, coincidence with the reflection
at any positive time would imply $\lambda=-\lambda$ at $t_0$.
In particular, $u_a$ and $u_{-a}$ are distinct at every positive
time, yet they have the same pressure and
\[
 \overline{u_a}=\overline{u_{-a}},\qquad
 \overline{u_a\otimes u_a}=\overline{u_{-a}\otimes u_{-a}}
 \qquad(t>0).
\]
Taking the trace in the second identity shows that the two solutions
also have the same kinetic energy in each vertical column.
\end{remark}

The following lower bounds describe the motion near the walls on
the time scale of the outermost layer.

\begin{proposition}\label{prop:motion}
For the family of Theorem~\ref{main} there are $0<s_0<1$ and $c>0$ independent
of $N$ such that each member satisfies, for $0<t\leqslant s_0r_0^2$,
\begin{equation}\label{motion}
 \sqrt t\,\|w[u](t)\|_\infty\geqslant c,\qquad
 \sqrt t\,\|\nabla_Hu(t)\|_X\geqslant c\sqrt N.
\end{equation}
Both estimates hold for the arithmetic mean of any two members of the
family. The second estimate also holds for $e^{t\Delta}U_0$.
\end{proposition}

\begin{remark}[The vertical velocity in weak $L^3$]
For every solution in the family of Theorem~\ref{main},
\begin{align*}
 \|(U_0,w[U_0])\|_{L^{3,\infty}}
  +\sup_{0<t\leqslant T_*}\|u(t)\|_{L^{3,\infty}}
    &\leqslant CN^{-1/6},\\
 \inf_{0<t\leqslant s_0r_0^2}\|w[u](t)\|_{L^{3,\infty}}
    &\geqslant cN^{1/3}.
\end{align*}
Thus the full initial velocity can be arbitrarily small in weak
$L^3$. On an initial interval depending on $N$ the horizontal
velocity remains small, while the vertical velocity is large at
every positive time in that interval. See the end of Subsection~\ref{walls}.
\end{remark}

\subsubsection{Consequences of the main theorems}
Theorems~\ref{s-thm:main} and~\ref{main}, together with the
uniqueness theorem in \cite{LLTW3}, give the classification in
Figure~\ref{fig:range}.

\begin{corollary}[Sharp thresholds]\label{cor:sharp}
Uniqueness holds for all initial data in $\mathcal H\cap L_H^pL_z^q$
if and only if
\begin{equation}\label{eq:sharp}
 p\geqslant4,\qquad \frac2p+\frac1q\leqslant1,\qquad q>1 .
\end{equation}
In particular, in $\mathcal H\cap L^r(\Omega)$ it holds for all
initial data if and only if $r\geqslant4$.
For every pair outside \eqref{eq:sharp} there is a datum in the
indicated class giving rise to a continuum of global Leray--Hopf weak
solutions, pairwise distinct at every positive time.
\end{corollary}

\begin{proof}
For $4\leqslant p<\infty$ and $2/p+1/q=1$, uniqueness follows
from \cite[Theorem~1.1]{LLTW3}. Indeed, by Proposition~\ref{prop:restart},
every global Leray--Hopf weak solution on the cube is smooth for $t>0$
and satisfies the energy equality from time zero, hence both energy
inequalities in \cite{LLTW3}. For every admissible $C^1$ test field
$\varphi$ vanishing at $S$, integration by parts on $[s,S]$ eliminates
the pressure since $\operatorname{div}_H\bar\varphi=0$. The strong
$L^2$ initial trace and the bound
\[
 \|(u\cdot\nabla_H)u\|_1+\|w[u]\partial_z u\|_1
 \leqslant(\|u\|_2+2\|\nabla_Hu\|_2)\|\nabla u\|_2\in L^1(0,S)
\]
give the required weak formulation as $s\downarrow0$.
The change of variables
\[
 (t,x_H,z)\longmapsto(\pi^2t,\pi x_H,\pi(z-1)),\qquad
 (u,w,p_{\mathrm s})\longmapsto
 (\pi^{-1}u,\pi^{-1}w,\pi^{-2}p_{\mathrm s})
\]
gives horizontal periods $2\pi$ and vertical interval $(-2\pi,0)$
without changing the critical norm, since $\pi^{2/p+1/q-1}=1$.

For finite $p$ in \eqref{eq:sharp},
\[
 1<\frac p{p-2}\leqslant q,\qquad
 \|U_0\|_{L_H^pL_z^{p/(p-2)}}
 \leqslant2^{1-2/p-1/q}\|U_0\|_{L_H^pL_z^q}.
\]
For $p=\infty$ and $q>1$, choose a finite $s\geqslant4$ with
$s/(s-2)\leqslant q$. Then
\[
 \|U_0\|_{L_H^sL_z^{s/(s-2)}}
 \leqslant2^{1-1/q}\|U_0\|_{L_H^\infty L_z^q}.
\]
Conversely, Theorem~\ref{s-thm:main} gives nonuniqueness for all $p<4$,
irrespective of $q$, and Theorem~\ref{main} covers $2/p+1/q>1$ and
$(p,q)=(\infty,1)$. This exhausts the complement of \eqref{eq:sharp}.
For $p=q=r$ the three conditions reduce to $r\geqslant4$.
\end{proof}

The point $(4,2)$ also gives the sharp Sobolev exponent $1/2$. Indeed,
\[
 H^{1/2}(\Omega)\subset H^{1/2}(\Omega_H;L_z^2)
       \subset L_H^4L_z^2 .
\]
Indeed, retaining only the horizontal frequencies in the Sobolev
weight and applying the planar Sobolev inequality at each height give
\[
 \|f\|_{L_H^4L_z^2}
 \leqslant\|f\|_{L_z^2L_H^4}
 \leqslant C\|f\|_{H^{1/2}(\Omega_H;L_z^2)}
 \leqslant C\|f\|_{H^{1/2}(\Omega)} .
\]
The datum of Theorem~\ref{s-thm:main} belongs to every $H^\sigma$,
$0\leqslant\sigma<1/2$.

\subsection{Previous work}

The primitive equations describe large-scale motion in the
atmosphere and the ocean \cite{Majda,Vallis}. In the small aspect
ratio limit the vertical momentum equation reduces to hydrostatic
balance, leaving incompressibility to determine the vertical
velocity. Az\'{e}rad and Guill\'{e}n \cite{PA.FG} justified the
limit for weak solutions. For well-prepared data Li and Titi
\cite{J.Li3} proved strong convergence to the solution of the
primitive equations. See also Furukawa, Giga, Hieber, Hussein,
Kashiwabara and Wrona \cite{FGHHKW} for convergence in maximal
regularity norms. For other regimes of the hydrostatic limit
see \cite{LTY,LY}. For the equations with partial dissipation
see Cao, Li and Titi \cite{CLT,CLT2} for global strong
solutions and Hussein, Saal and Wrona \cite{HSW} for local
$z$-weak solutions with lateral Dirichlet conditions.

For the fully viscous equations, global existence of weak solutions
goes back to Lions, Temam and Wang \cite{Lions1,LTW}. Anisotropic
estimates for strong solutions were developed by
Guill\'{e}n-Gonz\'{a}lez, Masmoudi and Rodr\'{i}guez-Bellido
\cite{GMR}. Cao and Titi \cite{CT} proved global well-posedness
for $H^1$ data in three dimensions. See also Kobelkov \cite{GMK},
Kukavica and Ziane \cite{IKMZ} and the quantitative $H^1$ bounds
in \cite{KZ,K2026}. The hydrostatic Stokes operator allowed Hieber
and Kashiwabara \cite{HK} to lower the differentiability required
of the initial data in an $L^p$ setting. Maximal regularity for
the linear problem \cite{Gcalc} led to global strong solutions
for data in critical Besov spaces \cite{Ganal}. For non-flat
layers see Iida \cite{nonflat}.

For weak solutions the essential difficulty is the vertical
transport $w\,\partial_z u$. By \eqref{eq:diagnostic} the energy
inequality controls $w$ in $L^2$ in space and time, but gives
no corresponding bound on $\nabla_H w$.
Tachim Medjo \cite{TTM} and Ju \cite{Ju3} studied uniqueness of
$z$-weak solutions. Kukavica, Pei, Rusin and Ziane \cite{IYWM}
treated continuous initial data. Li and Titi \cite{LT} allowed
small compatible $L^\infty$ perturbations of compatible $L^6$ data with
a vertical derivative in $L^2$. Binz and Iida \cite{BI} proved
conditional uniqueness under space--time assumptions on one
solution involving anisotropic Besov regularity. The criterion
in \cite{LLTW3} concerns only the integrability of the initial
horizontal velocity.

In two dimensions, Li, Liu, Titi and Wang \cite{LLTW} proved
uniqueness for every compatible $L^2$ datum in the periodic
channel with stress-free walls. For earlier results under
partial regularity assumptions see \cite{DFA,BB,Ju2}, and for
backward uniqueness of $z$-weak solutions see Petcu \cite{Petcu}.
With one horizontal variable the vertical mean is independent of
position. With two it solves a two-dimensional system forced by the
stress of the fluctuation. The second horizontal variable also
allows infinitely many oscillations with summable energy.

For the inviscid equations Chiodaroli and Mich\'alek \cite{CM}
obtained nonuniqueness by convex integration. Boutros, Markfelder
and Titi \cite{BMT} constructed nonunique generalized weak
solutions also in the viscous case, outside $L^2(0,T;H^1)$.
Their admissible solutions in \cite{BMT2} concern the inviscid
hydrostatic Euler equations. In Theorems~\ref{s-thm:main}
and~\ref{main}, $w[u]u$ is an integrable product by
\eqref{eq:diagnostic} and the energy inequality.

In a recent preprint Liao and Tan \cite[Theorem~1.2]{LiaoTan}
constructed a continuum of Leray--Hopf weak solutions to the unforced
viscous primitive equations with a common initial horizontal
velocity arbitrarily small in $L^2\cap L^3$. The horizontal
velocities are continuous in $L^3$ up to time zero. By alternating
the directions of shear in layers near one wall, they obtain
two-sided estimates for the separation of the solutions and of
their gradients as $t\downarrow0$.

In comparison, the solutions constructed in Part~\ref{part:s}
attain their initial velocities strongly in $L_H^pL_z^\infty$ for
every $p<4$, and the same assertion holds for the vertical velocity.
At the endpoint of the scaling line, the datum considered in
\cite[Appendix~A]{LiaoTan} has infinite $L_H^\infty L_z^1$ norm.
In Part~\ref{part:e} the layers lie over horizontal annuli of
bounded overlap. This yields a uniform bound in $X$ up to the
initial time, although no solution attains the datum strongly in $X$.

For a no-slip bottom and a stress-free top, Giga, Gries, Hieber,
Hussein and Kashiwabara \cite{Gbound} treated initial data
continuous in $x_H$ with values in $L_z^q$, $q>3$, plus a small
perturbation in $L_H^\infty L_z^q$. For two stress-free walls,
their work \cite{GGHHK} treats the scaling-invariant space $X$.
In the horizontally periodic case the two smallness conditions in
their local theory concern
\[
 \limsup_{t\downarrow0}\sqrt t\,\|\nabla e^{t\Delta}U_0\|_X,
 \qquad
 \limsup_{t\downarrow0}\sqrt t\,\|\nabla u(t)\|_X .
\]
In particular, their local existence theorem applies if the initial
velocity is the sum of a compatible field in $C(\Omega_H;L_z^1)$
and a sufficiently small compatible perturbation in $X$
\cite[Theorem~2.1]{GGHHK}. For such data the first quantity is small.
The uniqueness estimate in \cite[(6.7)]{GGHHK} uses the smallness
of the second quantity relative to the $X$ bounds in their solution
class.

For the family of Theorem~\ref{main} both upper limits lie between $c\sqrt N$ and $C\sqrt N$.
Indeed, Proposition~\ref{prop:motion} gives these lower bounds at
every sufficiently small time using only horizontal derivatives.
The upper bounds follow from \eqref{thm:bounds} and the heat estimate
at the end of Subsection~\ref{walls}. Thus finiteness of both
quantities does not imply uniqueness of Leray--Hopf weak solutions,
even when the horizontal velocity is arbitrarily small in weak
$L^3$ on a common initial time interval.
Writing the difference equation symmetrically gives the arithmetic
mean as the transporting velocity, so \eqref{motion} applies to this
velocity as well.

For the Navier--Stokes equations, Buckmaster and Vicol \cite{BV}
constructed nonunique weak solutions of finite kinetic energy by
convex integration. A different approach, due to Jia and
\v{S}ver\'ak \cite{JS1,JS2a}, relates nonuniqueness to instability
of forward self-similar solutions. See Guillod and \v{S}ver\'ak
\cite{GS} for numerical evidence of bifurcation. Albritton,
Bru\'e and Colombo \cite{ABC,ABCg} constructed nonunique
Leray--Hopf weak solutions with a force, first in the whole space and then in
bounded domains and on the torus. For the unforced equations
see the preprints of Hou, Wang and Yang \cite{HWY},
Ionescu, Jia and Palasek \cite{IJP} and Cadiot, Ionescu, Jia
and Palasek \cite{CIJP} on unstable self-similar profiles, and
Hou, Qin, Song and Zhang \cite{HQSZ} on a viscous cascade.
For the Navier--Stokes equations in $\mathbb R^3$, see Kato
\cite{Kato} and Furioli, Lemari\'e-Rieusset and Terraneo \cite{FLT}
for the $L^3$ theory, Escauriaza, Seregin and \v{S}ver\'ak
\cite{ESS} for regularity in $L^\infty_tL^3_x$ and Barker
\cite{NScrit} for short-time uniqueness of Leray--Hopf weak solutions
under critical assumptions on the initial velocity.

\subsection{The mechanism of nonuniqueness}

The dimension enters our construction through the energy of a single
oscillation. Put a horizontal perturbation of size one on a horizontal
scale $r$, with a fixed nonzero vertical frequency. Its vertical
velocity can have size $r^{-1}$ by \eqref{eq:diagnostic}. Let it act
on an oscillation of amplitude $A$ and vertical wavelength $r$.
Over a diffusion time $r^2$, vertical transport and the subsequent
horizontal divergence of the stress give, successively,
\[
 r^2\,\frac1r\,\frac A r=A,\qquad
 r^2\,\frac1r\,A^2=rA^2 .
\]
An order-one response calls for $A\sim r^{-1/2}$. For an oscillation
filling the depth, the energy is of order
\[
 rA^2\sim1 \quad\text{in two dimensions},\qquad
 r^2A^2\sim r \quad\text{in three dimensions}.
\]
In three dimensions the $L_H^pL_z^\infty$ norm has size
$r^{2/p}A\sim r^{2/p-1/2}$, summable on geometric scales precisely
for $p<4$.

For the second construction let the thickness of a layer be $Nr$,
where $N$ is large and fixed. The same column stress is obtained
by taking the amplitude to be $1/(\sqrt N r)$. Indeed,
\[
 \int_{\text{layer}}|u|^2\,dz\ \sim\
          \frac{Nr}{Nr^2}=\frac1r,\qquad
 \|u\|_{L_H^pL_z^q}\ \sim\
          N^{1/q-1/2}r^{2/p+1/q-1}.
\]
Here the horizontal support has area of order $r^2$. The energy is
again of order $r^2/r=r$, and the mixed norm is summable on geometric
scales for $2/p+1/q>1$. At $(p,q)=(\infty,1)$ the bounded
overlap of the horizontal supports in \eqref{data} gives
\[
 \sup_{x_H}\int\Big|\sum_i V_i\Big|\,dz
 \leqslant C_H\sup_i\sup_{x_H}\int |V_i|\,dz
 \leqslant C_H\sup_i\frac{Nr_i}{\sqrt N r_i}=C_H\sqrt N .
\]

To see how a perturbation of the vertical velocity affects the
horizontal stress, consider two neighboring columns. If the two
oscillations undergo the same change of phase, the squared modulus
of their sum is unchanged. If the changes of phase are different,
horizontal diffusion mixes the two oscillations and the resulting
stress may vary to first order. Through the divergence constraint
this variation in turn changes the vertical velocity. The main
difficulty is to prove that the perturbation so produced grows
as it passes from one scale to the next.

In Part~\ref{part:s} the second vertical mode of the initial
stress vanishes by the cancellation in Subsection~\ref{intro:full-data}. The two orders of interaction have different horizontal heat factors. Their difference produces
a low vertical mode which persists from one diffusion interval to
the next. In Part~\ref{part:e} integration of the stress from either
wall gives the change in vertical velocity across a layer and hence
the incident velocity at the next layer. In both cases we identify
an expanding subspace of the linearized evolution and solve for
this component from larger to smaller scales. For a prescribed nonzero
observation at a positive time the energy needed at the smallest
scale tends to zero.

Section~\ref{sec:common} contains the preliminary results.
Parts~\ref{part:s} and~\ref{part:e} can then be read independently.
Part~\ref{part:s} proves Theorem~\ref{s-thm:main} and
Corollary~\ref{s-cor:full-velocity} for \eqref{s-eq:datum-paper}.
Part~\ref{part:e} proves Theorem~\ref{main} and
Proposition~\ref{prop:motion} for \eqref{data}.

\section{Preliminaries}\label{sec:common}

\subsection{Leray--Hopf weak solutions}

Reflection across the walls extends the horizontal velocity evenly
and the vertical velocity oddly, with period $4$. All norms
refer to the physical channel.

\begin{proposition}\label{prop:restart}
Every $f\in\mathcal H$ admits a global Leray--Hopf weak solution.
If $v_n$ are global Leray--Hopf weak solutions with $v_n(0)\to f$ in $L^2$,
there is a subsequence and a global Leray--Hopf weak solution $v$ from $f$
such that on every finite interval $[0,T]$
\[
 \begin{aligned}
 v_n&\longrightarrow v &&\text{in }L^2((0,T)\times\Omega),\\
 v_n(t)&\rightharpoonup v(t) &&\text{in }L^2(\Omega)
                                      \quad(0\leqslant t\leqslant T),\\
 (\nabla v_n,w[v_n])&\rightharpoonup(\nabla v,w[v])
                                  &&\text{in }L^2((0,T)\times\Omega).
 \end{aligned}
\]
Each spatial Fourier coefficient of the even extensions converges
uniformly on $[0,T]$.

Every Leray--Hopf weak solution on $[0,T]$ belongs to $C([0,T];L^2)$,
has smooth even reflection for $t>0$ and satisfies
\[
 \tfrac12\|v(t)\|_2^2+\int_s^t\|\nabla v(r)\|_2^2\,dr
     =\tfrac12\|v(s)\|_2^2,\qquad 0\leqslant s\leqslant t\leqslant T .
\]
It extends uniquely beyond $T>0$. If two such solutions agree at a
positive time, they agree throughout their common interval.
\end{proposition}

\begin{proof}
Translate the upper wall to zero and reflect as above.
The primitive in \eqref{eq:diagnostic}
is odd and vanishes at both walls. In \eqref{eq:weak} even tests
double the identity and odd tests give zero. The energy doubles as well.
The global $H^1$ theory on a rectangular torus
\cite[Section~3, (3.1)--(3.2)]{J.Li3} applies after the change
\[
 (t,x,u,w,p_{\mathrm s})\longmapsto
 (t/4,x/2,2u,2w,4p_{\mathrm s}),
\]
which sets the half-depth to one. By \eqref{eq:weak} the spatial mean of the
horizontal velocity is constant. Subtracting this mean and translating
the horizontal coordinates with the same velocity reduces the problem
to the case of zero spatial mean.

For the restart argument of Li and Titi
\cite[Proposition~3.4 and Corollary~3.1]{LT}, fix a starting time
$s$ in \eqref{eq:energy}. Weak continuity gives
\[
 \|v(s)\|_2\leqslant\liminf_{t\downarrow s}\|v(t)\|_2
 \leqslant\limsup_{t\downarrow s}\|v(t)\|_2\leqslant\|v(s)\|_2 ,
 \qquad v(t)\longrightarrow v(s)\quad\text{in }L^2 .
\]
Choose such an $s>0$ with $v(s)\in H^1$, which is possible for
almost every $s$, and let $V\in C([s,T];H^1)\cap L^2(s,T;H^2)$ be
the strong solution with $V(s)=v(s)$. Put $a=v-V$. On
$[s+\delta,t]$ the solution $V$ is smooth. Testing \eqref{eq:weak}
with $V$ and substituting its equation give, in distributions,
\begin{align*}
 \partial_t(v,V)+2(\nabla v,\nabla V)
 &=\big((v\cdot\nabla_H+w[v]\partial_z)V,v\big)
   -\big((V\cdot\nabla_H+w[V]\partial_z)V,v\big)\\
 &=\big((a\cdot\nabla_H+w[a]\partial_z)V,a\big)
   +\tfrac12\int_\Omega(a,w[a])\cdot\nabla |V|^2\\
 &=\big((a\cdot\nabla_H+w[a]\partial_z)V,a\big),
\end{align*}
since $\operatorname{div}(a,w[a])=0$ and $w[a]=0$ at both walls.
By \eqref{eq:diagnostic} and interpolation,
\begin{align*}
 \|w[a]\|_{L_H^2L_z^\infty}&\leqslant C\|\nabla_Ha\|_2,\qquad
 \|a\|_4^2\leqslant C\|a\|_2^{1/2}\|a\|_{H^1}^{3/2},\\
 \|a\|_{L_H^4L_z^2}^2&\leqslant C\|a\|_2\|a\|_{H^1},\qquad
 \|\partial_z V\|_{L_H^4L_z^2}^2\leqslant C\|V\|_{H^1}\|V\|_{H^2}.
\end{align*}
The last two inequalities follow by planar interpolation of the
column $L^2$ norms. Consequently,
\begin{align*}
 &\big|((a\cdot\nabla_H+w[a]\partial_z)V,a)\big|\\
 &\quad\leqslant\|\nabla_HV\|_2\|a\|_4^2+
 \|w[a]\|_{L_H^2L_z^\infty}\|\partial_z V\|_{L_H^4L_z^2}\|a\|_{L_H^4L_z^2}\\
 &\quad\leqslant C\|V\|_{H^1}^{1/2}\|V\|_{H^2}^{1/2}
                    \|a\|_2^{1/2}\|a\|_{H^1}^{3/2}\\
 &\quad\leqslant\tfrac12\|\nabla a\|_2^2+
 C(1+\|V\|_{H^1}^2\|V\|_{H^2}^2)\|a\|_2^2 .
\end{align*}
As $\delta\downarrow0$, $(v(s+\delta),V(s+\delta))\to\|v(s)\|_2^2$.
Subtracting the integrated identity for $(v,V)$ from the sum of
the two energy relations yields
\begin{align*}
 \tfrac12\|a(t)\|_2^2+\int_s^t\|\nabla a\|_2^2\,dr
 &\leqslant-\int_s^t\big((a\cdot\nabla_H+w[a]\partial_z)V,a\big)\,dr,\\
 \|a(t)\|_2^2+\int_s^t\|\nabla a\|_2^2\,dr
 &\leqslant C\int_s^t(1+\|V\|_{H^1}^2\|V\|_{H^2}^2)\|a\|_2^2\,dr .
\end{align*}
Since $V\in C([s,T];H^1)\cap L^2(s,T;H^2)$, Gronwall's inequality gives $a=0$.
Taking such $s$ down to zero proves smoothness at positive times,
unique continuation forward and, by the strong trace, energy equality
from zero.

Backward uniqueness (cf.~\cite{Petcu}) and continuous dependence
for smooth data follow from the same local argument. On the doubled
torus, the algebra property of $H^2$ gives
\[
 \|\Prh[(u\cdot\nabla_H)V+w[u]\partial_z V]\|_{H^2}
 \leqslant C(\|u\|_{H^2}+\|w[u]\|_{H^2})\|V\|_{H^3}
 \leqslant C\|u\|_{H^3}\|V\|_{H^3}.
\]
For $|\arg t|<\pi/4$, $0<|t|<1$, Fourier series give
$\|e^{t\Delta}\|_{H^2\to H^3}\leqslant C|t|^{-1/2}$.
Translate the starting time to zero. For a fixed initial value
$u(0)\in H^3$ consider the iteration
\[
 u\longmapsto e^{t\Delta}u(0)
 -t\int_0^1 e^{(1-r)t\Delta}\Prh
       \big[(u\cdot\nabla_H)u+w[u]\partial_z u\big](rt)\,dr .
\]
The $H^3$ norm of the integral term, including the factor $t$, is at most
\[
 C\int_0^1\frac{|t|}{\sqrt{(1-r)|t|}}\|u(rt)\|_{H^3}^2\,dr
 \leqslant 2C\sqrt{|t|}\sup_{0\leqslant r\leqslant1}\|u(rt)\|_{H^3}^2 .
\]
On the ball of radius $2(1+\|u(0)\|_{H^3})$ in the supremum norm,
bilinearity bounds the Lipschitz constant by
$8C\sqrt{|t|}(1+\|u(0)\|_{H^3})$. Restrict the sector so that
\[
 8C\sqrt{|t|}(1+\|u(0)\|_{H^3})\leqslant\tfrac12,\qquad
 \|u(0)\|_{H^3}+8C\sqrt{|t|}(1+\|u(0)\|_{H^3})^2
 \leqslant 2(1+\|u(0)\|_{H^3}).
\]
The holomorphic iterates then converge by contraction. On the real axis the limit is
the strong solution by uniqueness. Since the $H^3$ norm is locally
bounded for positive times, restarting the solution slightly earlier
gives real analyticity at each such time. Two solutions which agree
at a positive time have the same strong continuation beyond that time.
By analyticity they agree also at every earlier positive time.
For data with even extensions in $H^3$, finitely many applications of
the same contraction estimate give continuous dependence in
$C([0,T];H^3)$.

Finally, for the sequence in the statement, \eqref{eq:energy} bounds
$v_n$ in $L^\infty_tL^2\cap L^2_tH^1$ and $w[v_n]$ in $L^2_tL^2$.
For each fixed projected spatial Fourier mode $\varphi$,
\eqref{eq:weak} gives
\[
 |\partial_t(v_n,\varphi)|
 \leqslant\|\nabla v_n\|_2\|\nabla\varphi\|_2+
 \|\nabla\varphi\|_\infty\|v_n\|_2(\|v_n\|_2+\|w[v_n]\|_2).
\]
The right hand side is bounded in $L^2(0,T)$ independently of $n$.
In particular,
\[
 |(v_n(t)-v_n(s),\varphi)|
 \leqslant |t-s|^{1/2}\|\partial_t(v_n,\varphi)\|_{L^2(0,T)} .
\]
Diagonal extraction over the modes and integer $T$ gives uniform
convergence of each coefficient on $[0,T]$, hence weak convergence
at every time to a weakly continuous $v$. For fixed $R$, the Fourier sum of $v_n-v$ over
frequencies of modulus at most $R$ tends to zero in space-time $L^2$.
Parseval's identity on the remaining frequencies gives
\[
 \limsup_{n\to\infty}\int_0^T\|v_n-v\|_2^2\,dt
 \leqslant \frac{C}{R^2}\sup_n\int_0^T\|\nabla v_n\|_2^2\,dt
 \longrightarrow0\qquad(R\to\infty).
\]
By \eqref{eq:diagnostic}, weak convergence of $\nabla v_n$ implies
$w[v_n]\rightharpoonup w[v]$ in space-time $L^2$. The two products
in \eqref{eq:weak} satisfy
\begin{align*}
 \int_0^T\|v_n\otimes v_n-v\otimes v\|_1\,dt
 &\leqslant\int_0^T(\|v_n\|_2+\|v\|_2)\|v_n-v\|_2\,dt\longrightarrow0,\\
 \int_0^T(w[v_n]v_n-w[v]v,\partial_z\varphi)\,dt
 &=\int_0^T\!\big[(w[v_n](v_n-v),\partial_z\varphi)\\
 &\hspace{30pt}+((w[v_n]-w[v])v,\partial_z\varphi)\big]\,dt
 \longrightarrow0 .
\end{align*}
After a further extraction, $v_n(s)\to v(s)$ strongly in $L^2$ for
almost every $s$ and for $s=0$. For each such $s$ common to the starting times in
\eqref{eq:energy} for all $v_n$, and every $t\geqslant s$,
\[
 \tfrac12\|v(t)\|_2^2+\int_s^t\|\nabla v\|_2^2\,dr
 \leqslant\liminf_n\left(\tfrac12\|v_n(t)\|_2^2+
 \int_s^t\|\nabla v_n\|_2^2\,dr\right)
 \leqslant\tfrac12\|v(s)\|_2^2 .
\]
Applying this argument to the strong solutions from the even
Fourier truncations of $f$ proves existence.
\end{proof}

\subsection{The vertical velocity}\label{sec:stress}

The two constructions recover the vertical velocity from the
horizontal stress in different ways. By Proposition~\ref{prop:restart}
all the identities below hold at every positive time. Vertical
averaging of \eqref{eq:pe} followed by horizontal divergence gives
\[
 (\partial_t-\Delta_H)\bar u
   +\operatorname{div}_H\overline{u\otimes u}
   +\nabla_Hp_{\mathrm s}=0,\qquad
 -\Delta_Hp_{\mathrm s}
   =\operatorname{div}_H\operatorname{div}_H\overline{u\otimes u}.
\]
Consequently,
\begin{align*}
 (\partial_t-\Delta)\operatorname{div}_H u
  &=-\operatorname{div}_H\operatorname{div}_H
               (u\otimes u-\overline{u\otimes u})
    -\partial_z\operatorname{div}_H(wu).
\end{align*}
Integrating up to the upper wall and using $\partial_z u=w=0$
there gives
\begin{equation}\label{eq:column-stress}
 (\partial_t-\Delta)w
  =-\operatorname{div}_H\operatorname{div}_H
       \int_z^1(u\otimes u-\overline{u\otimes u})\,dy
     +\operatorname{div}_H(wu).
\end{equation}
Since
\[
 \int_z^1(u\otimes u-\overline{u\otimes u})\,dy
 =-\int_{-1}^z(u\otimes u-\overline{u\otimes u})\,dy ,
\]
integration from the nearer wall in Part~\ref{part:e} includes the
contributions of all thinner layers at that wall.

For comparison, apply \eqref{eq:column-stress} on the channel
$0<z<\pi$ of Part~\ref{part:s}, with upper limit $\pi$ in the
stress integral. For $h=1,2,\ldots$,
\begin{align*}
 \int_0^\pi w\sin(hz)\,dz
  &=-\frac1h\operatorname{div}_H\int_0^\pi u\cos(hz)\,dz,\\
 \int_0^\pi\sin(hz)\int_z^\pi
       (u\otimes u-\overline{u\otimes u})\,dy\,dz
  &=\int_0^\pi\frac{1-\cos(hz)}h
             (u\otimes u-\overline{u\otimes u})\,dz\\
  &=-\frac1h\int_0^\pi(u\otimes u)\cos(hz)\,dz.
\end{align*}
Hence \eqref{eq:column-stress} gives
\begin{align*}
 (\partial_t-\Delta_H+h^2)\int_0^\pi w\sin(hz)\,dz
   &=\frac1h\operatorname{div}_H\operatorname{div}_H
        \int_0^\pi(u\otimes u)\cos(hz)\,dz\\
   &\quad+\operatorname{div}_H\int_0^\pi wu\sin(hz)\,dz .
\end{align*}
Part~\ref{part:s} uses the contribution of arbitrarily high modes
to the first term for $h=2$. Indeed, for every positive integer $j$,
\[
 \frac2\pi\int_0^\pi\cos(jz)\cos((j+2)z)\cos(2z)\,dz
 =\frac1\pi\int_0^\pi\big[\cos(2z)+\cos((2j+2)z)\big]\cos(2z)\,dz
 =\frac12 .
\]

\part{Nonuniqueness below the horizontal threshold}\label{part:s}

\section{Full-depth oscillations}\label{sec:full}

The size of the oscillations in \eqref{s-eq:datum-paper} determines
the integrability of $U_0$. Their relative phases determine which
low vertical modes occur in the stress.

\subsection{Properties of the initial velocity}\label{intro:full}

Use the coordinates of Subsection~\ref{intro:full-data} and set
\[
 (\tilde t,\tilde x_H,\tilde z)
 =\left(\tfrac{\pi^2}4t,\tfrac\pi2 x_H,\tfrac\pi2(z+1)\right),\qquad
 (\tilde u,\tilde w,\tilde p_{\mathrm s})
 =\left(\tfrac2\pi u,\tfrac2\pi w,\tfrac4{\pi^2}p_{\mathrm s}\right).
\]
This change preserves \eqref{eq:weak} and membership in all the stated
spaces. Both sides of \eqref{eq:energy} acquire the factor $\pi/2$.
In particular,
\[
 \tilde u(0,\tilde x_H,\tilde z)=\tfrac2\pi U_0(x_H,z),\qquad
 \cos(\pi(z+1))=\cos(2\tilde z).
\]
Throughout Part~\ref{part:s} the tildes are omitted and $U_0$ denotes
the transformed initial velocity. Thus the prefactor in
\eqref{s-eq:datum-paper} reduces to $\sqrt{|\beta|}$ and
\[
 \Omega_H=(\mathbb R/\pi\mathbb Z)^2,\quad \Omega=\Omega_H\times(0,\pi),
 \quad\bar f=\frac1\pi\int_0^\pi f\,dz,\quad
 w[u]=-\int_0^z\operatorname{div}_H u(x_H,z^{\prime})\,dz^{\prime}.
\]
Proposition~\ref{s-prop:endpoint} holds for every $\beta\ne0$ and
$\phi\in\mathbb R$. Section~\ref{s-spec-section} determines this pair.

\medskip\noindent\textbf{Fourier coefficients.}
Extend $u$ evenly and $w[u]$ oddly across the walls. Write
\[
 u(x_H,z)=\sum_{k,h}\widehat u(k,h)e^{\mathrm i(k\cdot x_H+hz)},\qquad
 k\in2\mathbb Z^2,\quad h\in\mathbb Z .
\]
On the horizontal frequency lattice the cells at scale $2^{-n}$ are
\[
 D_{k,n}=2^{-n}\big(k+[-1,1)^2\big),\qquad
 |D_{k,n}|=4^{1-n},\qquad 2D_{k,n}=D_{k,n-1}.
\]
By evenness of $\psi_\delta$,
\begin{equation}\label{s-eq:profiles}
 \begin{split}
 \widehat f(\xi)&=\tfrac12\big(e^{\mathrm i\phi}\psi_\delta(\xi-3e_1/8)
                              +e^{-\mathrm i\phi}\psi_\delta(\xi+3e_1/8)\big),\\
 \widehat g(\xi)&=\tfrac12\big(e^{\mathrm i\phi}\psi_\delta(\xi-e_1/8)
                              +e^{-\mathrm i\phi}\psi_\delta(\xi+e_1/8)\big).
 \end{split}
\end{equation}
Unfolding the cell integral in \eqref{s-eq:periodic} gives
\[
 \widehat f_j(k)=\frac{4^{-j}}{\pi^2}
    \int_{\mathbb R^2} f(Y)e^{-\mathrm i2^{-j}k\cdot Y}\,dY
   =|D_{0,j}|\widehat f(2^{-j}k),\qquad
 \widehat g_j(k)=|D_{0,j}|\widehat g(2^{-j}k).
\]
Thus $2^j/16\leqslant |k|\leqslant 2^j$ on either support.
For $j\geqslant j_0$ with $j_0$ large,
\[
 h_{j,l+1}-h_{j,l}=\lfloor2^{j/2}\rfloor>2\quad(0\leqslant l<3),
 \qquad h_{j,3}+1\leqslant 2^j+3\cdot2^{j/2}+1
 \leqslant\tfrac54\,2^j<h_{j+1,0}-1 .
\]
The intervals $[h_{j,l}-1,h_{j,l}+1]$ are therefore positive and
pairwise disjoint. In particular $\bar U_0=0$.

\begin{proposition}\label{s-prop:endpoint}
For every $\beta\ne0$ and $\phi\in\mathbb R$ the series
\eqref{s-eq:datum-paper} converges in $\mathcal H$.
It has the Lorentz and Sobolev regularity asserted for the datum
in Theorem~\ref{s-thm:main}. Moreover,
$(U_0,w[U_0])\in L_H^pL_z^\infty$ for $1\leqslant p<4$.
\end{proposition}
\begin{proof}
At each vertical frequency $h$ of the $j$th summand at most $C4^j$
horizontal frequencies occur. On this support,
\[
 \widehat{w[U_0]}(k,h)=-\frac{k\cdot\widehat U_0(k,h)}{h},
 \qquad \frac{|k|}{|h|}\leqslant C,\qquad
 |\widehat U_0(k,h)|\leqslant C\sqrt{|\beta|}\,2^{j/2}|D_{0,j}|
 \leqslant C\sqrt{|\beta|}\,2^{-3j/2}.
\]
Consequently,
\begin{align*}
 \Big\|\sum_k\widehat U_0(k,h)e^{\mathrm i k\cdot x_H}\Big\|_{\infty,H}
 &\leqslant \sum_k|\widehat U_0(k,h)|
 \leqslant C\sqrt{|\beta|}\,2^{j/2},\\
 \Big\|\sum_k\widehat U_0(k,h)e^{\mathrm i k\cdot x_H}\Big\|_{2,H}^2
 &=\pi^2\sum_k|\widehat U_0(k,h)|^2
 \leqslant C|\beta|\,2^{-j}.
\end{align*}
The same bounds hold for $w[U_0]$. Interpolation gives, for $2\leqslant p\leqslant\infty$,
\[
 \Big\|\sum_k\big(\widehat U_0(k,h),\widehat{w[U_0]}(k,h)\big)
                    e^{\mathrm i k\cdot x_H}\Big\|_{p,H}
 \leqslant C\sqrt{|\beta|}\,2^{j(1-2/p)/2}2^{-j/p}
 = C\sqrt{|\beta|}\,2^{j(1/2-2/p)} .
\]
Summation over the bounded number of heights at each scale and then
over $j$ yields
\begin{equation}\label{s-eq:small-tail}
 \|(U_0,w[U_0])\|_{L_H^pL_z^\infty}
 \leqslant C\sqrt{|\beta|}\sum_{j\geqslant j_0}2^{j(1/2-2/p)}
 \leqslant C_p\sqrt{|\beta|}\,2^{j_0(1/2-2/p)}
 \qquad(2\leqslant p<4).
\end{equation}
The remaining exponents follow by inclusion. The vertical primitive
passes to the limit in distributions.

On the centered cell, every translate with $m\ne0$ in
\eqref{s-eq:periodic} has argument of length at least $c2^j|m|$.
Schwartz decay therefore gives
\begin{align*}
 |f_j(x_H)-f(2^jx_H)|+|g_j(x_H)-g(2^jx_H)|&\leqslant C2^{-3j},\\
 \|U_0(x_H,\cdot)\|_{\infty,z}
 &\leqslant C\sum_{j\geqslant j_0}2^{j/2}
     \big((1+2^j|x_H|)^{-3}+2^{-3j}\big)\\
 &\leqslant C+C\sum_{2^j|x_H|\leqslant1}2^{j/2}
           +C|x_H|^{-3}\sum_{2^j|x_H|>1}2^{-5j/2}\\
 &\leqslant C(1+|x_H|^{-1/2}).
\end{align*}
Conversely, disjointness of the vertical frequencies gives
\begin{equation}\label{s-eq:isolated-mode}
 \frac1{2\pi}\int_0^{2\pi}U_0(x_H,z)e^{-\mathrm i h_{j,2}z}\,dz
       =\sqrt{|\beta|/2}\,2^{j/2}f_j(x_H)e_2 .
\end{equation}
Fix a ball on which $|f|$ is bounded away from zero. On its dilate
by $2^{-j}$, for all large $j$, evenness gives
\[
 \frac1\pi\|U_0(x_H,\cdot)\|_{1,z}
 \geqslant \sqrt{|\beta|/2}\,2^{j/2}|f_j(x_H)|
 \geqslant c2^{j/2}.
\]
For large $\alpha$ choose $j$ so that $c2^{(j-1)/2}\leqslant\alpha<c2^{j/2}$.
The area of the dilated ball and the preceding upper bound give
\begin{align*}
 |\{x_H:\|U_0(x_H,\cdot)\|_{1,z}>\alpha\}|
 &\geqslant c4^{-j}\geqslant c'\alpha^{-4},\\
 |\{x_H:\|U_0(x_H,\cdot)\|_{\infty,z}>\alpha\}|
 &\leqslant C\alpha^{-4}.
\end{align*}
In particular, for finite $s$,
\[
 \int_1^\infty
 \left(\alpha^4|\{x_H:\|U_0(x_H,\cdot)\|_{1,z}>\alpha\}|\right)^{s/4}
 \frac{d\alpha}{\alpha}=\infty ,
 \qquad U_0\notin L_H^{4,s}L_z^1 .
\]

At the same height Parseval's identity gives
\[
 \pi^2\sum_k|\widehat U_0(k,h_{j,2})|^2
 =|\beta|2^{j-1}\|f_j\|_{2,H}^2
 \geqslant c2^j4^{-j}=c2^{-j}.
\]
The coefficient estimate gives the reverse bound for the whole
$j$th summand. Since $|k|+|h|\sim2^j$, orthogonality on the doubled
torus yields
\begin{equation}\label{s-eq:datum-sob-shell}
 \|U_0\|_{H^\sigma}^2\sim\sum_{j\geqslant j_0}2^{j(2\sigma-1)}
 \qquad(\sigma\geqslant0).
\end{equation}
Even reflection is bounded on $L^2$ and $H^1$ and hence on $H^{1/2}$,
so the divergence at $\sigma=1/2$ holds in the channel as well.
For bounded $\varphi$, subtracting its even extension changes
the coefficient in \eqref{s-eq:isolated-mode} by at most
$\|\varphi\|_\infty$. If $\partial_z(U_0-\varphi)\in L^2$, Parseval's
identity on the same dilated ball gives, for all large $j$,
\[
 \|\partial_z(U_0-\varphi)\|_2^2
 \geqslant c h_{j,2}^2 4^{-j}
       (c2^{j/2}-\|\varphi\|_\infty)^2
 \geqslant c h_{j,2}^2 2^{-j}\longrightarrow\infty ,
\]
a contradiction.
\end{proof}

\medskip\noindent\textbf{Comparison with the Navier--Stokes equations.}
On the doubled torus the extended field
$(U_0,w[U_0])$ is solenoidal, has mean zero and satisfies
\[
 \|(U_0,w[U_0])\|_3\leqslant C\sqrt{|\beta|}\,2^{-j_0/6}
\]
by \eqref{s-eq:small-tail}. For large $j_0$ the unforced incompressible
Navier--Stokes equations with unit viscosity have exactly one global
Leray--Hopf weak solution with this initial velocity.

Let $\Delta$ be the periodic Laplacian on the doubled torus,
with $\Delta^{-1}$ vanishing on constants. Following Kato \cite{Kato},
consider
\[
 V(t)=e^{t\Delta}(U_0,w[U_0])-\int_0^t
 e^{(t-s)\Delta}(\mathrm{Id}-\nabla\Delta^{-1}\operatorname{div})
 \operatorname{div}(V\otimes V)(s)\,ds
\]
in the norm $\sup_{t>0}(\|V(t)\|_3+t^{1/4}\|V(t)\|_6)$.
Up to time one the periodic Gaussian gives the $L^3$ to $L^6$
bound $Ct^{-1/4}$. Thereafter the nonzero modes decay exponentially.
Thus the heat term has norm at most $C\|(U_0,w[U_0])\|_3$. One
derivative contributes a factor $Ct^{-1/2}$ and the projection is
bounded on $L^3$. Since
\begin{align*}
 &\int_0^t\big((t-s)^{-1/2}+t^{1/4}(t-s)^{-3/4}\big)s^{-1/2}\,ds\\
 &\qquad=\int_0^1\big((1-s)^{-1/2}+(1-s)^{-3/4}\big)s^{-1/2}\,ds<\infty ,
\end{align*}
the integral term has norm at most $C\sup_{s>0}s^{1/2}\|V(s)\|_6^2$.
For large $j_0$ this bilinear estimate gives a contraction on the ball of
twice the heat norm. Moreover, for $S<\infty$,
\[
 \int_0^S\|V\otimes V\|_2^2\,dt
 \leqslant\int_0^S\|V\|_3^2\|V\|_6^2\,dt
 \leqslant C\int_0^S t^{-1/2}\,dt<\infty .
\]
At each nonzero frequency $\omega=(k,h)$, pairing the Fourier
equation with the conjugate coefficient of $V$ removes the projection
since $\omega\cdot\widehat V=0$. Hence
\[
 \tfrac12\frac d{dt}|\widehat V|^2+|\omega|^2|\widehat V|^2
 \leqslant |\omega|\,|\widehat V|\,|\widehat{V\otimes V}|
 \leqslant\tfrac12|\omega|^2|\widehat V|^2+\tfrac12|\widehat{V\otimes V}|^2 .
\]
Integrating, summing over a finite band above $R$ and passing to
the limit in its upper radius yields
\begin{align*}
 &\sup_{0\leqslant t\leqslant S}
    \sum_{|\omega|>R}|\widehat V(t,\omega)|^2+
    \int_0^S\sum_{|\omega|>R}|\omega|^2|\widehat V(t,\omega)|^2\,dt\\
 &\quad\leqslant C\sum_{|\omega|>R}|\widehat V(0,\omega)|^2
 +C\int_0^S\sum_{|\omega|>R}
       |\widehat{V\otimes V}(t,\omega)|^2\,dt
 \longrightarrow0\qquad(R\to\infty).
\end{align*}
Thus $V\in C([0,S];L^2)\cap L^2(0,S;H^1)$ and the equation gives
$\partial_t V\in L^2(0,S;H^{-1})$. For almost every $s$,
periodicity and $\operatorname{div}V=0$ give
\[
 (V\otimes V,\nabla V)=\tfrac12\int V\cdot\nabla|V|^2
 =-\tfrac12\int |V|^2\operatorname{div}V=0 .
\]
Testing with $V$ therefore yields
\[
 \tfrac12\|V(t)\|_2^2+\int_0^t\|\nabla V\|_2^2\,ds
 =\tfrac12\|V(0)\|_2^2+\int_0^t(V\otimes V,\nabla V)\,ds
 =\tfrac12\|V(0)\|_2^2 .
\]

For any Leray--Hopf weak solution $v$ of these equations put $a=v-V$.
The difference has zero mean. Testing the equations against
one another and using both energy relations gives
\begin{align*}
 \tfrac12\|a(t)\|_2^2+\int_0^t\|\nabla a\|_2^2\,ds
 &\leqslant \int_0^t ((a\cdot\nabla)a,V)\,ds\\
 &\leqslant \int_0^t\|a\|_6\|\nabla a\|_2\|V\|_3\,ds\\
 &\leqslant C\sup_{s>0}\|V(s)\|_3\int_0^t\|\nabla a\|_2^2\,ds .
\end{align*}
Here spatial smoothing of both equations justifies the cross tests.
Indeed, $V\otimes V\in L^2_tL^2$ pairs with $\nabla v$, and
\[
 \int_0^S\|(v\cdot\nabla)v\|_{3/2}\,ds
 \leqslant\left(\int_0^S\|v\|_6^2\,ds\right)^{1/2}
          \left(\int_0^S\|\nabla v\|_2^2\,ds\right)^{1/2}<\infty .
\]
The smoothed $V$ converges in $L^3$ for almost every $s$ and stays
bounded in $L^\infty_tL^3$, so dominated convergence applies to the
second pairing. The last inequality uses $\|a\|_6\leqslant C\|\nabla a\|_2$.
For large $j_0$,
\[
 C\sup_{s>0}\|V(s)\|_3\leqslant C\sqrt{|\beta|}\,2^{-j_0/6}
 \leqslant\tfrac12,\qquad
 \|a(t)\|_2^2+\int_0^t\|\nabla a\|_2^2\,ds\leqslant0 .
\]

By uniqueness $V$ inherits the even horizontal and odd vertical
symmetries. Its restriction is the unique Leray--Hopf weak solution in the
channel with the wall conditions in \eqref{eq:pe}. Indeed, reflecting a
channel solution with these parities doubles its energy inequality.
Only the part of a solenoidal test field with the same parities
contributes, and its restriction has zero normal component.
Conversely, a smooth solenoidal channel test field tangent to the
walls extends by reflection to a solenoidal Lipschitz field.
Periodic mollification preserves the divergence constraint and
allows this test in the doubled problem.

For the primitive equations the energy of the difference controls
only its horizontal component. Even for this fixed $U_0$, the
corresponding trilinear form is unbounded on the unit ball of
compatible horizontal fields in $H^1$. Indeed, take
\[
 \varphi=f_j\cos z\,e_1+
     2^{-j}f_j\partial_1 f_j\cos((h_{j,2}+1)z)\,e_2 .
\]
It has zero vertical mean. By \eqref{s-eq:periodic},
$\|\nabla_H^d f_j\|_p\leqslant C2^{j(d-2/p)}$ for $d=0,1,2$,
$2\leqslant p\leqslant\infty$. Hence
\begin{align*}
 \|\nabla\varphi\|_2
 &\leqslant C\|f_j\|_{H^1}
   +C2^{-j}\big(\|\nabla_H(f_j\partial_1 f_j)\|_2
                 +(h_{j,2}+1)\|f_j\partial_1 f_j\|_2\big)\\
 &\leqslant C+C2^{-j}\big(\|\nabla_H f_j\|_4^2
       +\|f_j\|_\infty\|\nabla_H^2 f_j\|_2
       +2^j\|f_j\|_\infty\|\partial_1 f_j\|_2\big)\leqslant C,\\
 w[\varphi]&=-\partial_1 f_j\sin z
 -\frac{2^{-j}\partial_2(f_j\partial_1 f_j)}{h_{j,2}+1}
             \sin((h_{j,2}+1)z),\\
 \|\nabla w[\varphi]\|_2&\geqslant c\|\partial_1^2 f_j\|_2
 \sim 2^{2j}\|f_j\|_2\sim 2^j .
\end{align*}
The last line uses orthogonality in $z$ and the Fourier support of $f_j$.
For each summand in $\varphi$ the two self-interactions have the
same coefficient multiplying $\cos^2$ and $\sin^2$, so their sum
has height zero. The cross terms have heights $h_{j,2}$ and $h_{j,2}+2$.
In the second component,
\begin{align*}
 &\frac2\pi\int_0^\pi
 \big((\varphi\cdot\nabla_H+w[\varphi]\partial_z)\varphi\big)
 \cdot e_2\cos(h_{j,2}z)\,dz\\
 &\qquad=2^{-j-1}\big[f_j\partial_1(f_j\partial_1 f_j)
                  +(h_{j,2}+1)f_j(\partial_1 f_j)^2\big],
\end{align*}
where the second term comes from
$(-\partial_1 f_j\sin z)\partial_z(\varphi\cdot e_2)$.
Only this cosine coefficient in the second component pairs with
$U_0$ in \eqref{s-eq:datum-paper}. Since
\[
 \int_{\Omega_H} f_j^2\partial_1(f_j\partial_1 f_j)\,dx_H
 =-\int_{\Omega_H}\partial_1(f_j^2)f_j\partial_1f_j\,dx_H
 =-2\int_{\Omega_H}f_j^2(\partial_1 f_j)^2\,dx_H ,
\]
it follows that
\begin{align*}
 &\big((\varphi\cdot\nabla_H+w[\varphi]\partial_z)\varphi,U_0\big)\\
 &\quad=\frac{\pi\sqrt{2|\beta|}}4\,2^{-j/2}
 \int_{\Omega_H}\!\left[f_j^2\partial_1(f_j\partial_1 f_j)
                  +(h_{j,2}+1)f_j^2(\partial_1 f_j)^2\right]dx_H\\
 &\quad=\frac{\pi\sqrt{2|\beta|}}4\,2^{-j/2}(h_{j,2}-1)
             \int_{\Omega_H}f_j^2(\partial_1 f_j)^2\,dx_H
 \sim 2^{j/2}.
\end{align*}
Here rescaling the centered cell in \eqref{s-eq:periodic} and using
Schwartz decay give
\[
 \int_{\Omega_H} f_j^2(\partial_1 f_j)^2\,dx_H
 \longrightarrow\int_{\mathbb R^2}f^2(\partial_1 f)^2\,dY>0 .
\]
For each fixed $j$ the strong $L^2$ trace now gives
\[
 \lim_{t\downarrow0}
 \big((\varphi\cdot\nabla_H+w[\varphi]\partial_z)\varphi,u(t)\big)
 =\big((\varphi\cdot\nabla_H+w[\varphi]\partial_z)\varphi,U_0\big)
 \geqslant c2^{j/2}
\]
for all large $j$. Hence no bound by $C\|\nabla\varphi\|_2^2$ holds
uniformly near zero, however small the initial $L^3$ norm.

\subsection{Idea of the proof}

\noindent\textbf{Cancellation of the low modes.}
For the two profiles in \eqref{s-eq:datum-paper} write
\begin{align}
 A_0(f,g)&=(e^{\mathrm{i}z}f+e^{-\mathrm{i}z}g)e_1,&
 A_1(f,g)&=(e^{-\mathrm{i}z}f-e^{\mathrm{i}z}g)e_1,\notag\\
 A_2(f,g)&=\sqrt{2}f e_2,& A_3(f,g)&=\sqrt{2}g e_2.
 \label{s-eq:envelopes}
\end{align}
Then
\begin{equation}\label{s-eq:complex-datum}
 U_0=\sqrt{|\beta|}\sum_{j\geqslant j_0}2^{j/2}\sum_{l=0}^3
    \operatorname{Re}\big[e^{\mathrm i h_{j,l}z}
        A_l(f_j,\operatorname{sgn}(\beta)g_j)\big].
\end{equation}
The pairs $h_{j,0}\pm1$ and $h_{j,1}\pm1$ in the square of the first
component give, respectively,
\[
 \beta 2^j f_j g_j\cos(2z),\qquad -\beta 2^j f_j g_j\cos(2z).
\]
All other nonzero differences at scale $j$ are at least
$\lfloor2^{j/2}\rfloor-2$. The two components have disjoint vertical
frequencies and equal mean squares. For real $f,g$,
\[
 \tfrac12\sum_l\operatorname{Re}(A_l\otimes A_l^*)
 =\tfrac12\begin{pmatrix}
 |e^{\mathrm iz}f+e^{-\mathrm iz}g|^2+
 |e^{-\mathrm iz}f-e^{\mathrm iz}g|^2&0\\
 0&2f^2+2g^2
 \end{pmatrix}
 =(f^2+g^2)\mathrm{Id}.
\]
Thus $\Prh$ removes the horizontal divergence of the mean stress,
\[
 \Prh\operatorname{div}_H\big[|\beta|2^j(f_j^2+g_j^2)\mathrm{Id}\big]
 =|\beta|2^j\Prh\nabla_H(f_j^2+g_j^2)=0 .
\]
Horizontal diffusion preserves both cancellations. For $0\leqslant t\leqslant C4^{-j}$
the vertical heat factors satisfy
\[
 \big|e^{-t(h_{j,l}\pm1)^2}-e^{-t4^j}\big|
 \leqslant t\big|(h_{j,l}\pm1)^2-4^j\big|
 \leqslant C4^{-j}2^j2^{j/2}=C2^{-j/2}.
\]

\medskip\noindent\textbf{The first variation of the stress.}
Measure horizontal frequencies in units of $2^j$ and time in
units of $4^{-j}$. In these units $2^{-j}h_{j,l}\to1$.
In the linearized equation a slowly varying vertical velocity
advects one oscillation. The resulting fast mode interacts with
the other oscillation. To see why the preceding cancellation
does not persist, use
\[
  2\sin((h\pm1)z)\cos((h\mp1)z)=\sin(2hz)\pm\sin(2z).
\]
Differentiation in the transport term changes the first cosine
to a sine. In the pair centered at $h_{j,1}$ the two shifts
are interchanged and the coefficient of $g_j$ changes sign.
Thus the contributions to $\sin(2z)$ from the two pairs now
add for a fixed order of the profiles. Interchanging $f_j$ and
$g_j$ reverses this sign. It remains to see why diffusion
distinguishes these two orders.

For the incoming horizontal frequency $e_1$, the two orders give
\[
 e_1\xrightarrow{\,-3e_1/8\,}\tfrac58e_1
    \xrightarrow{\,-e_1/8\,}\tfrac12e_1,\qquad
 e_1\xrightarrow{\,-e_1/8\,}\tfrac78e_1
    \xrightarrow{\,-3e_1/8\,}\tfrac12e_1 .
\]
Let the shifts occur at times $\tau<s$. Between them the intermediate
mode and the second profile diffuse together. The horizontal
decay rates are $(5/8)^2+(1/8)^2=26/64$ and $(7/8)^2+(3/8)^2=58/64$.
Including the limiting vertical decay of both factors gives
\[
 e^{-(2+26/64)(s-\tau)}-e^{-(2+58/64)(s-\tau)}
     =e^{-(2+26/64)(s-\tau)}(1-e^{-(s-\tau)/2})>0 .
\]
This explains the choice of the two horizontal frequencies in $f,g$.

At the next larger spatial scale the output $e_1/2$ is again $e_1$
in the new units. Section~\ref{s-sec:datum} compares the linearized
evolution on each diffusion interval with a single operator on the
plane. Following the two orders through successive intervals gives
a choice of real parameters for which this operator has an expanding
subspace (Section~\ref{s-spec-section}). This subspace permits the
prescription of an observation at a positive time in
Section~\ref{s-sec:sequences}. On $[4^{-n-1},4^{-n}]$ the correction
to the heat flow is $O(2^{-\alpha n})$ in a weighted Fourier norm for
each $\alpha<1/2$. Recovering the vertical velocity costs one
horizontal derivative and gives
\[
 \|w[u-e^{t\Delta}U_0]\|_{L_H^pL_z^\infty}
 \leqslant C_\alpha 2^{n(1-2/p-\alpha)}\qquad(2\leqslant p<4).
\]
For each $2\leqslant p<4$ the right-hand side tends to zero provided
$1-2/p<\alpha<1/2$. This accounts for the range of exponents needed
in the iteration.

\section{Evolution on a diffusion interval}\label{s-sec:datum}

On $I_n=[4^{-n-1},4^{-n}]$, a perturbation of order one at low
vertical frequencies can generate oscillations of order $2^{n/2}$
at frequencies comparable to $2^n$. Their product with the heat flow
is of order $2^n$. A single weight in the vertical frequency
controls both interactions.

\subsection{The rescaled equations}\label{s-sec:physical-slabs}
For $n\geqslant0$ set
\[
 t_n=4^{-n-1},\quad s=4^nt,\quad Y=2^nx_H,\quad
 \xi=2^{-n}k,\quad h\in\mathbb Z,\quad
 \lambda=\lambda(\xi,h)=|\xi|^2+4^{-n}h^2.
\]
Then $t\in I_n$ corresponds to $1/4\leqslant s\leqslant1$.
Since $k\cdot x_H=\xi\cdot Y$, the same hat denotes the Fourier
coefficient at $k$ in $x_H$ and at $\xi$ in $Y$. The equation becomes
\begin{equation}\label{s-eq:physical-vertex}
 \begin{aligned}
 (\partial_s-\Delta_Y-4^{-n}\partial_z^2)u&=\mathcal B(u,u),\\
 \mathcal B(u,v)&=-2^{-n}\Prh\big[\operatorname{div}_Y(u\otimes v)
                                      +\partial_z(W[u]v)\big],\\
 \widehat{W[u]}(\xi,h)&=-\xi\cdot\widehat u(\xi,h)/h\quad(h\ne0),
 \qquad \widehat{W[u]}(\xi,0)=0 .
 \end{aligned}
\end{equation}
Here the horizontal derivative contracts the first factor. In the
$Y$ variables the symbol $\Prh_{\xi,h}$ of $\Prh$ is the identity
except at $h=0$, $\xi\ne0$, where it is the orthogonal projection
onto $\xi^\perp$. The evolution on arrays requires only evenness
in $z$. Indeed, if $u$ is even, then $W[u]$ is odd and
\[
 \operatorname{div}_Yu+\partial_z W[u]=\operatorname{div}_Y\bar u,\qquad
 (\partial_s+|\xi|^2)(\xi\cdot\widehat{\bar u})=0 .
\]
Consequently compatibility is preserved, and in this case
$W[u]=2^{-n}w[u]$.

Call the vertical frequency $h$ the height. To retain the decay
of $1/|h|$ in $W[u]$ at large heights, let $Z_n$ consist of the even
fields in $z$ with finite norm given by
\[
 a_\infty(h)=\frac{1+|h|}{1+\log(1+|h|)},\qquad
 a_n(h)=\min\{2^{n/2},a_\infty(h)\},
\]
\[
 \|v\|_{Z_n}=\sum_h\frac1{a_n(h)}
 \max\left\{\|\widehat v(\cdot,h)\|_{\ell^1},
     4|D_{0,n}|^{-1/2}\|\widehat v(\cdot,h)\|_{\ell^2}\right\}.
\]
The weights satisfy
\[
 c\sqrt{1+|h|}\leqslant a_\infty(h),\qquad
 a_n(2h)\leqslant 2a_n(h),\qquad
 \frac{a_n(h)}{|h|}\leqslant \frac{2}{1+\log(1+|h|)}\quad(h\ne0).
\]
Indeed $x/(1+\log x)$ is increasing for $x\geqslant1$ and
$(1+\log x)/\sqrt x$ is bounded there.
Both horizontal norms use counting measure. Spreading each mass
$\widehat v(2^{-n}k,h)$ uniformly over $D_{k,n}$ gives, for $p=1,2$,
\[
 \left(\sum_k\int_{D_{k,n}}
 \left|\frac{\widehat v(2^{-n}k,h)}{|D_{0,n}|}\right|^p\,d\xi\right)^{1/p}
 =|D_{0,n}|^{1/p-1}\|\widehat v(\cdot,h)\|_{\ell^p}.
\]
The factor $4$ on the $L^2$ norm of this density makes the free
evolution a contraction after rescaling (Lemma~\ref{s-lem:cmp-free}).
The same norm applies to majorants without symmetry. For real fields
$\widehat v(-\xi,-h)=\widehat v(\xi,h)^*$.

\medskip\noindent\textbf{Heat estimates.}
For $v\in C(I;Z_n)$ on $I\subset[1/4,1]$ set
\[
 \|v\|_I=\sup_{s\in I}\|v(s)\|_{Z_n}
        +\left(\int_I\|\sqrt\lambda\,v(s)\|_{Z_n}^2\,ds\right)^{1/2}.
\]
Functions of $\lambda$ act by Fourier multiplication. The space
of such $v$ with finite norm is complete since the two limits of
a Cauchy sequence agree coefficientwise after multiplication by
$\sqrt\lambda$. Write $\|\cdot\|$ for $\|\cdot\|_{Z_n}$. If $I$ starts
at $\tau$, then for $p=1,2$ and each $h$,
\[
 \|\sqrt\lambda\, e^{-(s-\tau)\lambda}\widehat v(\tau,\cdot,h)\|_{L^2_s(I;\ell^p)}
 \leqslant
 \left\|\left(\int_0^\infty\lambda e^{-2s\lambda}\,ds\right)^{1/2}
         \widehat v(\tau,\cdot,h)\right\|_{\ell^p}
 \leqslant 2^{-1/2}\|\widehat v(\tau,\cdot,h)\|_{\ell^p}
\]
by Minkowski for $p=1$ and Fubini for $p=2$. Bound the square
of the maximum by the sum of the squares before integrating in $s$.
The resulting bound at height $h$, before division by $a_n(h)^2$, is
\[
 \tfrac12\left(\|\widehat v(\tau,\cdot,h)\|_{\ell^1}^2+
 \frac{16}{|D_{0,n}|}\|\widehat v(\tau,\cdot,h)\|_{\ell^2}^2\right)
 \leqslant\max\left\{\|\widehat v(\tau,\cdot,h)\|_{\ell^1}^2,
 \frac{16}{|D_{0,n}|}\|\widehat v(\tau,\cdot,h)\|_{\ell^2}^2\right\}.
\]
Taking square roots and summing with weight $1/a_n(h)$ outside
$L^2_s$ gives
\begin{align*}
 \|\sqrt\lambda\,e^{-(s-\tau)\lambda}v(\tau)\|_{L^2(I;Z_n)}
 &\leqslant\|v(\tau)\|,\\
 \|e^{-(s-\tau)\lambda}v(\tau)\|_I
 &\leqslant\|v(\tau)\|+\|v(\tau)\|=2\|v(\tau)\|.
\end{align*}
Applying the second bound from each forcing time yields
\begin{equation}\label{s-eq:heat-YN-bound}
 (\partial_s+\lambda)v=\varphi
 \quad\Longrightarrow\quad
 \|v\|_I\leqslant2\left(\|v(\tau)\|+\int_I\|\varphi\|\,ds\right).
\end{equation}
Continuity follows first for finite Fourier sums and then by this estimate.

\medskip\noindent\textbf{The quadratic term.}
For the two inputs $(\eta,h_1)$ and $(\xi-\eta,h)$, the weighted
horizontal multiplier satisfies
\[
 2^{-n}|\xi|\frac{a_n(h_1)a_n(h)}{a_n(h_1+h)}
 \leqslant 2^{-n}|\xi|\,2^{n/2}2^{n/2}=|\xi|.
\]
The vertical term vanishes for $h_1=0$. Otherwise
\[
 \frac{a_n(h_1)a_n(h)}{2^n a_n(h_1+h)}
        \frac{|h_1+h|}{|h_1|}
 \leqslant
 \begin{cases}
 3,& |h|\leqslant2|h_1|,\\
 C2^{-n}|h|,& |h|>2|h_1|,
 \end{cases}
\]
since in the second case $|h|<2|h_1+h|$ gives
$a_n(h)\leqslant2a_n(h_1+h)$ and $a_n(h_1)/|h_1|\leqslant2$.
Consequently the two multipliers together, after division by the
output weight, are bounded by
\begin{align*}
 &|\xi|+C|\eta|(1+2^{-n}|h|)\\
 &\qquad\leqslant C\big(\sqrt{\lambda(\eta,h_1)}
       +\sqrt{\lambda(\xi-\eta,h)}
       +\sqrt{\lambda(\eta,h_1)}\sqrt{\lambda(\xi-\eta,h)}\big).
\end{align*}
At each pair of heights Young's inequality gives, in particular,
\[
 \frac4{|D_{0,n}|^{1/2}}
 \big\||\widehat u(\cdot,h_1)|*|\widehat v(\cdot,h)|\big\|_{\ell^2}
 \leqslant\|\widehat u(\cdot,h_1)\|_{\ell^1}
          \frac4{|D_{0,n}|^{1/2}}\|\widehat v(\cdot,h)\|_{\ell^2}.
\]
Applying this and $\ell^1*\ell^1\subset\ell^1$ to the three products
above and summing over the heights gives
\[
 \|\mathcal B(u,v)\|
 \leqslant C\big(\|\sqrt\lambda\,u\|\,\|v\|
           +\|u\|\,\|\sqrt\lambda\,v\|+
            \|\sqrt\lambda\,u\|\,\|\sqrt\lambda\,v\|\big).
\]
In time, Cauchy--Schwarz gives
\begin{align*}
 \int_I\|\sqrt\lambda\,u\|\,\|v\|\,ds
 &\leqslant\sqrt{|I|}\,\|\sqrt\lambda\,u\|_{L^2(I;Z_n)}
             \sup_{s\in I}\|v(s)\|
 \leqslant\sqrt{|I|}\,\|u\|_I\|v\|_I,\\
 \int_I\|\sqrt\lambda\,u\|\,\|\sqrt\lambda\,v\|\,ds
 &\leqslant\|\sqrt\lambda\,u\|_{L^2(I;Z_n)}
           \|\sqrt\lambda\,v\|_{L^2(I;Z_n)}
 \leqslant\|u\|_I\|v\|_I .
\end{align*}
Interchanging $u,v$ in the first bound and adding yields
\begin{equation}\label{s-eq:phys-bilinear}
 \int_I\|\mathcal B(u,v)\|\,ds
 \leqslant C(2\sqrt{|I|}+1)\|u\|_I\|v\|_I .
\end{equation}

\subsection{Perturbations of the heat flow}
Write $L=e^{t\Delta}U_0$ in the rescaled variables. A carrier is
one signed vertical oscillation in \eqref{s-eq:complex-datum} after
heat evolution. The $j$th packet denotes the $j$th summand of
\eqref{s-eq:datum-paper} or its heat evolution.
For $\mu=2^{j-n}$ the carrier frequencies satisfy
\[
 |\xi_c|\leqslant C\mu,\qquad \big||h_c|-h_{j,l}\big|\leqslant1,\qquad
 |h_c|\sim 2^j.
\]
At each such height the horizontal Fourier coefficients $A$ have
at most $C/|D_{0,j}|$ nonzero entries. By \eqref{s-eq:profiles}
and the heat factor,
\[
 \|A\|_{\ell^\infty}\leqslant C2^{j/2}|D_{0,j}|e^{-c\mu^2},
 \qquad \|A\|_{\ell^p}\leqslant C|D_{0,j}|^{-1/p}\|A\|_{\ell^\infty}
 \quad(p=1,2).
\]
This gives
\begin{equation}\label{s-eq:carrier-l1l2}
 \|A\|_{\ell^1}+|D_{0,j}|^{-1/2}\|A\|_{\ell^2}
 \leqslant C2^{j/2}e^{-c\mu^2}.
\end{equation}

\noindent\textbf{The stress of the heat flow.}
Take two carriers at scales $i\geqslant j$ and put $\mu=2^{i-n}$.
The multiplier in either order has size at most $C2^{i-2n}$ since
both ratios $|\xi_c|/|h_c|$ are at most $C2^{-n}$. Place the
higher scale in $\ell^2$ for the second norm. Since
$(|D_{0,i}|/|D_{0,n}|)^{1/2}=\mu^{-1}$,
\eqref{s-eq:carrier-l1l2} gives before division by the output weight
\begin{equation}\label{s-eq:phys-res-scale}
 C2^{i-2n}(1+\mu^{-1})2^{(i+j)/2} e^{-c\mu^2}
 =C\mu(1+\mu)e^{-c\mu^2}2^{(j-i)/2}.
\end{equation}
Except for opposite signs of the same label $l$ at $i=j$, the
output height has modulus at least $c2^{i/2}$. Indeed distinct
centers at scale $i$ differ by at least $\lfloor2^{i/2}\rfloor$,
and different scales are separated by at least $c2^i$.
At any such output height $h$, monotonicity gives
\[
 \frac1{a_n(h)}
 =\max\left\{2^{-n/2},\frac{1+\log(1+|h|)}{1+|h|}\right\}
 \leqslant 2^{-n/2}+C(1+i)2^{-i/2}.
\]
Since $i=n+\log_2\mu$, these pairs contribute at most
\begin{align*}
 &C\sum_i\mu e^{-c\mu^2}\big((1+i)2^{-i/2}+2^{-n/2}\big)
             \sum_{j\leqslant i}2^{(j-i)/2}\\
 &\qquad\leqslant C2^{-n/2}\sum_{\mu\in 2^{\mathbb Z}}
          \big(\sqrt\mu(1+n+|\log\mu|)+\mu\big)e^{-c\mu^2}
 \leqslant C(1+n)2^{-n/2}.
\end{align*}
At heights $0,\pm2$ replace the vertical heat factors at scale
$i$ by $e^{-s\mu^2}$ and sum the opposite signs before taking
absolute values. By the tensor identity following
\eqref{s-eq:complex-datum}, the horizontal stress vanishes at
heights $\pm2$, and its mean at $t=4^{-n}s$, $x_H=2^{-n}Y$ equals
\[
 |\beta|2^i e^{-2s\mu^2}
 \big((e^{t\Delta_H}f_i)^2+(e^{t\Delta_H}g_i)^2\big)\mathrm{Id}.
\]
Thus $\Prh\operatorname{div}_Y$ annihilates all three coefficients.
Each pair satisfies $|h^2-4^i|+|(h')^2-4^i|\leqslant C2^{3i/2}$.
The mean value theorem therefore gives
\[
 |e^{-s(h^2+(h')^2)/4^n}-e^{-2s\mu^2}|
 \leqslant s4^{-n}|h^2+(h')^2-2\cdot4^i|e^{-c\mu^2}
 \leqslant C4^{-n}2^{3i/2}e^{-c\mu^2}
 =C2^{-n/2}\mu^{3/2}e^{-c\mu^2}.
\]
For the vertical flux at $0,\pm2$ keep the derivative on the product, giving
$2^{-n}|h+h'||\xi_c|/|h_c|\leqslant C4^{-n}$.
Using \eqref{s-eq:phys-res-scale} without the heat factor for the
first error and with the extra factor $2^{-i}$ for the second gives
\begin{align*}
 &C\sum_{i\geqslant j_0}\mu(1+\mu)e^{-c\mu^2}
       (2^{-n/2}\mu^{3/2}+2^{-i})\\
 &\qquad\leqslant C2^{-n/2}
    +C2^{-n}\left(\sum_{j_0\leqslant i\leqslant n}1
                   +\sum_{i>n}(1+\mu)e^{-c\mu^2}\right)
 \leqslant C\big(2^{-n/2}+(1+n)2^{-n}\big),
\end{align*}
where $\mu 2^{-i}=2^{-n}$. Consequently,
\begin{equation}\label{s-eq:phys-residual}
 \sup_{1/4\leqslant s\leqslant1}\|\mathcal B(L,L)\|
 \leqslant C(1+n)2^{-n/2}.
\end{equation}

\noindent\textbf{The linear terms.}
Return to $\mu=2^{j-n}$. In convolutions with a perturbation put
the carrier in $\ell^1$ for both horizontal norms.
Let $A$ be the coefficient of a carrier at $(\xi_c,h_c)$ and $v$ an
input coefficient at $(\eta,h_1)$. Put $\xi=\eta+\xi_c$ and
$h_2=h_1+h_c$. The two orders in
\eqref{s-eq:physical-vertex} give
\begin{equation}\label{s-eq:cmp-weighted-vertex}
 -\mathrm i\,2^{-n}\Prh_{\xi,h_2}
 \left[\left(\xi\cdot A-\frac{h_2}{h_c}\xi_c\cdot A\right)v
       +\left(\xi\cdot v-\frac{h_2}{h_1}\eta\cdot v\right)A\right],
\end{equation}
omitting the fraction with $h_1$ if $h_1=0$. For $\lambda=\lambda(\eta,h_1)$
the bound $|\xi_c|/|h_c|\leqslant C2^{-n}$ gives
\[
 |\xi|+\frac{|h_2|}{|h_c|}|\xi_c|
 \leqslant C(\mu+\sqrt\lambda),\qquad
 \frac{|h_2|}{|h_1|}|\eta|\leqslant
 C\left(1+\frac{|h_c|}{1+|h_1|}\right)\sqrt\lambda\quad(h_1\ne0).
\]
By \eqref{s-eq:carrier-l1l2}, the resulting bound in either
horizontal norm, including the weights, is
\begin{equation}\label{s-eq:phys-cross-symbol}
 C e^{-c\mu^2}(\mu+\sqrt\lambda)\,2^{j/2-n}
 \frac{a_n(h_1)}{a_n(h_2)}
 \left(1+\frac{|h_c|}{1+|h_1|}\right).
\end{equation}
In all cases $2^{j/2-n}a_n(h_1)\leqslant\sqrt\mu$.
If $2|h_1|\geqslant|h_c|$, the parenthesis in \eqref{s-eq:phys-cross-symbol}
is at most $3$. Otherwise $|h_2|\geqslant |h_c|/2$, so
$a_n(h_2)\geqslant c\min(2^{j/2},2^{n/2})$ and
\[
  2^{j/2-n}\frac{a_n(h_1)}{a_n(h_2)}\frac{|h_c|}{1+|h_1|}
  \leqslant \frac{C2^{3j/2-n}}{\min(2^{j/2},2^{n/2})(1+\log(1+|h_1|))}
  \leqslant \frac{C\mu(1+\sqrt\mu)}{1+\log(1+|h_1|)} .
\]
Together these give
\begin{equation}\label{s-eq:three-regimes}
 2^{j/2-n}\frac{a_n(h_1)}{a_n(h_2)}
       \left(1+\frac{|h_c|}{1+|h_1|}\right)
 \leqslant C\sqrt\mu(1+\mu)
       \left(\frac1{a_n(h_2)}+\frac1{1+\log(1+|h_1|)}\right).
\end{equation}
For each $h_c$ the map $h_1\mapsto h_1+h_c$ is a translation. Young's inequality in
$\xi$ and summation in $h_1$ therefore give
\[
 \|\mathcal B(L,v)+\mathcal B(v,L)\|
 \leqslant C\sum_\mu\sqrt\mu\,e^{-c\mu^2}
             \big(\|v\|+\|\sqrt\lambda\,v\|\big).
\]
Here and below $c$ may decrease to absorb powers of $1+\mu$.
Summing over dyadic $\mu$ and using
\[
 \int_I(\|v\|+\|\sqrt\lambda\,v\|)\,ds
 \leqslant |I|\sup_{s\in I}\|v(s)\|
          +\sqrt{|I|}\,\|\sqrt\lambda\,v\|_{L^2(I;Z_n)}
 \leqslant\sqrt{|I|}\,\|v\|_I
\]
gives
\begin{equation}\label{s-eq:linear-carrier-YN}
 \int_I\|\mathcal B(L,v)+\mathcal B(v,L)\|\,ds
 \leqslant C\sqrt{|I|}\,\|v\|_I .
\end{equation}

\medskip\noindent\textbf{The exit map.}
For small $x_n\in Z_n$ write $u=L+r[x_n]$, where
\[
 (\partial_s-\Delta_Y-4^{-n}\partial_z^2)r
   =\mathcal B(L,r)+\mathcal B(r,L)+\mathcal B(L,L)+\mathcal B(r,r),
 \qquad r(1/4)=x_n.
\]
For $n\geqslant1$ set $Y\mapsto Y/2$, $\xi\mapsto2\xi$ at $t_{n-1}$. Define the exit map into $Z_{n-1}$ by
\[
 \widehat{\Phi_n(x_n)}(2\xi,h)=\widehat{r[x_n]}(1,\xi,h).
\]
Denote by $M_n$ the exit map with only the terms linear in $r$ retained.
Relabeling costs at most $\sqrt2$ since $a_n\leqslant\sqrt2\,a_{n-1}$
and $|D_{0,n-1}|=4|D_{0,n}|$.
In the following proposition $I=[1/4,1]$.
\begin{proposition}\label{s-prop:physical-slab}
For sufficiently small $\delta_0>0$, all large $n$ and
$\|x_n\|,\|x_n'\|\leqslant\delta_0$, the perturbation equation has a unique
solution in a fixed small ball in the norm $\|\cdot\|_I$, and
\begin{align}
 \|r[x_n]\|_{I}&\leqslant C(\|x_n\|+(1+n)2^{-n/2}),\label{s-eq:phys-trajectory}\\
 \|r[x_n]-r[x_n']\|_{I}&\leqslant C\|x_n-x_n'\|,\label{s-eq:slab-lip}\\
 \|\Phi_n(0)\|&\leqslant C(1+n)2^{-n/2},\label{s-eq:phys-tangent}\\
 \|\Phi_n(x_n)-\Phi_n(x_n')-M_n(x_n-x_n')\|
 &\leqslant C((1+n)2^{-n/2}+\|x_n\|+\|x_n'\|)\|x_n-x_n'\|.\label{s-eq:phys-quadratic}
\end{align}
The bounds are uniform in $n,j_0$ and finite sums of complete scales
in \eqref{s-eq:datum-paper}, with constants depending only on the profiles and $\beta$.
\end{proposition}
\begin{proof}
For the linear equation defining $M_n$ with added forcing $\varphi$,
\eqref{s-eq:heat-YN-bound} and \eqref{s-eq:linear-carrier-YN} give
\[
 \|v\|_{[\tau,d]}
 \leqslant2\left(\|v(\tau)\|+\int_\tau^d\|\varphi\|\,ds\right)
       +2C\sqrt{d-\tau}\,\|v\|_{[\tau,d]} .
\]
Partition $I$ into a fixed number of intervals with
$2C\sqrt{d-\tau}\leqslant1/2$. On each interval the Neumann series
converges and
\[
 \|v(d)\|\leqslant\|v\|_{[\tau,d]}
 \leqslant4\left(\|v(\tau)\|+\int_\tau^d\|\varphi\|\,ds\right).
\]
Iterating and summing the interval norms yields
\begin{equation}\label{s-eq:slab-lin-est}
 \|v\|_I\leqslant C\left(\|v(1/4)\|+\int_I\|\varphi\|\,ds\right).
\end{equation}
Set $v(1/4)=x_n$, $\varphi=\mathcal B(L,L)+\mathcal B(r,r)$.
By \eqref{s-eq:phys-residual} and \eqref{s-eq:phys-bilinear},
\[
 \begin{aligned}
 \|v\|_{I}&\leqslant C(\|x_n\|+(1+n)2^{-n/2}+\|r\|_{I}^2),\\
 \|v-v'\|_{I}&\leqslant C\|x_n-x_n'\|
  +C(\|r\|_{I}+\|r'\|_{I})\|r-r'\|_{I}.
 \end{aligned}
\]
Choose $8C^2\delta_0\leqslant1/2$ and $(1+n)2^{-n/2}\leqslant\delta_0$.
For $\|r\|_I,\|r'\|_I\leqslant4C\delta_0$,
\[
 \|v\|_I\leqslant 2C\delta_0+C(4C\delta_0)^2\leqslant4C\delta_0,
 \qquad C(\|r\|_I+\|r'\|_I)\leqslant8C^2\delta_0\leqslant\tfrac12 .
\]
Thus $r\mapsto v$ is a contraction for fixed $x_n$. At the fixed
points, moving the last terms to the left gives
\eqref{s-eq:phys-trajectory} and \eqref{s-eq:slab-lip}. In particular, \eqref{s-eq:phys-trajectory} with $x_n=0$ gives
\[
 \|\Phi_n(0)\|\leqslant\sqrt2\,\|r[0]\|_I\leqslant C(1+n)2^{-n/2},
\]
which proves \eqref{s-eq:phys-tangent}. Subtracting the homogeneous
linear solution with datum $x_n-x_n'$ from $r[x_n]-r[x_n']$ leaves
zero initial value. Hence \eqref{s-eq:slab-lin-est}, relabeling at exit
and \eqref{s-eq:phys-bilinear} yield
\begin{align*}
 &\|\Phi_n(x_n)-\Phi_n(x_n')-M_n(x_n-x_n')\|\\
 &\quad\leqslant C\int_I\|\mathcal B(r[x_n]-r[x_n'],r[x_n])
                  +\mathcal B(r[x_n'],r[x_n]-r[x_n'])\|\,ds\\
 &\quad\leqslant C(\|r[x_n]\|_I+\|r[x_n']\|_I)
                    \|r[x_n]-r[x_n']\|_I\\
 &\quad\leqslant C\big((1+n)2^{-n/2}+\|x_n\|+\|x_n'\|\big)
                         \|x_n-x_n'\|
\end{align*}
by \eqref{s-eq:phys-trajectory} and \eqref{s-eq:slab-lip}. This proves
\eqref{s-eq:phys-quadratic}.
\end{proof}
\noindent\textbf{Smoothing.}
On $I=[1/4,1]$ the same argument with $m(s)=s-1/4$ or $m(s)=1/4$ gives
\begin{equation}\label{s-eq:smoothing}
 \|e^{m(s)\sqrt\lambda}r[x_n]\|_I
 \leqslant C\big(\|e^{m(1/4)\sqrt\lambda}x_n\|+(1+n)2^{-n/2}\big)
\end{equation}
when the weighted initial norm is sufficiently small. Indeed
\[
 e^{(m(s)-m(\tau))\sqrt\lambda-(s-\tau)\lambda}
 \leqslant e^{(s-\tau)/2}e^{-(s-\tau)\lambda/2},
 \qquad \tau\leqslant s .
\]
Substitution of $\int_0^\infty\lambda e^{-s\lambda}\,ds\leqslant1$
in the proof of \eqref{s-eq:heat-YN-bound} gives on $[\tau,d]\subset I$
\begin{align*}
 \|e^{m(s)\sqrt\lambda}v\|_{[\tau,d]}
 &\leqslant (1+\sqrt2)e^{1/2}
 \left(\|e^{m(\tau)\sqrt\lambda}v(\tau)\|
 +\int_\tau^d\|e^{m(s)\sqrt\lambda}(\partial_s+\lambda)v\|\,ds\right).
\end{align*}
The triangle inequality gives
\[
 e^{m(s)\sqrt{\lambda(\xi,h_1+h)}}\leqslant
 e^{m(s)\sqrt{\lambda(\eta,h_1)}}e^{m(s)\sqrt{\lambda(\xi-\eta,h)}}.
\]
The weight on the carrier in \eqref{s-eq:phys-cross-symbol} is
at most $e^{C\mu}$. In \eqref{s-eq:phys-res-scale} first sum the
cancelling terms at each output. Its weight is at most $e^{C\mu}$
with $\mu$ taken at the larger scale, also for the vertical heat
error. Since $e^{C\mu-c\mu^2}\leqslant Ce^{-c\mu^2/2}$, the estimates
leading to \eqref{s-eq:phys-bilinear}, \eqref{s-eq:linear-carrier-YN}
and \eqref{s-eq:phys-residual} give
\begin{align*}
 \int_\tau^d\|e^{m(s)\sqrt\lambda}\mathcal B(u,v)\|\,ds
 &\leqslant C\|e^{m(s)\sqrt\lambda}u\|_{[\tau,d]}
               \|e^{m(s)\sqrt\lambda}v\|_{[\tau,d]},\\
 \int_\tau^d\|e^{m(s)\sqrt\lambda}(\mathcal B(L,v)+\mathcal B(v,L))\|\,ds
 &\leqslant C\sqrt{d-\tau}\,\|e^{m(s)\sqrt\lambda}v\|_{[\tau,d]},\\
 \sup_{s\in I}\|e^{m(s)\sqrt\lambda}\mathcal B(L,L)\|
 &\leqslant C(1+n)2^{-n/2}.
\end{align*}
Multiplication by $e^{m(s)\sqrt\lambda}$ identifies the weighted
space with the complete space used above. Take the same partition
and small ball for both weights and for $m=0$. At the weighted
fixed point, \eqref{s-eq:slab-lin-est} with this weight gives
\[
 \|e^{m(s)\sqrt\lambda}r[x_n]\|_I
 \leqslant C\big(\|e^{m(1/4)\sqrt\lambda}x_n\|+(1+n)2^{-n/2}
                  +\|e^{m(s)\sqrt\lambda}r[x_n]\|_I^2\big).
\]
Taking the ball small enough that
$C\|e^{m(s)\sqrt\lambda}r[x_n]\|_I\leqslant1/2$ gives
\eqref{s-eq:smoothing} by absorption. Since $m\geqslant0$,
uniqueness in the unweighted ball identifies the solutions.

\subsection{The limiting equations}\label{s-sec:cmp-operators}

The limiting equations distinguish fixed heights $h$ from fixed
offsets $h'$ about the carriers. For $\mu\in2^{\mathbb Z}$ and
$2^j=2^n\mu$, write the latter oscillations as
$2^{n/2}e^{\pm\mathrm i h_{j,l}z}v_{\mu,l}^\pm(s,Y,z)$. Indeed,
\[
 2^{-n}(\pm h_{j,l}+h')=\pm\mu+O(2^{-n/2}),\qquad
 2^{-n/2}a_n(\pm h_{j,l}+h')=1
\]
for all sufficiently large $n$, as $a_\infty(\pm h_{j,l}+h')$
is then comparable to $2^n/(1+n)$ for fixed $\mu$ and $h'$.
Write $b=\sum_h b_h(s,Y)e^{\mathrm i hz}$ for the slow velocity and
$v_{\mu,l}^\pm$ for the fast velocities. The index $h$ in $b_h$
is the vertical frequency. A hat with $z$ left as an argument
denotes Fourier transformation in the horizontal variables alone. With
$\|\cdot\|_{L^1\cap L^2}=\max\{\|\cdot\|_1,4\|\cdot\|_2\}$
for planar Fourier densities, set
\begin{equation}\label{s-eq:cmp-space}
 \|(b,v)\|_Z
 =\sum_{h\in\mathbb Z}\frac{\|\widehat b_h\|_{L^1\cap L^2}}{a_\infty(h)}
  +\sum_{\mu,l,\pm,h'}\|\widehat v_{\mu,l}^\pm(\cdot,h')\|_{L^1\cap L^2} .
\end{equation}
Here $0\leqslant l\leqslant3$, $h'\in\mathbb Z$ and both signs are
summed. On the real space $b$ is real and even in $z$, and
$v_{\mu,l}^-(Y,z)=v_{\mu,l}^+(Y,-z)=v_{\mu,l}^+(Y,z)^*$.
Only the reflection identities remain upon complexification.
The series for $b$ defines a distribution. The multipliers for $\Prh$
and $W$ on the plane are those in \eqref{s-eq:physical-vertex}.
Since $a_\infty(h)/|h|\leqslant2$ for $h\ne0$,
\[
 \sum_h|\widehat{W[b]}(\xi,h)|
 \leqslant |\xi|\sum_{h\ne0}\frac{|\widehat b_h(\xi)|}{|h|}
 \leqslant 2|\xi|\sum_h\frac{|\widehat b_h(\xi)|}{a_\infty(h)} .
\]
The right-hand side is integrable on bounded sets of horizontal
frequencies by the definition of the norm.

Put
\[
 (\tilde f_\mu,\tilde g_\mu)
 =e^{s(\Delta_Y-\mu^2)}\big[(f,g)(\mu\,\cdot)\big],\qquad
 A_{\mu,l}^+=\tfrac12\sqrt{|\beta|\mu}\,
   A_l(\tilde f_\mu,\operatorname{sgn}(\beta)\tilde g_\mu),\quad
 A_{\mu,l}^-=(A_{\mu,l}^+)^*.
\]
Here $1/2$ comes from taking real parts in the datum. In particular,
\[
 (\widehat{\tilde f_\mu},\widehat{\tilde g_\mu})(s,\xi)
 =\mu^{-2}e^{-s(\mu^2+|\xi|^2)}(\widehat f,\widehat g)(\xi/\mu).
\]
The limiting system is
\begin{equation}\label{s-eq:cmp-matched}
 \begin{aligned}
 (\partial_s-\Delta_Y)b
 &=-\Prh\operatorname{div}_Y\!
  \sum_{\mu,l,\pm}(A_{\mu,l}^\pm\otimes v_{\mu,l}^\mp
                        +v_{\mu,l}^\mp\otimes A_{\mu,l}^\pm),\\
 (\partial_s-\Delta_Y+\mu^2)v_{\mu,l}^\pm
 &=\mp\mathrm i\mu W[b]A_{\mu,l}^\pm .
 \end{aligned}
\end{equation}
In the first equation the opposite phases cancel and
$2^{-n}2^{n/2}2^{n/2}=1$. In the second the vertical derivative on
the carrier gives $\pm\mathrm i\,2^{-n}h_{j,l}\to\pm\mathrm i\mu$.
Operator norm convergence concerns the difference between each
evolution and its free heat flow.

Denote by $M$ the evolution from $1/4$ to $1$ followed by
\[
 \widehat b_h\longmapsto\tfrac14\widehat b_h(\xi/2),\qquad
 \widehat v_{\mu,l}^\pm\longmapsto
 \tfrac{\sqrt2}4\widehat v_{\mu,l}^\pm(\xi/2,h')
 \quad\text{at }(2\mu,l,\pm,h').
\]
The Jacobian for the frequency change is $1/4$ and the fast
amplitude is now divided by $2^{(n-1)/2}$. Use $\mathcal F$ for
the same map with both right hand sides in \eqref{s-eq:cmp-matched}
set equal to zero.
The corresponding free exit on the lattice is
\[
 \widehat{\mathcal F_n x_n}(2\xi,h)=e^{-3\lambda/4}\widehat{x_n}(\xi,h).
\]

\medskip\noindent\textbf{A common space for the two evolutions.}
The components in \eqref{s-eq:cmp-space} have densities
$\widehat b_h/a_\infty(h)$ and $\widehat v_{\mu,l}^\pm(\cdot,h')$.
To match them with lattice heights at level $n$, assign height zero
to $b_0$ and fix an enumeration
of the remaining pairs under $h\leftrightarrow-h$ and
$(\mu,l,+,h')\leftrightarrow(\mu,l,-,-h')$. For the first $n$ pairs
use the heights $h$ and $\pm h_{j,l}+h'$, respectively, where
$2^j=2^n\mu$. Stop before the first pair for which $2^n\mu$ is
not an integer, the two assigned heights coincide, or either height
has already been used. Every fixed finite list is included for all
sufficiently large $n$. Indeed, the centers at distinct scales in the
list are separated by at least $c2^n-O(2^{n/2})$, those at the same
scale by at least $\lfloor2^{j/2}\rfloor$, and the offsets stay bounded.
Match the remaining pairs bijectively with the unused pairs of
heights, respecting reflection. At the component assigned height
$h$ identify $u\in Z_n$ with the density on the cell centered at $2^{-n}k$,
\begin{equation}\label{s-eq:cmp-charts}
 \varphi(\xi)=\frac{\widehat u(2^{-n}k,h)}{|D_{k,n}|a_n(h)}
 \qquad(\xi\in D_{k,n}).
\end{equation}
From \eqref{s-eq:cmp-charts}, for $p=1,2$,
\[
 \|\varphi\|_{L^p}^p
 =\sum_k |D_{k,n}|\frac{|\widehat u(2^{-n}k,h)|^p}{|D_{k,n}|^p a_n(h)^p}
 =\frac{|D_{0,n}|^{1-p}}{a_n(h)^p}\|\widehat u(\cdot,h)\|_{\ell^p}^p.
\]
Taking the maximum of $\|\varphi\|_1$ and $4\|\varphi\|_2$ and summing
in $h$ recovers $\|u\|_{Z_n}$. Since reflection preserves the cells up
to a permutation and null sets, $Z_n$ is isometric to the closed subspace
of $Z$ of densities constant on each cell, with the same reality and
reflection conditions. The notation $\|\cdot\|$ also denotes the
norm in $Z$ and the corresponding operator norm.
Extend $M_n,\mathcal F_n$ to $Z$ and, for large $n$, $\Phi_n$ to
the ball of radius $\delta_0$ in $Z$ by first averaging
each density over the cells at level $n$. This preserves the estimates
and the range in $Z_{n-1}$, since
\[
 |D_{k,n}|\left|\frac1{|D_{k,n}|}\int_{D_{k,n}}\varphi\right|^p
 \leqslant\int_{D_{k,n}}|\varphi|^p,\qquad p=1,2.
\]
Cell averages converge in $Z$ first for finitely many continuous,
compactly supported densities and then by density for every input.
\begin{lemma}\label{s-lem:cmp-free}
For all sufficiently large $n$,
\begin{equation}\label{s-eq:cmp-free-powers}
 \max\{\|\mathcal F\|,\|\mathcal F_n\|\}\leqslant 2^{-1/2}.
\end{equation}
\end{lemma}
\begin{proof}
Since $2D_{k,n}=D_{k,n-1}$, an averaged density $\varphi$ at
height $h$ has output
\[
 \frac{a_n(h)}{a_{n-1}(h)}
 e^{-3(|2^{1-n}k|^2+4^{1-n}h^2)/16}\,\frac14\varphi(\xi/2)
 \qquad(\xi\in D_{k,n-1}).
\]
On the plane replace $2^{1-n}k$ by $\xi$ and the pair
$(a_n/a_{n-1},4^{1-n}h^2)$ by $(1,0)$ on slow components and
$(\sqrt2,4\mu^2)$ on fast components of input scale $\mu$.
In both cases the ratio is at most $\sqrt2$. Moreover
\[
 \|\tfrac14\varphi(\cdot/2)\|_2=\tfrac12\|\varphi\|_2,\qquad
 |D_{0,n-1}|\sum_k e^{-3|2^{1-n}k|^2/8}
 \longrightarrow\int_{\mathbb R^2} e^{-3|\xi|^2/8}\,d\xi
 =8\pi/3<16 .
\]
Indeed, for $\xi\in D_{k,n-1}$,
\[
 |2^{1-n}k|^2\geqslant\tfrac12|\xi|^2-C4^{1-n},\qquad
 e^{-3|2^{1-n}k|^2/8}\leqslant C e^{-3|\xi|^2/16}.
\]
Thus in both cases the heat factor has $L^2$ norm at most $4$ and
supremum at most one. For instance, Cauchy--Schwarz gives
\begin{align*}
 \left\|\tfrac{\sqrt2}4 e^{-3|\xi|^2/16}\varphi(\xi/2)\right\|_{L^1\cap L^2}
 &\leqslant \sqrt2\max\left\{\|e^{-3|\xi|^2/16}\|_2,4\right\}
                       \left\|\tfrac14\varphi(\cdot/2)\right\|_2\\
 &\leqslant \sqrt2\cdot 4\cdot\tfrac12\|\varphi\|_2
 \leqslant 2^{-1/2}\|\varphi\|_{L^1\cap L^2}.
\end{align*}
The cellwise Gaussian satisfies the same estimate. Summation over
the permuted components and contractivity of averaging give the claim.
\end{proof}

\subsection{Comparison with the Fourier lattice}

\begin{proposition}\label{s-thm:cmp-charts}
Fix $j_0$ in the definition of $U_0$.
The operator $K=M-\mathcal F$ is a norm limit of finite-rank
operators on $Z$, and
\begin{align}
 \|M_n-\mathcal F_n-K\|_{Z\to Z}&\longrightarrow0,\label{s-eq:cmp-one-step}\\
 \|\mathcal F_n\varphi-\mathcal F\varphi\|_Z+
 \|M_n\varphi-M\varphi\|_Z&\longrightarrow0\qquad(\varphi\in Z).
 \label{s-eq:cmp-free-tests}
\end{align}
\end{proposition}
\begin{proof}
Fix finitely many components. For all sufficiently large $n$ the
assignments at both ends of the interval agree with the prescribed
heights and the change of scale $\mu\mapsto2\mu$. At these heights,
\begin{equation}\label{s-eq:cell-dilation}
 \frac{a_n(h)}{a_{n-1}(h)}
 \longrightarrow
 \begin{cases}
  1 &\text{on slow modes},\\
  \sqrt2 &\text{on fast modes}.
 \end{cases}
\end{equation}
For $0\leqslant\tau\leqslant3/4$,
\[
 \|\nabla_\xi e^{-\tau|\xi|^2}\|_\infty
 =\sup_\xi 2\tau|\xi|e^{-\tau|\xi|^2}\leqslant C\sqrt\tau .
\]
The mean value theorem thus gives the uniform estimate
\[
 \sup_{\xi\in D_{k,n}}
 \left|e^{-\tau(|2^{-n}k|^2+4^{-n}h^2)}
              -e^{-\tau(|\xi|^2+\mu^2)}\right|
 \leqslant C\sqrt{\tau}\,2^{-n}+\tau|4^{-n}h^2-\mu^2|,
\]
with $\mu^2$ replaced by zero on slow modes. By the formula in
the proof of Lemma~\ref{s-lem:cmp-free} and convergence of cell averages
in $L^1\cap L^2$, $\mathcal F_n\varphi\to\mathcal F\varphi$ for
finitely supported families of densities. The uniform bound on
$\mathcal F_n$ extends this convergence by density to all of $Z$.

\medskip\noindent\textbf{Truncation.}
Consider one lattice interaction followed by heat for
$0<\tau\leqslant3/4$. Since $(\xi,h_2)=(\eta,h_1)+(\xi_c,h_c)$,
\begin{align*}
 \sqrt{\lambda(\eta,h_1)}
 &\leqslant\sqrt{\lambda(\xi,h_2)}+C\mu,\\
 e^{-\tau\lambda(\xi,h_2)}\big(\mu+\sqrt{\lambda(\eta,h_1)}\big)
 &\leqslant C\mu+\sup_{\lambda\geqslant0}\sqrt\lambda e^{-\tau\lambda}
 \leqslant C(1+\mu)\tau^{-1/2}.
\end{align*}
Thus \eqref{s-eq:phys-cross-symbol} and \eqref{s-eq:three-regimes}
bound the contribution of a carrier by
\[
 C\sqrt\mu e^{-c\mu^2}\tau^{-1/2}
 \left(\frac1{a_n(h_2)}+\frac1{1+\log(1+|h_1|)}\right).
\]
Each offset translates the input height. Summing first over $h_1$
and then over the carriers gives
\[
 \|e^{-\tau\lambda}(\mathcal B(L,v)+\mathcal B(v,L))\|
 \leqslant C\tau^{-1/2}\sum_{\mu}\sqrt\mu e^{-c\mu^2}\|v\|
 \leqslant C\tau^{-1/2}\|v\|.
\]
Keep only $1/R\leqslant\mu\leqslant R$, $|h|\leqslant R$ on slow
components and $|h'|\leqslant R+1$ on fast ones, restricting both
ends of each interaction. At fixed $R\geqslant1$ take $n$ so large
that these labels and their dilates have the prescribed heights and
$2^{j_0-n}\leqslant1/R$.
Leave the free heat evolution unchanged. For each retained carrier,
$h_2=h_1+h_c$ and $\big||h_c|-h_{j,l}\big|\leqslant1$ give
\[
 |h_1|\leqslant R\ \Longrightarrow\
 \big||h_2|-h_{j,l}\big|\leqslant R+1,\qquad
 |h_2|\leqslant R\ \Longrightarrow\
 \big||h_1|-h_{j,l}\big|\leqslant R+1 .
\]
In either case both ends are retained. Thus every discarded
interaction with a retained carrier satisfies
\[
 \min\{|h_1|,|h_2|\}>R,\qquad
 \frac1{a_n(h_2)}\leqslant\max\{2^{-n/2},CR^{-1/2}\}\leqslant CR^{-1/2}.
\]
Summation bounds the error by
\[
 C\tau^{-1/2}\left(\sum_{\mu<1/R\ \text{or}\ \mu>R}\sqrt\mu\,e^{-c\mu^2}
   +R^{-1/2}+\frac1{1+\log(1+R)}\right)
 \leqslant \frac{C\tau^{-1/2}}{1+\log(1+R)}.
\]

\medskip\noindent\textbf{The limit of one interaction.}
Fix $R$ and use \eqref{s-eq:cmp-charts} throughout the interval.
The kernel is constant on each pair of input and output cells.
At the cell centers $\xi,\eta$ use \eqref{s-eq:cmp-weighted-vertex}.
Let $A$ now denote the horizontal density at $\xi-\eta$ of the
corresponding carrier in $A_{\mu,l}^\pm$, including its offset.
The actual carrier mass is
\[
 |D_{0,n}|\,2^{n/2}e^{-s(4^{-n}h_c^2-\mu^2)}A ,
 \qquad |D_{0,j}|\,\widehat f(2^{n-j}(\xi-\eta))
      =|D_{0,n}|\mu^{-2}\widehat f((\xi-\eta)/\mu).
\]
For an input at height $h_1$, multiplication by $a_n(h_1)$ and
integration over its cell recover the input mass by
\eqref{s-eq:cmp-charts}. Dividing the output by $|D_{0,n}|a_n(h_2)$,
the factor in \eqref{s-eq:cmp-weighted-vertex} becomes
\[
 \frac{2^{-n}a_n(h_1)\,|D_{0,n}|\,2^{n/2}}{|D_{0,n}|a_n(h_2)}
 =\frac{a_n(h_1)}{2^{n/2}a_n(h_2)}.
\]
Thus, with the same convention at $h_1=0$, the kernel acting
on a divided input vector $v$ before the outgoing heat factor is
\[
 -\mathrm i e^{-s(4^{-n}h_c^2-\mu^2)}
 \frac{a_n(h_1)}{2^{n/2}a_n(h_2)}
 \Prh_{\xi,h_2}
 \left[\left(\xi\cdot A-\frac{h_2}{h_c}(\xi-\eta)\cdot A\right)v
   +\left(\xi\cdot v-\frac{h_2}{h_1}\eta\cdot v\right)A\right].
\]
At fixed cutoff, for all large $n$ the weight factor is
\[
 \frac{a_n(h_1)}{2^{n/2}a_n(h_2)}
 =\begin{cases}
 2^{-n}a_\infty(h_1),&h_1\text{ slow},\ h_2\text{ fast},\\
 1/a_\infty(h_2),&h_1\text{ fast},\ h_2\text{ slow},\\
 2^{-n/2},&h_1,h_2\text{ fast}.
 \end{cases}
\]
For slow input only the factor $h_2/h_1$ can compensate $2^{-n}$,
since
\[
 2^{-n}h_2=\pm\mu+O(2^{-n/2}),\qquad h_2/h_c=1+O(2^{-n}).
\]
For slow output the input must be at the opposite center of the
same label and scale, so $h_2/h_c,h_2/h_1=O(2^{-n})$. The two limits are
\[
 \begin{cases}
 \displaystyle\pm\mathrm i\mu a_\infty(h_1)
              \frac{\eta\cdot v}{h_1}A,&h_1\text{ slow},\ h_1\ne0,\\[5pt]
 \displaystyle-\frac{\mathrm i}{a_\infty(h_2)}\,
      \Prh_{\xi,h_2}\big[(\xi\cdot A)v+(\xi\cdot v)A\big],
          &h_2\text{ slow}.
 \end{cases}
\]
At $h_1=0$ the first limit is zero. A retained carrier cannot
connect two slow modes. It can connect two fast modes, as in the
exact resonance $(2^j-1)+(2^j+1)=2^{j+1}$. Even along a resonant
subsequence,
\[
 \frac{a_n(h_1)}{2^{n/2}a_n(h_2)}
 \left(1+\frac{|h_2|}{|h_c|}+\frac{|h_2|}{|h_1|}\right)
 \leqslant C_R2^{-n/2}\longrightarrow0 .
\]
The two surviving limits give \eqref{s-eq:cmp-matched} in divided coordinates.

Convergence is uniform on bounded horizontal sets. At $h_2=0$,
\[
 \big|\Prh_{\xi,0}[(\xi\cdot A)v+(\xi\cdot v)A]\big|
 \leqslant 2|\xi|\,|A|\,|v|\longrightarrow0\qquad(\xi\to0).
\]
All other factors are smooth in the frequencies and the cell
diameters tend to zero. After a fixed heat lag $\tau>0$ both kernels
are bounded by
\[
 C_R(1+|\xi|)e^{-\tau|\xi|^2/2}
            \mathbf1_{\{|\xi-\eta|\leqslant C_R\}} .
\]
Indeed the cell centers differ from the arguments by $O(2^{-n})$,
and the preceding prefactors times the height ratios are uniformly
bounded for the retained transitions. On a bounded set of $\xi$ the
support condition restricts $\eta$ to a bounded set. Outside a large
ball the Gaussian is uniformly small. Thus the kernel difference
tends to zero uniformly in $\xi,\eta$ at fixed $R,\tau$. Applied to
one input density $\varphi$, the difference of the two operators
has $L^1\cap L^2$ norm at most
\[
 \left\|\min\left\{o_{n\to\infty}(1),\,
 C_R(1+|\xi|)e^{-\tau|\xi|^2/2}\right\}\right\|_{L^1_\xi\cap L^2_\xi}
 \|\varphi\|_1=o_{n\to\infty}(1)\|\varphi\|_1
\]
by dominated convergence. Summation over the finitely many retained
components gives convergence in operator norm at fixed cutoff.

Apply this convergence at two fixed cutoffs $R'\geqslant R$.
By the lattice tail estimate the difference of the two planar
operators is bounded in norm by $C\tau^{-1/2}/(1+\log(1+R))$,
uniformly in $R'$. Letting $R'\to\infty$ gives the same bound
for the planar tail, since the limit has exactly the coefficients
in \eqref{s-eq:cmp-matched}. For each $\mu$ separately the bound
$C\sqrt\mu e^{-c\mu^2}\tau^{-1/2}$ passes to the limit as well.
These bounds hold also for the absolute values of the individual
kernels. Indeed the lattice estimates used absolute values before
summation and the same domination applies to the difference of
absolute values.

\medskip\noindent\textbf{Iteration.}
The term with $m$ interactions, with heat lags $\tau_i$ after them,
has norm before dilation bounded by
\begin{equation}\label{s-eq:cmp-words}
 C^m\int_{\tau_i>0,\ \sum_i\tau_i<s-1/4}
       \prod_{i=1}^m\tau_i^{-1/2}\,d\tau_1\cdots d\tau_m
 =\frac{(C\sqrt{\pi(s-1/4)})^m}{\Gamma(1+m/2)} ,
\end{equation}
by successive applications of
\[
 \int_0^1 \tau^{-1/2}(1-\tau)^{(m-1)/2}\,d\tau
 =\frac{\sqrt\pi\,\Gamma(1+(m-1)/2)}{\Gamma(1+m/2)} .
\]
The series converges uniformly. For two bounded solutions with the
same initial value, $m$ iterations bound the supremum norm of their
difference by that norm times $(C\sqrt{3\pi/4})^m/\Gamma(1+m/2)$.
Letting $m\to\infty$ proves uniqueness. On the lattice this series
therefore gives the evolution defining $M_n$.

For $m\geqslant1$, replace the interactions successively by their
truncations at $R$. In the $j$th difference use the tail estimate
at lag $\tau_j$ and the full bound at every other lag. On both the
lattice and the plane the sum of the errors before integration is
bounded in operator norm by
\[
 \sum_{j=1}^m\frac{C\tau_j^{-1/2}}{1+\log(1+R)}
 \prod_{i\ne j}(C\tau_i^{-1/2})
 =\frac{m C^m}{1+\log(1+R)}\prod_{i=1}^m\tau_i^{-1/2}.
\]

Fix $R,m$ and positive heat lags. The first interaction kernel and the
initial heat multiplier are constant on each input cell. In particular,
for the initial heat time $\tau=s-1/4-\sum_i\tau_i$, the integral of
the averaged and evolved input over this cell is
\[
 \int_{D_{k,n}}e^{-\tau\lambda(2^{-n}k,h)}
    \left(\frac1{|D_{k,n}|}\int_{D_{k,n}}\varphi(\eta)\,d\eta\right)d\xi
 =e^{-\tau\lambda(2^{-n}k,h)}\int_{D_{k,n}}\varphi(\xi)\,d\xi .
\]
Thus the averaging can be omitted at the first interaction.
All subsequent inputs are constant on cells. Since $m\geqslant1$,
the first interaction uses only the retained input components.
On these components the initial heat multiplier converges uniformly.
Each interaction followed by heat converges in operator norm,
and hence so does their product with the initial multiplier.
At exit the change
$\xi\mapsto\xi/2$ in the argument is identical on both sides
since $2D_{k,n}=D_{k,n-1}$, and the remaining factors converge
by \eqref{s-eq:cell-dilation}.

Only the term with $m=0$ retains the initial averaging. After its
subtraction, dominated convergence in \eqref{s-eq:cmp-words} at fixed
$R$ and the two tail estimates yield
\[
 \limsup_{n\to\infty}\|M_n-\mathcal F_n-K\|_{Z\to Z}
 \leqslant \frac{C}{1+\log(1+R)}
      \sum_{m\geqslant1}\frac{m C^m}{\Gamma(1+m/2)}
 \longrightarrow0\qquad(R\to\infty).
\]
This proves \eqref{s-eq:cmp-one-step}. For each $\varphi\in Z$,
\[
 \|M_n\varphi-M\varphi\|_Z
 \leqslant\|M_n-\mathcal F_n-K\|_{Z\to Z}\|\varphi\|_Z
          +\|\mathcal F_n\varphi-\mathcal F\varphi\|_Z\longrightarrow0,
\]
which proves \eqref{s-eq:cmp-free-tests}.

Finally, for fixed $n$, retain only $\lambda\leqslant R^2$ before
the dilation in $M_n-\mathcal F_n$. This leaves finitely many
lattice frequencies. Use half the last heat lag for the interaction
estimate and the other half on the discarded frequencies.
By \eqref{s-eq:slab-lin-est} the error on the unit ball is at most
\[
 C\int_0^{3/4}\tau^{-1/2}e^{-R^2\tau/2}\,d\tau
 =\frac C R\int_0^{3R^2/4}\tau^{-1/2}e^{-\tau/2}\,d\tau
 \leqslant C/R .
\]
Thus each $M_n-\mathcal F_n$ is a norm limit of finite-rank maps.
By \eqref{s-eq:cmp-one-step} so is $K$.
\end{proof}

\section{Instability of the low vertical modes}\label{s-spec-section}

The $\sin(2z)$ mode of $w$ transports a carrier, producing a high
vertical frequency. The interaction of this frequency with the opposite
carrier contributes to the low vertical modes of the stress. These two
successive interactions constitute a return. The aim is to choose a
single pair $(\beta,\phi)$ for which repeated returns give rise to an
expanding subspace.

\subsection{The equation for the vertical velocity}

Fix an even integer $m\geqslant2$ and recall that $t_m=4^{-m-1}$.
Use \eqref{s-eq:cmp-matched} on $[t_m,1]$ in the original variables
$(t,x_H)$ on the plane, with all $\mu\in2^{\mathbb Z}$.
To relate this solution to $M$, replace $(t,x_H)$ by $(4t,2x_H)$,
keep $b$ unchanged in amplitude and send $v_{\mu,l}^\pm$ to
$\sqrt2\,v_{\mu,l}^\pm$ at scale $2\mu$. Indeed,
\begin{align*}
 A_{2\mu,l}^\pm(t,x_H,z)&=\sqrt2\,A_{\mu,l}^\pm(4t,2x_H,z),\\
 W[b(4t,2\,\cdot,\cdot)](x_H,z)&=2W[b](4t,2x_H,z).
\end{align*}
The projection commutes with the dilation. The horizontal divergence
of the stress scales by $2(\sqrt2)^2=4$ and the forcing of the fast
equation by $2\cdot2\cdot\sqrt2=4\sqrt2$, in agreement with the
respective heat operators. Thus on $I_n$ the components in the
variables of Subsection~\ref{s-sec:cmp-operators} are
\[
 b(4^{-n}s,2^{-n}Y,z),\qquad
 2^{-n/2}v_{\mu,l}^{\pm}(4^{-n}s,2^{-n}Y,z)
 \quad\text{at scale }2^{-n}\mu .
\]
At the common endpoint of $I_n$ and $I_{n-1}$, the change from
$Y$ to $Y/2$ doubles the scale and multiplies the fast amplitude by
$\sqrt2$. Thus evolution on $I_n$ followed by this change acts by $M$.

\medskip\noindent\textbf{The initial mode.}
For $E_j(z)=\sin(2jz)$, $j\geqslant1$, write
$[E_1]\varphi=(2/\pi)\int_0^\pi E_1\varphi\,dz$.
Choose real data by setting
\[
 \widehat b_*(\xi,z)=
 -\frac{E_1'(z)e_1}{2\mathrm i\xi_1|B(0,\delta/16)|}
 \big(\mathbf1_{B(e_1,\delta/16)}(\xi)+
      \mathbf1_{B(-e_1,\delta/16)}(\xi)\big),\qquad
 (b(t_m),v(t_m))=(2^{-m}b_*(2^m\,\cdot,z),0).
\]
The quotient is zero off the two balls and imaginary and odd in
$\xi$. By the multiplier in \eqref{s-eq:physical-vertex}, $W=W[b]$
satisfies
\[
 \widehat W(t_m,\xi,z)=
 \frac{4^{-m}E_1(z)}{2|B(0,\delta/16)|}
 \big(\mathbf1_{B(e_1,\delta/16)}(2^{-m}\xi)
     +\mathbf1_{B(-e_1,\delta/16)}(2^{-m}\xi)\big).
\]
The coefficient of $E_1$ has mass $1/2$ on each dilated ball.
The initial pair in the variables of $I_m$ is $2^{-m}(b_*,0)$.
After the last dilation the pair is $2^{-m}M^{m+1}(b_*,0)$.
At time one consider the integral of the same coefficient over the positive ball,
\begin{equation}\label{s-spec-functional}
 H_m(\beta,\phi)=\int_{B(e_1,\delta/16)}[E_1]\widehat W(1,\xi,\cdot)\,d\xi .
\end{equation}
The two terms of $b$ at heights $\pm2$ add up to $2b_2\cos(2z)$,
so $[E_1]\widehat{W[b]}=-\mathrm i\xi\cdot\widehat b_2$.
The last dilation acts on $W$ by $W(1,\cdot)\mapsto 2W(1,2\,\cdot)$.
A change of variables in \eqref{s-spec-functional} gives
\[
 \int_{B(2e_1,\delta/8)}[E_1]\,\tfrac12\widehat W(1,\xi/2,\cdot)\,d\xi
 =2H_m(\beta,\phi).
\]
Removing the factor $2^{-m}$ in the initial pair now gives
\begin{equation}\label{s-spec-power}
 2^{m+1}H_m(\beta,\phi)
 =-\mathrm i\int_{B(2e_1,\delta/8)}\xi\cdot\widehat b_2(\xi)\,d\xi,
 \qquad (b,v)=M^{m+1}(b_*,0).
\end{equation}
The integral is bounded by $C\|\widehat b_2\|_1\leqslant C\|(b,v)\|_Z$.

\medskip\noindent\textbf{Elimination of the fast velocities.}
To justify the vertical integrations for fixed $m$, multiply the slow
and fast densities in \eqref{s-eq:cmp-space} by $(1+|\xi|)(1+|h|)$
and $(1+|\xi|)(1+|h'|)$, respectively. In \eqref{s-eq:cmp-matched},
\[
 \frac{(1+|\xi|)(1+|h|)}{(1+|\eta|)(1+|h'|)}
 \leqslant (1+|\xi-\eta|)(1+|h-h'|)
 \leqslant 2(1+C\mu).
\]
The reciprocal satisfies the same bound. Since
$(1+\mu)e^{-c\mu^2}\leqslant C e^{-c\mu^2/2}$, the absolute kernel
estimates preceding \eqref{s-eq:cmp-words} still apply. Each dilation
increases the weight by at most a factor of two. The initial weighted
norm is finite, so iteration over the $m+1$ intervals and
$a_\infty(h)\leqslant1+|h|$ give
\[
 \sup_{t_m\leqslant t\leqslant1}\int\sup_z|\widehat W(t,\xi,z)|\,d\xi
 \leqslant\sup_{t_m\leqslant t\leqslant1}
      \sum_{h\ne0}\frac{\||\xi|\widehat b_h(t)\|_1}{|h|}<\infty .
\]

At each interface $r<t_n<t$,
\[
 e^{(t-t_n)(\Delta_H-\mu^2)}e^{(t_n-r)(\Delta_H-\mu^2)}
 =e^{(t-r)(\Delta_H-\mu^2)}.
\]
Thus the fast velocities with zero data at $t_m$ are given on the whole interval by
\[
 v_{\mu,l}^+(t)=-\mathrm i\mu\int_{t_m}^t e^{(t-r)(\Delta_H-\mu^2)}
       \big(W(r)A_{\mu,l}^+(r)\big)\,dr,\qquad
 v_{\mu,l}^-=(v_{\mu,l}^+)^*.
\]
For each $l$ the two vectors in the stress are parallel to the same
axis. Thus at fixed $\mu$ the stress in \eqref{s-eq:cmp-matched} is
\begin{align*}
 &\sum_{l,\pm}\big(A_{\mu,l}^\pm\otimes v_{\mu,l}^\mp
                 +v_{\mu,l}^\mp\otimes A_{\mu,l}^\pm\big)
 =4\sum_l\operatorname{Re}
   \big(A_{\mu,l}^-(t)\otimes v_{\mu,l}^+(t)\big).
\end{align*}
Write $Y,Y'$ for the two horizontal points in the heat convolution.
The terms with $l=2,3$ and the products of
each profile with itself are real before multiplication by $-\mathrm i$.
For $l=0,1$ the cross terms in \eqref{s-eq:envelopes} have factors
\[
 \operatorname{Im}(e^{2\mathrm i z}-e^{-2\mathrm i z})=2E_1,\qquad
 \operatorname{Im}(e^{-2\mathrm i z}-e^{2\mathrm i z})=-2E_1 .
\]
Since $4\mu(\sqrt{|\beta|\mu}/2)^2\operatorname{sgn}(\beta)=\beta\mu^2$,
\begin{align*}
 &4\mu\sum_l\operatorname{Im}\big(
   A_{\mu,l}^-(t,Y,z)\otimes A_{\mu,l}^+(r,Y',z)\big)\\
 &\quad=2\beta\mu^2 E_1(z)
  \big(\tilde g_\mu(t,Y)\tilde f_\mu(r,Y')
       -\tilde f_\mu(t,Y)\tilde g_\mu(r,Y')\big)e_1\otimes e_1 .
\end{align*}
Multiplying by $W(r,Y',z)$ and integrating against the heat kernel gives
\begin{align*}
 &4\sum_l\operatorname{Re}
       \big(A_{\mu,l}^-(t)\otimes v_{\mu,l}^+(t)\big)\\
 &\quad=2\beta\mu^2 E_1(z)\,e_1\otimes e_1\int_{t_m}^t e^{-\mu^2(t-r)}
 \Big[\tilde g_\mu(t)e^{(t-r)\Delta_H}\big(\tilde f_\mu(r)W(r)\big)\\
 &\hspace{62mm}{}-\tilde f_\mu(t)e^{(t-r)\Delta_H}
                         \big(\tilde g_\mu(r)W(r)\big)\Big]\,dr .
\end{align*}
To recover the vertical velocity from the slow equation, set
\[
 K_z\varphi=\int_0^z\left(E_1(z')\varphi(z')-
                 \frac1\pi\int_0^\pi E_1(y)\varphi(y)\,dy\right)dz' .
\]
The projection subtracts the vertical mean from the horizontal
divergence. Hence
\begin{align*}
 W[-\Prh\operatorname{div}_H(E_1\varphi\,e_1\otimes e_1)]
 &=\int_0^z\partial_1^2
   \big(E_1\varphi-\overline{E_1\varphi}\big)(z')\,dz'\\
 &=\partial_1^2 K_z\varphi .
\end{align*}
Substitution of the stress into the heat formula for $b$ now yields,
for $t_m\leqslant s\leqslant1$,
\begin{equation}\label{s-spec-volterra}
 \begin{aligned}
 W(s)={}& e^{(s-t_m)\Delta_H}W(t_m)\\
 &+2\beta\sum_\mu\mu^2\int_{t_m}^s\!\int_{t_m}^t
      e^{(s-t)\Delta_H-\mu^2(t-r)}\partial_1^2 K_z\\
 &\qquad{}\times\Big[\tilde g_\mu(t)e^{(t-r)\Delta_H}
              \big(\tilde f_\mu(r)W(r)\big)
            -\tilde f_\mu(t)e^{(t-r)\Delta_H}
              \big(\tilde g_\mu(r)W(r)\big)\Big]\,dr\,dt .
 \end{aligned}
\end{equation}
For fixed input frequency and shifts, the output frequency $\xi$
is independent of $t$. Consequently,
\[
 \int_r^s \xi_1^2e^{-(s-t)|\xi|^2}\,dt
 \leqslant\int_r^s |\xi|^2e^{-(s-t)|\xi|^2}\,dt
 =1-e^{-(s-r)|\xi|^2}\leqslant1 .
\]
Since $\|\widehat f\|_1=\|\widehat g\|_1=1$, the integral of absolute
values for either order in \eqref{s-spec-volterra} is at most
\[
 C|\beta|(s-t_m)\sup_{t_m\leqslant r\leqslant s}
 \int\sup_z|\widehat W(r,\xi,z)|\,d\xi
 \sum_\mu\mu^2e^{-2\mu^2t_m}<\infty .
\]
This justifies the exchanges for fixed $m$. The difference of the two
orders admits an estimate uniform in $m$.

\subsection{The two orders of interaction}

Keep $\phi$ real and allow complex $\beta$ in \eqref{s-spec-volterra}.
Write $\mu x,\mu y$ for the incoming and outgoing horizontal
frequencies at scale $\mu$. Here $x,y\in\mathbb R^2$ and
$y=x+\alpha+\alpha'$, where $\alpha,\alpha'$ are the frequency
shifts of $f,g$ in these units.
The joint density of the two shifts is
$\widehat f(\alpha)\widehat g(\alpha')\,d\alpha\,d\alpha'$,
since the factor $\mu^{-2}$ in each profile cancels the Jacobian.
At times $t_m<r<t<s$ put $\tau =\mu^2(t-r)$. With the $f$ shift first,
the negative logarithm of the heat factor is
\begin{align*}
 &\mu^2\big[r(1+|\alpha|^2)+(t-r)(1+|x+\alpha|^2)
        +t(1+|\alpha'|^2)+(s-t)|y|^2\big]\\
 &\quad=(2+|\alpha|^2+|\alpha'|^2)\mu^2r+
          (2+|\alpha'|^2+|x+\alpha|^2)\tau +\mu^2|y|^2(s-t).
\end{align*}
Thus the two orders together act on the incoming density by $K_z$
times the shift density and
\begin{align}
 &-2\beta\mu^4y_1^2 e^{-(2+|\alpha|^2+|\alpha'|^2)\mu^2r-\mu^2|y|^2(s-t)}
 \notag\\
 &\qquad{}\times\left(e^{-(2+|\alpha'|^2+|x+\alpha|^2)\tau}
          -e^{-(2+|\alpha|^2+|x+\alpha'|^2)\tau}\right)\,dt\,dr.
 \label{s-spec-kernel}
\end{align}
In the difference of the two rates the quadratic terms in the
shifts cancel,
\[
 (2+|\alpha|^2+|x+\alpha'|^2)-(2+|\alpha'|^2+|x+\alpha|^2)
 =2x\cdot(\alpha'-\alpha).
\]
Both rates are at least $c(1+|x|^2)$ since $|\alpha|,|\alpha'|\leqslant1/2$.
By the mean value theorem,
\begin{align*}
 &\big|e^{-(2+|\alpha'|^2+|x+\alpha|^2)\tau}
       -e^{-(2+|\alpha|^2+|x+\alpha'|^2)\tau}\big|\\
 &\quad\leqslant\min\{1,C\tau |x|e^{-c\tau(1+|x|^2)}\}
 \leqslant C\min\{1,\sqrt{\tau}\}
 \leqslant C\min\{1,\mu\sqrt{s-r}\}.
\end{align*}
This bound is uniform in the incoming frequency. For the outgoing
frequency,
\[
 \int_r^s\mu^2y_1^2e^{-\mu^2|y|^2(s-t)}\,dt
 \leqslant 1-e^{-\mu^2|y|^2(s-r)}\leqslant1 .
\]
For $a=2,3$, geometric summation gives
\[
 \sum_\mu(\mu\sqrt r)^a e^{-2\mu^2r}
 \leqslant \sum_{\mu\sqrt r\leqslant1}(\mu\sqrt r)^a
 + C\sum_{\mu\sqrt r>1}(\mu\sqrt r)^{-a}\leqslant C .
\]
Taking the smaller of the two bounds and using
$\min\{1,(s-r)/r\}\leqslant2(s-r)/s\leqslant2\log(s/r)$ yields
\begin{align*}
 \sum_\mu\mu^2 e^{-2\mu^2r}\min\{1,\mu\sqrt{s-r}\}
 &\leqslant\frac Cr\min\{1,\sqrt{(s-r)/r}\}
 \leqslant\frac Cr\sqrt{\log(s/r)} .
\end{align*}
Translation preserves horizontal Fourier measure. Since
$\|K_z\|_{\infty\to\infty}\leqslant2\pi$, the $L^1_\xi L^\infty_z$
norm of one return is at most
\[
 C|\beta|\int_{t_m}^s\sqrt{\log(s/r)}\,
             \|\widehat W(r)\|_{L^1_\xi L^\infty_z}\,\frac{dr}r .
\]
The free term has norm at most one. Using
\[
 \int_{t_m}^s \sqrt{\log(s/r)}\,\log^{3k/2}(r/t_m)\,\frac{dr}r
 =\frac{\Gamma(3/2)\Gamma(1+3k/2)}{\Gamma(1+3(k+1)/2)}
     \log^{3(k+1)/2}(s/t_m)
\]
at each step bounds the term with $k$ returns by the $k$th
summand below. Since
\[
 k!=\int_0^\infty(t^{3k/2})^{2/3}e^{-t}\,dt
 \leqslant\left(\int_0^\infty t^{3k/2}e^{-t}\,dt\right)^{2/3}
 =\Gamma(1+3k/2)^{2/3},
\]
the inclusion $\ell^1\subset\ell^{3/2}$ yields
\[
 \sum_{k\geqslant0}\frac{(C|\beta|)^k\log^{3k/2}(s/t_m)}{\Gamma(1+3k/2)}
 \leqslant\left(\sum_{k\geqslant0}
      \frac{(C|\beta|^{2/3}\log(s/t_m))^k}{k!}\right)^{3/2}
 \leqslant (s/t_m)^{C|\beta|^{2/3}}.
\]
The series converges absolutely and locally uniformly in $\beta$.
For the difference of two solutions, $k$ iterations give the same
supremum norm on the right multiplied by
$(C|\beta|)^k\log^{3k/2}(1/t_m)/\Gamma(1+3k/2)\to0$.
Thus the series represents the unique solution of \eqref{s-spec-volterra}.
Each return contributes one power of $\beta$, so $H_m$ extends to an
entire function satisfying
\begin{equation}\label{s-spec-order}
 \max_{|\beta|\leqslant R}|H_m(\beta,\phi)|
 \leqslant 4t_m^{-CR^{2/3}}\leqslant 4e^{C(m+1)R^{2/3}} .
\end{equation}

\subsection{Choice of the carriers}

Only the term with $m$ returns contributes to $[\beta^m]H_m$, the
Taylor coefficient at zero. It is a trigonometric polynomial in
$\phi$ of degree at most $2m$. Only the negative translates in
\eqref{s-eq:profiles} can contribute to the frequency $-2m$. At each
return the two shifts then have density
\[
 \tfrac14\psi_\delta(\alpha+3e_1/8)\psi_\delta(\alpha'+e_1/8)
 \,d\alpha\,d\alpha'.
\]
All such terms have the same sign. Indeed, if $y_1>|y_2|$, then
\[
 x_1-|x_2|\geqslant y_1-|y_2|+\tfrac12-4\delta>0,\qquad
 x\cdot(\alpha'-\alpha)\geqslant(\tfrac14-4\delta)x_1>0 .
\]
The last frequency belongs to $B(e_1,\delta/16)$. Working backwards
keeps every frequency in this cone. In particular only the initial
ball about $2^m e_1$ contributes, and the difference of exponentials in
\eqref{s-spec-kernel} is positive at every return for every choice of scales.
For the vertical factor, the product formula gives
\[
 E_1 E_j-\frac1\pi\int_0^\pi E_1 E_j\,dz
 =\begin{cases}
 -\tfrac12\cos(4z),&j=1,\\
 \tfrac12\big(\cos(2(j-1)z)-\cos(2(j+1)z)\big),&j\geqslant2.
 \end{cases}
\]
Integration from $0$ to $z$ gives
\[
 K_z E_1=-E_2/8,\qquad
 K_z E_j=\frac{E_{j-1}}{4(j-1)}-\frac{E_{j+1}}{4(j+1)}
 \quad(j\geqslant2).
\]
All paths from $1$ to $1$ in $m$ steps have $m/2$ upward steps,
each with negative sign. The path $1,2,1,\ldots,2,1$ alone contributes
$(-\tfrac18\cdot\tfrac14)^{m/2}$, whence
\begin{equation}\label{s-spec-height-lower}
 (-1)^{m/2}[E_1]K_z^mE_1\geqslant 32^{-m/2}.
\end{equation}
Since the vertical operator commutes with the horizontal integrations
and all contributions have the same sign, restriction of the scales,
times and shifts gives a lower bound in absolute value.

Take the successive scales $2^m,2^{m-1},\ldots,2$. At each scale
$\mu$, assume $|x-e_1|\leqslant\delta/16$, as holds initially.
Require
\[
 |\alpha+3e_1/8|\leqslant\delta/16,\qquad
 |\alpha'+e_1/8+(x-e_1)+(\alpha+3e_1/8)|<\delta/32 .
\]
It follows that $|\alpha'+e_1/8|\leqslant5\delta/32$ and
\[
 |2y-e_1|
 =2\big|(x-e_1)+(\alpha+3e_1/8)+(\alpha'+e_1/8)\big|<\delta/16 .
\]
Thus $2y$, the incoming frequency at scale $\mu/2$, satisfies the same
restriction. For $\mu=2$ this places the output in the ball in
\eqref{s-spec-functional}.
The conditional mass of these shifts is at least
\[
 \tfrac14\min_{|\xi|\leqslant\delta/3}\psi_\delta(\xi)^2
      |B(0,\delta/16)|\,|B(0,\delta/32)|>0.
\]
Restrict the times to $\mu^2r\in[1/2,5/8]$ and
$\mu^2t\in[3/4,7/8]$. The first rectangle lies to the right of
$t_m$ since $4^mt_m=1/4$. In
\eqref{s-spec-kernel}, $s$ is the first interaction time of the
next return, or $1$ at the last return. Thus $\mu^2s\in[2,5/2]$
or $\mu^2s=4$. In particular,
\[
 \tfrac18\leqslant \tau\leqslant\tfrac38,\qquad
 0\leqslant\mu^2(s-t)\leqslant13/4,\qquad
 \iint\mu^4\,dt\,dr=\tfrac1{64}.
\]
On these sets $2y_1^2\geqslant1/4$, $|y|\leqslant3/5$ and
\begin{align*}
 2x\cdot(\alpha'-\alpha)&\geqslant 2(\tfrac14-4\delta)(1-\delta/16)
 \geqslant\tfrac13,\\
 2+|\alpha'|^2+|x+\alpha|^2
 &\leqslant 2+(\tfrac18+5\delta/32)^2+(\tfrac58+\delta/8)^2<3 .
\end{align*}
Consequently,
\begin{align*}
 (2+|\alpha|^2+|\alpha'|^2)\mu^2 r+\mu^2|y|^2(s-t)
 &\leqslant3\cdot\tfrac58+\tfrac9{25}\cdot\tfrac{13}4<4,\\
 e^{-(2+|\alpha'|^2+|x+\alpha|^2)\tau}(1-e^{-2\tau x\cdot(\alpha'-\alpha)})
 &\geqslant e^{-9/8}(1-e^{-1/24}).
\end{align*}
Thus the integral of the absolute horizontal factor in
\eqref{s-spec-kernel}, with $\beta$ removed, is bounded below on each
time rectangle by
\[
 \frac14 e^{-4} e^{-9/8}(1-e^{-1/24})\iint\mu^4\,dt\,dr
 =\frac{e^{-4-9/8}}{256}(1-e^{-1/24}).
\]
The time rectangles are ordered since $\mu^2t\leqslant7/8<2\leqslant\mu^2s$.
The bound is uniform in the allowed shifts. Integration first in time
and then in the shifts, from the last return to the first, gives this
factor and the conditional mass at each step. The initial mass on the
positive ball is $1/2$. At the first return $\mu=2^m$ and
\[
 \mu^2(r-t_m)|x|^2
 \leqslant(\tfrac58-\tfrac14)(1+\delta/16)^2<1 .
\]
The initial heat factor is therefore at least $e^{-1}$.
Together with \eqref{s-spec-height-lower} this gives
\begin{equation}\label{s-spec-coefficient}
 \begin{aligned}
 \big|[e^{-2\mathrm i m\phi}][\beta^m]H_m\big|
 &\geqslant \frac{e^{-1}}2\,32^{-m/2}
 \left(\frac{e^{-4-9/8}(1-e^{-1/24})}{256}\right)^m\\
 &\quad{}\times\left(
 \frac{\min_{|\xi|\leqslant\delta/3}\psi_\delta(\xi)^2}{4}
 |B(0,\delta/16)|\,|B(0,\delta/32)|\right)^m
 \geqslant c^m ,
 \end{aligned}
\end{equation}
with $c>0$ independent of $m$.

\medskip\noindent\textbf{Real parameters.}
The polynomial $e^{2\mathrm i m\phi}[\beta^m]H_m$ in $e^{\mathrm i\phi}$
has constant term given by \eqref{s-spec-coefficient}. The submean
inequality at zero for the $1/m$ power of its modulus yields
\[
 c\leqslant\frac1{2\pi}\int_0^{2\pi}
       \big|[\beta^m]H_m(\beta,\phi)\big|^{1/m}\,d\phi .
\]
By Cauchy's inequality and \eqref{s-spec-order},
\[
 \big|[\beta^m]H_m(\beta,\phi)\big|^{1/m}
 \leqslant\max_{|\beta|=1}|H_m(\beta,\phi)|^{1/m}
 \leqslant4^{1/m}e^{C(m+1)/m}.
\]
The reverse Fatou inequality along the even integers now gives
\[
 0<c\leqslant\frac1{2\pi}\int_0^{2\pi}
       \limsup_m\big|[\beta^m]H_m(\beta,\phi)\big|^{1/m}\,d\phi .
\]
Fix a real $\phi$ for which the integrand is positive.

For this $\phi$ and each $\Lambda>1$, some real $\beta\ne0$ satisfies
\begin{equation}\label{s-spec-real-growth}
 |H_m(\beta,\phi)|>\Lambda^m\qquad\text{for infinitely many even }m .
\end{equation}
Otherwise $\limsup_m|H_m(\beta,\phi)|^{1/m}\leqslant\Lambda$ on
the real axis, including zero since the free evolution misses
$B(e_1,\delta/16)$. Fix a nonreal $\beta$ and $R>2|\beta|$.
In the half disk of radius $R$ containing $\beta$, the harmonic
measure of the semicircle at $\beta$ is
\[
 \frac2\pi\left|\arg\frac{R+\beta}{R-\beta}\right|
 \leqslant C|\beta|/R .
\]
Indeed the fraction maps the half disk onto a quadrant, taking
the diameter to the positive real axis and the arc to the imaginary
axis. The normalized angle is harmonic with boundary values zero
and one there. Apply the submean inequality with harmonic measure
to $m^{-1}\log|H_m|$. By \eqref{s-spec-order} this function is
bounded above by $C(1+R^{2/3})$ on the whole boundary, uniformly
in $m$. The reverse Fatou inequality on the diameter and the growth
bound on the arc yield
\begin{align*}
 \limsup_m m^{-1}\log|H_m(\beta,\phi)|
 &\leqslant \log\Lambda+C(1+R^{2/3})
      \frac2\pi\left|\arg\frac{R+\beta}{R-\beta}\right|\\
 &\leqslant \log\Lambda+C(1+R^{2/3})|\beta|/R .
\end{align*}
Sending $R\to\infty$ gives the same upper bound $\log\Lambda$
throughout the plane.
Now for every $R>0$, Cauchy's inequality followed by the area
submean inequality on disks of radius $R$ gives
\begin{align*}
 R\big|[\beta^m]H_m\big|^{1/m}
 &\leqslant\max_{|\beta|=R}|H_m(\beta,\phi)|^{1/m}
 \leqslant \frac1{\pi R^2}\int_{|\beta|\leqslant2R}
              |H_m(\beta,\phi)|^{1/m}\,dA(\beta).
\end{align*}
For fixed $R$, \eqref{s-spec-order} again permits the reverse
Fatou inequality. Hence
\[
 R\limsup_m\big|[\beta^m]H_m\big|^{1/m}
 \leqslant\frac1{\pi R^2}\int_{|\beta|\leqslant2R}\Lambda\,dA(\beta)
 =4\Lambda .
\]
Letting $R\to\infty$ contradicts the choice of $\phi$ and proves
\eqref{s-spec-real-growth}.

\subsection{The expanding subspace}

\begin{proposition}\label{s-prop:spec-growth}
For each $\Lambda>1$ there are real $\beta\ne0,\phi$ for which $M$ has spectral radius at least $2\Lambda$. There exist a real, vertically even
slow velocity $b$ of zero vertical mean and a bounded real
functional $\ell$ on $Z$ such that
\[
 |\ell M^{m+1}(b,0)|\geqslant2^{m+1}\Lambda^m/\sqrt2
 \qquad\text{for infinitely many even }m.
\]
The functional uses only $\cos(2z)$ and horizontal frequencies
near $\pm2e_1$. In every spectral splitting with inner spectral
radius less than $2\Lambda$, it is nonzero on the outer subspace.
\end{proposition}

\begin{proof}
Take the pair in \eqref{s-spec-real-growth} and $b=b_*$. On real
fields let $\ell$ be the real or imaginary part of the integral
including $-\mathrm i$ in \eqref{s-spec-power}. The larger absolute
value is at least $2^{m+1}|H_m|/\sqrt2$, so one choice works for
infinitely many even $m$. Along this subsequence,
\[
 \|\ell\|\,\|M^{m+1}\|\,\|(b,0)\|_Z
 \geqslant|\ell M^{m+1}(b,0)|
 \geqslant 2^{m+1}\Lambda^m/\sqrt2 .
\]
By the spectral radius formula,
\[
 \lim_{m\to\infty}\|M^{m+1}\|^{1/(m+1)}
 \geqslant \lim_{m\to\infty}
 2\left(\frac{\Lambda^m}{\sqrt2\,\|\ell\|\,\|(b,0)\|_Z}\right)^{1/(m+1)}
 =2\Lambda .
\]
If $\ell$ vanished on the outer subspace, only the inner projection
of $(b,0)$ would contribute to $\ell M^{m+1}(b,0)$. The same bound
would then hold for the inner spectral radius, a contradiction.
\end{proof}

\begin{lemma}\label{lem:compact-split}
Outside $|\zeta|\leqslant2^{-1/2}$ the spectrum of $M$ consists
of isolated eigenvalues of finite algebraic multiplicity. For a
circle about zero in this region missing the spectrum, the inner
and outer spectral projections are real and depend continuously
on $M$ in operator norm. The outer projection has finite rank.
\end{lemma}

\begin{proof}
For $|\zeta|\geqslant a>2^{-1/2}$, \eqref{s-eq:cmp-free-powers} gives
\[
 \|(\zeta-\mathcal F)^{-1}\|
 =\Big\|\sum_{d\geqslant0}\zeta^{-d-1}\mathcal F^d\Big\|
 \leqslant\sum_{d\geqslant0}a^{-d-1}\|\mathcal F^d\|<\infty .
\]
Choose a finite-rank approximation $C_0$ to $M-\mathcal F$ such that
$\|(M-\mathcal F-C_0)(\zeta-\mathcal F)^{-1}\|<1/2$ throughout this
region. Then
\[
 \zeta-M=\big[\mathrm{Id}-C_0(\zeta-M+C_0)^{-1}\big](\zeta-M+C_0).
\]
The last factor is invertible by the Neumann series. The first is
invertible precisely when its restriction to $\operatorname{ran}C_0$
is invertible, since the correction to any right hand side lies
in that range. The determinant of the restriction is holomorphic
for $|\zeta|>a$ and tends to one at infinity. Each zero gives an
eigenvalue. Off the zeros,
\[
 (\zeta-M)^{-1}-(\zeta-M+C_0)^{-1}
 =(\zeta-M)^{-1}C_0(\zeta-M+C_0)^{-1}.
\]
The right hand side has finite rank, so its contour integral around
a single zero is compact. Since $(\zeta-M+C_0)^{-1}$ is holomorphic
inside the contour, the Riesz projection is compact and has finite rank.

For a circle in the statement take $a$ smaller than its radius.
Only finitely many zeros lie outside it. The inner projection
$\frac1{2\pi\mathrm i}\int(\zeta-M)^{-1}\,d\zeta$ along the positively
oriented circle and its complement commute with conjugation by
reflection of the contour. Continuity follows from the resolvent
identity uniformly on the circle. The spectral decomposition associated
with these projections is the one in \cite[Chap.~III]{Kpert}.
\end{proof}

\section{Nonuniqueness for the full-depth data}\label{s-sec:sequences}

\subsection{Matching at the diffusion times}

Fix a pair $(\beta,\phi)$ and an observation $\ell$ as in
Proposition~\ref{s-prop:spec-growth}. For $n_0\geqslant j_0$ set
$T=t_{n_0}$, so that $\bigcup_{n\geqslant n_0} I_n=(0,4T]$.
Identify $Z_n$ with its image in $Z$ by \eqref{s-eq:cmp-charts}.
For small real $\theta$, the problem is to find real, vertically
even corrections $x_n\in Z_n$ to $L(t_n)$ satisfying
\begin{equation}\label{s-eq:physical-recurrence}
 x_n=\Phi_{n+1}(x_{n+1}),\qquad
 \ell x_{n_0}=\theta .
\end{equation}
The expanding subspace of the planar evolution allows the value of
$\ell x_{n_0}$ at $T$ to be prescribed with $x_n\to0$ as $n\to\infty$.

\medskip\noindent\textbf{The spectral splitting.}
The spectrum of $M$ outside the unit disk consists of finitely many
eigenvalues by Lemma~\ref{lem:compact-split}. Choose a circle of radius
between $\sqrt2$ and $2$ in the resolvent set. The functional $\ell$
is nonzero on its outer subspace. Both properties persist on an open
neighborhood of the pair. Indeed, changing one carrier at a time in
\eqref{s-eq:cmp-words} gives
\[
 \|M'-M\|\leqslant C(|\beta'-\beta|+|\phi'-\phi|)
       \sum_{m\geqslant1}\frac{mC^m}{\Gamma(1+m/2)}
\]
for $\beta'$ of the same sign close to $\beta$. Thus the resolvent
converges uniformly on the circle, and the Riesz projections converge
in norm. In particular, the neighborhood contains pairs for which
both $\beta$ and $\phi/(2\pi)$ are dyadic rationals.
For any fixed pair in this neighborhood take $1/4<\alpha<1/2$
so close to $1/2$ that $2^\alpha\leqslant|\zeta|<\sqrt2$ contains
no spectrum. Denote the inner and outer components at radius
$2^\alpha$ by the superscripts $-,+$ and the corresponding
restrictions of $M$ by $M_-,M_+$. This outer subspace contains the
outer subspace for the first circle. Choose a real $v_*$ in the
latter with $\ell v_*=1$. The spectral radii of $M_-$ and $M_+^{-1}$ are
respectively $<2^\alpha$ and $\leqslant2^{-1/2}$,
even if $M$ has eigenvalues of modulus $\sqrt2$. Thus
\begin{equation}\label{s-eq:matching-powers}
 \sum_{d\geqslant0}\big(2^{-\alpha d}\|M_-^d\|+
                    2^{\alpha d}\|M_+^{-d}\|\big)<\infty .
\end{equation}

\medskip\noindent\textbf{The planar correction.}
Work in the real space $Z$ with the maps extended by cell averages
as in \eqref{s-eq:cmp-charts}. The fixed point will satisfy $x_n\in Z_n$.
Put $\|x\|_\alpha=\sup_{n\geqslant n_0}2^{\alpha(n-n_0)}\|x_n\|_Z$
and write $x=x^0+y$. For each $x^0$ of finite norm, choose $y$ to
account for $K=M-\mathcal F$ and the prescribed value at $T$,
\[
 y_n-My_{n+1}=Kx^0_{n+1},\qquad \ell(x^0_{n_0}+y_{n_0})=\theta .
\]
Sum in opposite directions on the two subspaces,
\begin{align*}
 y_n^-&=\sum_{d\geqslant0}M_-^d(Kx^0_{n+d+1})^-,\\
 y_{n_0}^+&=(\theta-\ell x_{n_0}^0-\ell y_{n_0}^-)\,v_*,\\
 y_n^+&=M_+^{-(n-n_0)}y_{n_0}^+
             -\sum_{d=1}^{n-n_0}M_+^{-d}(Kx^0_{n-d+1})^+ .
\end{align*}
Shifting the indices gives
\begin{align*}
 M_-y_{n+1}^-&=\sum_{d\geqslant1}M_-^d(Kx^0_{n+d+1})^-
 =y_n^--(Kx^0_{n+1})^-,\\
 M_+y_{n+1}^+&=M_+^{-(n-n_0)}y_{n_0}^+
             -\sum_{d=0}^{n-n_0}M_+^{-d}(Kx^0_{n-d+1})^+
 =y_n^+-(Kx^0_{n+1})^+ .
\end{align*}
Moreover $\ell(x_{n_0}^0+y_{n_0})=\theta$ since $\ell v_*=1$.
The preceding formulas yield
\begin{align*}
 2^{\alpha(n-n_0)}\|y_n^-\|
 &\leqslant C\|x^0\|_\alpha
       \sum_{d\geqslant0}2^{-\alpha(d+1)}\|M_-^d\|,\\
 \|y_{n_0}^+\|&\leqslant C\big(|\theta|+\|x^0\|_\alpha+\|y_{n_0}^-\|\big),\\
 2^{\alpha(n-n_0)}\|y_n^+\|
 &\leqslant 2^{\alpha(n-n_0)}\|M_+^{-(n-n_0)}\|\|y_{n_0}^+\|
     +C\|x^0\|_\alpha\sum_{d=1}^{n-n_0}2^{\alpha(d-1)}\|M_+^{-d}\|.
\end{align*}
Taking the supremum and applying \eqref{s-eq:matching-powers} gives
\begin{equation}\label{s-eq:liftinverse}
 \|y\|_\alpha+\|x\|_\alpha\leqslant C_\alpha(\|x^0\|_\alpha+|\theta|).
\end{equation}

For $\|x^0\|_\alpha+|\theta|\leqslant1$ the vectors
$2^{\alpha(n-n_0)}y_n$ lie in a common relatively compact set,
independently of $n_0$. Indeed, the outer components form a bounded
set in a finite-dimensional space. For each fixed $d$, the operator
$M_-^d(K\,\cdot)^-$ is compact and
$2^{\alpha(n-n_0)}\|x^0_{n+d+1}\|\leqslant2^{-\alpha(d+1)}$.
By \eqref{s-eq:matching-powers} the inner sum has uniformly small tails,
\[
 2^{\alpha(n-n_0)}
 \Big\|\sum_{d\geqslant D} M_-^d(Kx^0_{n+d+1})^-\Big\|
 \leqslant C\sum_{d\geqslant D}2^{-\alpha(d+1)}\|M_-^d\|
 \longrightarrow 0\qquad(D\to\infty).
\]

\medskip\noindent\textbf{The equation for $x^0$.}
With $\theta$ fixed, start at zero and iterate
\begin{equation}\label{s-eq:nonlinear-orbit}
 x^0_n\longmapsto\Phi_{n+1}(x_{n+1})-y_n .
\end{equation}
By the choice of $y$,
\begin{align*}
 \Phi_{n+1}(x_{n+1})-y_n
 &=\mathcal F_{n+1}x^0_{n+1}
   +(M_{n+1}-\mathcal F_{n+1}-K)x^0_{n+1}+(M_{n+1}-M)y_{n+1}\\
 &\quad+\Phi_{n+1}(x_{n+1})-M_{n+1}x_{n+1}.
\end{align*}
By \eqref{s-eq:cmp-one-step} the first operator in parentheses tends
to zero in norm. For the second, \eqref{s-eq:cmp-free-tests} gives
uniform convergence on each finite net of the compact closure above.
The error off the net is at most its mesh times $\sup_n\|M_n-M\|$.
Thus
\[
 \sup_{\|x^0\|_\alpha+|\theta|\leqslant1}\ \sup_{n\geqslant D}
 2^{\alpha(n+1-n_0)}\|(M_{n+1}-M)y_{n+1}\|
 \longrightarrow0\qquad(D\to\infty).
\]
By linearity, for $D\geqslant n_0$,
\begin{equation}\label{s-eq:matching-defect}
 \sup_{n\geqslant D}2^{\alpha(n-n_0)}
 \|M_{n+1}x_{n+1}-\mathcal F_{n+1}x^0_{n+1}-y_n\|
 \leqslant o_{D\to\infty}(1)(\|x^0\|_\alpha+|\theta|).
\end{equation}
By \eqref{s-eq:cmp-free-powers} the remaining free term satisfies
\[
 \sup_{n\geqslant n_0}2^{\alpha(n-n_0)}
 \|\mathcal F_{n+1}x^0_{n+1}\|
 \leqslant 2^{-1/2-\alpha}\|x^0\|_\alpha .
\]
Take two pairs $(x^0,\theta)$ and $((x^0)',\theta')$ with
$\|x^0\|_\alpha,\|(x^0)'\|_\alpha\leqslant\delta_0^2$ and
$|\theta|,|\theta'|\leqslant\delta_0^2/4$. By linearity and
\eqref{s-eq:liftinverse},
\[
 \|x\|_\alpha+\|x'\|_\alpha\leqslant C_\alpha\delta_0^2,\qquad
 \|x-x'\|_\alpha\leqslant
 C_\alpha\big(\|x^0-(x^0)'\|_\alpha+|\theta-\theta'|\big).
\]
For $\delta_0$ small, \eqref{s-eq:phys-quadratic} applied to the
nonlinear remainder gives
\begin{align*}
 &\sup_{n\geqslant n_0}2^{\alpha(n-n_0)}
 \|\Phi_{n+1}(x_{n+1})-\Phi_{n+1}(x'_{n+1})
                 -M_{n+1}(x_{n+1}-x'_{n+1})\|\\
 &\quad\leqslant C2^{-\alpha}
 \sup_{n\geqslant n_0}\big((2+n)2^{-(n+1)/2}
              +\|x_{n+1}\|+\|x'_{n+1}\|\big)\|x-x'\|_\alpha\\
 &\quad\leqslant C_\alpha\big((1+n_0)2^{-n_0/2}+\delta_0^2\big)
       \big(\|x^0-(x^0)'\|_\alpha+|\theta-\theta'|\big).
\end{align*}
Decrease $\delta_0$ and then increase $n_0$ so that
\[
 o_{n_0\to\infty}(1)+C_\alpha\big((1+n_0)2^{-n_0/2}+\delta_0^2\big)
 \leqslant\tfrac18 .
\]
Combining this bound with \eqref{s-eq:matching-defect} at $D=n_0$
and the free estimate yields
\begin{align*}
 &\sup_{n\geqslant n_0}2^{\alpha(n-n_0)}
 \|(\Phi_{n+1}(x_{n+1})-y_n)-(\Phi_{n+1}(x'_{n+1})-y'_n)\|\\
 &\quad\leqslant(2^{-1/2-\alpha}+\tfrac18)\|x^0-(x^0)'\|_\alpha
      +\tfrac18|\theta-\theta'|
 \leqslant\tfrac34\|x^0-(x^0)'\|_\alpha+\tfrac18|\theta-\theta'|.
\end{align*}
With $((x^0)',\theta')=(0,0)$, \eqref{s-eq:phys-tangent} and
$\alpha<1/2$ imply
\begin{align*}
 \sup_{n\geqslant n_0}2^{\alpha(n-n_0)}\|\Phi_{n+1}(x_{n+1})-y_n\|
 &\leqslant\tfrac34\delta_0^2+\tfrac18|\theta|
    +C\sup_{n\geqslant n_0}2^{\alpha(n-n_0)}(2+n)2^{-(n+1)/2}\\
 &\leqslant(\tfrac34+\tfrac1{32}+\tfrac18)\delta_0^2<\delta_0^2
\end{align*}
for large $n_0$. Thus \eqref{s-eq:nonlinear-orbit} is a contraction
of the ball into itself for each $\theta$. At its fixed point
\[
 x_n=x_n^0+y_n=\Phi_{n+1}(x_{n+1})\in Z_n,\qquad
 \ell x_{n_0}=\theta .
\]
Applying the difference estimate at two fixed points and using
\eqref{s-eq:liftinverse} yields
\[
 \tfrac14\|x^0(\theta)-x^0(\theta')\|_\alpha\leqslant\tfrac18|\theta-\theta'|,
 \qquad\|x(\theta)-x(\theta')\|_\alpha\leqslant C_\alpha|\theta-\theta'|.
\]
The planar constants are independent of $j_0$. Thus one can first
choose $j_0$ large in \eqref{s-eq:small-tail} and then take
$n_0\geqslant j_0$ arbitrarily large for this datum.

\medskip\noindent\textbf{Decay towards the initial time.}
For $\alpha<\alpha'<1/2$ the splitting is unchanged and
\eqref{s-eq:matching-powers} still holds since $2^{\alpha'}<\sqrt2$.
The projections and $v_*$ are fixed. Hence the formulas for $y$
give the same iterates for both weights.
Taking $x'_{n+1}=0$ in \eqref{s-eq:phys-quadratic} and using
\eqref{s-eq:phys-tangent} and \eqref{s-eq:liftinverse} gives, at each iterate,
\begin{align*}
 \|\Phi_{n+1}(x_{n+1})-M_{n+1}x_{n+1}\|
 &\leqslant C\big((2+n)2^{-(n+1)/2}(1+\|x_{n+1}\|)+\|x_{n+1}\|^2\big)\\
 &\leqslant C_\alpha\big((1+n)2^{-n/2}+2^{-2\alpha(n-n_0)}\big).
\end{align*}
Since $\alpha'<1/2<2\alpha$,
\begin{align*}
 &2^{\alpha'(n-n_0)}\big((1+n)2^{-n/2}+2^{-2\alpha(n-n_0)}\big)\\
 &\qquad=(1+n)2^{-n_0/2}2^{-(1/2-\alpha')(n-n_0)}
          +2^{-(2\alpha-\alpha')(n-n_0)}\leqslant C_{\alpha'} .
\end{align*}
For an iterate with $\|x^0\|_{\alpha'}<\infty$,
apply \eqref{s-eq:matching-defect} with $\alpha'$ and choose $D$
so large that the error coefficient is at most $1/8$.
Since $2^{-1/2-\alpha'}+1/8<3/4$, \eqref{s-eq:nonlinear-orbit} gives
\[
 \sup_{n\geqslant n_0}2^{\alpha'(n-n_0)}\|\Phi_{n+1}(x_{n+1})-y_n\|
 \leqslant\max\left\{
 2^{(\alpha'-\alpha)(D-n_0)}\delta_0^2,\,
 C_{\alpha'}+\tfrac34(\|x^0\|_{\alpha'}+|\theta|)\right\}.
\]
The first bound applies to $n<D$, the second to $n\geqslant D$.
Starting from zero, induction gives at every step
\[
 \|x^0\|_{\alpha'}\leqslant
 \max\{2^{(\alpha'-\alpha)(D-n_0)}\delta_0^2,\,
          4C_{\alpha'}+3|\theta|\}.
\]
Contraction in the original norm gives convergence at each fixed $n$.
Passing to the limit at that $n$, taking the supremum and applying
\eqref{s-eq:liftinverse} with $\alpha'$ proves
\begin{equation}\label{s-eq:entrance-decay-real}
 \|x_n\|_{Z_n}\leqslant C_\alpha 2^{-\alpha n}
       \qquad(0<\alpha<1/2).
\end{equation}
The constants in the estimates on $I_n$ may depend on $n_0$ and
$\alpha$ but are uniform in $n\geqslant n_0$ and $|\theta|\leqslant\delta_0^2/4$.

\subsection{Smoothing across the matching times}\label{s-app:derivative}

On $I_n$, $n\geqslant n_0$, Proposition~\ref{s-prop:physical-slab} gives
\[
 u^{(\theta)}=L+r,\qquad r(t,x_H,z)=r[x_n(\theta)](4^nt,2^nx_H,z).
\]
These values agree at common endpoints by \eqref{s-eq:physical-recurrence}.
Suppress $\theta$. At $t_n$ the frequency $(k,h)$ is unchanged, and
\[
 (1-\tfrac14)\,2^{-(n+1)}|(k,h)|=\tfrac38\,2^{-n}|(k,h)|.
\]
Apply \eqref{s-eq:smoothing} with $m(s)=s-1/4$ on $I_{n+1}$.
Changing scales at exit costs at most $\sqrt2$. Thus, in the units of $I_n$,
\begin{align*}
 \|e^{\sqrt\lambda/4}x_n\|_{Z_n}
 &\leqslant\|e^{3\sqrt\lambda/8}x_n\|_{Z_n}
 \leqslant C\big(\|x_{n+1}\|_{Z_{n+1}}+(2+n)2^{-(n+1)/2}\big)\\
 &\leqslant C_\alpha\delta_0^2+C(2+n)2^{-(n+1)/2}
\end{align*}
by \eqref{s-eq:liftinverse} with the original exponent. Choosing
$\delta_0$ small and $n_0$ large independently of the improved exponents
allows the use of \eqref{s-eq:smoothing} with $m=1/4$ on $I_n$.
The first line and \eqref{s-eq:entrance-decay-real} then give
\begin{equation}\label{s-eq:weighted-real}
 \sup_{1/4\leqslant s\leqslant1}
 \|e^{\sqrt\lambda/4}r[x_n](s)\|_{Z_n}
 \leqslant C_\alpha 2^{-\alpha n},\qquad 0<\alpha<1/2 .
\end{equation}
Return to physical variables and put $\omega=(k,h)$, $\lambda=4^{-n}|\omega|^2$.
For $d\geqslant0$, $(1+|\omega|)^d\leqslant C_d2^{nd}e^{\sqrt\lambda/4}$.
Since $a_n(h)\leqslant2^{n/2}$ and $|D_{0,n}|^{-1/2}\sim2^n$,
\begin{align*}
 &\sum_h\left(\|e^{\sqrt\lambda/4}\widehat r(t,\cdot,h)\|_{\ell^2_k}
          +2^{-n}\|e^{\sqrt\lambda/4}\widehat r(t,\cdot,h)\|_{\ell^1_k}\right)\\
 &\quad\leqslant C2^{-n/2}\|e^{\sqrt\lambda/4}r[x_n](s)\|_{Z_n}
 \leqslant C_\alpha2^{-n(1/2+\alpha)},\qquad s=4^nt .
\end{align*}
By Parseval and $\|\widehat r\|_{\ell^2_{k,h}}\leqslant\sum_h\|\widehat r(\cdot,h)\|_{\ell^2_k}$,
\begin{equation}\label{s-eq:sob-real-slab}
 \sup_{I_n}\left(\|r\|_{H^d}
   +2^{-n}\sum_\omega(1+|\omega|)^d|\widehat r(\omega)|\right)
 \leqslant C_{d,\alpha}2^{n(d-1/2-\alpha)} .
\end{equation}
On every closed substrip of $|\operatorname{Im}(x_H,z)|<2^{-n}/4$
the unused exponential in \eqref{s-eq:weighted-real} makes the
Fourier tails uniformly small, even after any fixed number of
derivatives. Thus the sums are analytic in space and continuous in
time through each matching time in every $C^j$. The same holds for
$L$ by the heat factors.

\subsection{The initial trace}\label{s-sec:trace}

For $0\leqslant\sigma<1$ choose $\max\{0,\sigma-1/2\}<\alpha<1/2$. Since $|I_n|=3\cdot4^{-n-1}$,
\eqref{s-eq:sob-real-slab} gives
\[
 \sum_{n\geqslant n_0}\left(\sup_{I_n}\|r\|_{H^\sigma}^2+
     \int_{I_n}\|r\|_{H^{1+\sigma}}^2\,dt\right)
 \leqslant C_{\sigma,\alpha}\sum_{n\geqslant n_0}
                 2^{(2\sigma-1-2\alpha)n}<\infty .
\]
In particular $r$ has zero trace in $H^\sigma$. For $\sigma<1/2$,
\eqref{s-eq:datum-sob-shell} gives $U_0\in H^\sigma$. Hence
$L(t)\to U_0$ in $H^\sigma$ as $t\downarrow0$ and
\begin{align*}
 \int_0^{4T}\|L(t)\|_{H^{1+\sigma}}^2\,dt
 &\leqslant C\sum_\omega(1+|\omega|^2)^\sigma|\widehat U_0(\omega)|^2
 \int_0^{4T}(1+|\omega|^2)e^{-2t|\omega|^2}\,dt\\
 &\leqslant C(4T+1/2)\|U_0\|_{H^\sigma}^2 .
\end{align*}

On packet $n$, $|k|\sim2^n$ and $t|\omega|^2\leqslant C$ for $t\in I_n$.
Since the horizontal multiplier commutes with restriction to the channel,
\[
 \int_{I_n}\|L(t)\|_{H^{3/2}}^2\,dt
 \geqslant c\int_{I_n}\||\nabla_H|^{3/2}L(t)\|_2^2\,dt
 \geqslant c|I_n|2^{3n}2^{-n}\geqslant c .
\]
Summing over $n>n_0$ gives $L\notin L^2(0,T;H^{3/2})$. Since
$r\in L^2(0,T;H^{3/2})$, the same divergence holds for $u=L+r$.

\medskip\noindent\textbf{The primitive equations.}
At height zero the right hand side of \eqref{s-eq:physical-vertex}
has vanishing longitudinal component. Matching at the endpoints and the $L^2$ trace give, for
$0<s<t\leqslant4T$,
\[
 k\cdot\widehat{\bar u}(t,k)
 =e^{-(t-s)|k|^2}k\cdot\widehat{\bar u}(s,k)
 \longrightarrow e^{-t|k|^2}k\cdot\widehat{\bar U_0}(k)=0
 \qquad(s\downarrow0).
\]
Hence on $I_n$ the physical and rescaled vertical velocities satisfy
\[
 w[u](t,x_H,z)=2^n W[u](s,Y,z),\qquad s=4^nt,\quad Y=2^nx_H.
\]
Evenness and periodicity give $\partial_z u=0$ at the walls, where
$w[u]=0$ by the diagnostic relation. Spatial smoothness permits
summation of the Fourier equations on every closed interval of positive
times, with pressure
$p_{\mathrm s}=(-\Delta_H)^{-1}\operatorname{div}_H\operatorname{div}_H
\overline{u\otimes u}$ of zero mean. Integration by parts gives
\begin{align*}
 \int_\Omega\nabla_H p_{\mathrm s}\cdot u
 &=-\pi\int_{\Omega_H}p_{\mathrm s}\operatorname{div}_H\bar u=0,\\
 \int_\Omega (u,w[u])\cdot\nabla |u|^2
 &=-\int_\Omega |u|^2(\operatorname{div}_H u+\partial_z w[u])=0 .
\end{align*}
Thus testing against $u$ and using the strong $L^2$ trace yields
\[
 \tfrac12\|u(t)\|_2^2+\int_s^t\|\nabla u\|_2^2\,dr
 =\tfrac12\|u(s)\|_2^2\longrightarrow\tfrac12\|U_0\|_2^2
 \qquad(s\downarrow0).
\]
In the weak formulation the nonlinear terms near zero satisfy
\[
 \int_0^s(\|u\otimes u\|_1+\|w[u]u\|_1)\,dt
 \leqslant C\|u\|_{L^\infty_tL^2}
 \left(s\|u\|_{L^\infty_tL^2}+\sqrt s\,\|\nabla_Hu\|_{L^2_{t,x}}\right)
 \longrightarrow0 .
\]
Thus each solution extends globally by Proposition~\ref{prop:restart}.

\medskip\noindent\textbf{Separation at positive times.}
Take $n=n_0$ sufficiently large that the heights $\pm2$ are assigned
to the corresponding slow modes and $a_n(2)=a_\infty(2)$. The
coefficient at height $2$ in \eqref{s-eq:cmp-space} carries the
factor $1/a_\infty(2)$. Thus by \eqref{s-spec-power} and
\eqref{s-eq:cmp-charts}, $\ell x_n$ is the chosen real or imaginary
part of
\[
 -\mathrm i\sum_k
   \left(\frac1{|D_{k,n}|}\int_{D_{k,n}\cap B(2e_1,\delta/8)}
                  \xi\,d\xi\right)\cdot\widehat r(T,k,2).
\]
Only $O(4^n)$ frequencies occur, all nonzero for large $n$, and
the vector in parentheses is uniformly bounded. Cauchy--Schwarz,
\eqref{s-eq:physical-recurrence} and $T=4^{-n-1}$ give
\begin{equation}\label{s-eq:physical-reading}
 \begin{aligned}
 |\theta-\theta'|&=|\ell (x_n(\theta)-x_n(\theta'))|\\
 &\leqslant C2^n
 \Big(\sum_k\big|\widehat{u^{(\theta)}}(T,k,2)
                  -\widehat{u^{(\theta')}}(T,k,2)\big|^2\Big)^{1/2}\\
 &\leqslant C T^{-1/2}\|u^{(\theta)}(T)-u^{(\theta')}(T)\|_2 .
 \end{aligned}
\end{equation}
At the two endpoints of the parameter interval, the real or imaginary
part of at least one Fourier coefficient at height $2$ takes distinct values.
Since $x_{n_0}$ depends continuously on $\theta$, this coordinate
ranges over a nondegenerate interval. Proposition~\ref{prop:restart}
rules out coincidence of any two of the solutions at a positive
time. In the original variables the cosine becomes
$\cos(\pi(z+1))=-\cos(\pi z)$.

\medskip\noindent\textbf{Initial rates.}
On $I_n$, orthogonality of the packets and \eqref{s-eq:datum-sob-shell}
give
\begin{align*}
 \|L(t)-U_0\|_2^2
 &\sim\sum_{j\geqslant j_0}2^{-j}\min(1,t4^j)^2
 \sim 2^{-4n}\sum_{j_0\leqslant j\leqslant n}2^{3j}+\sum_{j>n}2^{-j}
 \sim 2^{-n},\\
 c2^n&\leqslant\|\nabla L(t)\|_2^2
 \leqslant C\sum_{j\geqslant j_0}2^j e^{-c4^{j-n}}
 \leqslant C'2^n ,
\end{align*}
where the packet $j=n$ gives the lower bound. By \eqref{s-eq:sob-real-slab},
\[
 2^{n/2}\|u(t)-L(t)\|_2+2^{-n/2}\|\nabla u(t)-\nabla L(t)\|_2
 \leqslant C_\alpha 2^{-\alpha n}\longrightarrow0 .
\]
Since $2^{-n}\sim\sqrt t$ on $I_n$ and
$\int_0^t s^{-1/2}\,ds=2\sqrt t$, it follows that
\[
 \|u(t)-U_0\|_2^2\sim\int_0^t\|\nabla u\|_2^2\,ds\sim\sqrt t,\qquad
 \|\nabla u(t)\|_2^2\sim t^{-1/2}.
\]

\subsection{Estimates in mixed norms}

For $h\ne0$ the vertical integration in the diagnostic relation gives
\[
 \widehat{w[r]}(k,h)=-\frac{k\cdot\widehat r(k,h)}h,\qquad
 \frac{|k|}{|h|}a_n(h)\leqslant2\cdot2^n\sqrt\lambda .
\]
The zero mode vanishes. Thus by \eqref{s-eq:weighted-real}, for $d\geqslant0$,
\[
 \sup_{I_n}\|w[r]\|_{H^d}
 \leqslant C_d2^{nd}\sup_{t\in I_n}\sum_{h\ne0}
 \frac{2^n}{a_n(h)}
 \big\|\sqrt\lambda(1+\sqrt\lambda)^d\widehat r(t,\cdot,h)\big\|_{\ell^2_k}
 \leqslant C_{d,\alpha}2^{n(d-\alpha)} .
\]
For $0\leqslant\sigma<\alpha<1/2$ this gives
\[
 \sum_{n\geqslant n_0}
 \left(\sup_{I_n}\|w[r]\|_{H^\sigma}^2+
       \int_{I_n}\|w[r]\|_{H^{1+\sigma}}^2\,dt\right)
 \leqslant C_{\sigma,\alpha}\sum_{n\geqslant n_0}2^{-2n(\alpha-\sigma)}<\infty .
\]
On the Fourier support of $U_0$, $|k|/|h|\leqslant C$ and
\[
 \widehat{w[L]}(t,k,h)
 =-e^{-t|\omega|^2}\frac{k\cdot\widehat U_0(k,h)}h
 =e^{-t|\omega|^2}\widehat{w[U_0]}(k,h).
\]
The heat estimates for $L$ therefore apply to the odd velocity $w[L]$.
This proves \eqref{s-eq:main-sobolev}.

For $2\leqslant p\leqslant\infty$, horizontal Parseval and interpolation
give
\[
 \|v\|_{L_H^pL_z^\infty}
 \leqslant C\sum_h
   \|\widehat v(\cdot,h)\|_{\ell^1}^{1-2/p}
   \|\widehat v(\cdot,h)\|_{\ell^2}^{2/p}
 \leqslant C2^{-2n/p}\sum_h
          \big(\|\widehat v(\cdot,h)\|_{\ell^1_k}+2^n\|\widehat v(\cdot,h)\|_{\ell^2_k}\big).
\]
Apply this estimate to $r$, $2^{-n}\nabla r$ and $w[r]$.
For $h\ne0$,
\[
 2^{-n/2}(1+\sqrt\lambda)a_n(h)+2^{-n}\frac{|k|}{|h|}a_n(h)
 \leqslant 1+3\sqrt\lambda\leqslant Ce^{\sqrt\lambda/4}.
\]
At $h=0$ only the first term occurs. Thus on $I_n$,
\begin{align*}
 &2^{-n/2}\big(\|r\|_{L_H^pL_z^\infty}+2^{-n}\|\nabla r\|_{L_H^pL_z^\infty}\big)
    +2^{-n}\|w[r]\|_{L_H^pL_z^\infty}\\
 &\quad\leqslant C2^{-2n/p}\|e^{\sqrt\lambda/4}r[x_n](s)\|_{Z_n}
 \leqslant C_\alpha2^{-n(2/p+\alpha)}
\end{align*}
by \eqref{s-eq:weighted-real}. In particular,
\begin{equation}\label{s-eq:mixed-physical-trace}
\begin{aligned}
 \|r\|_{L_H^pL_z^\infty}+2^{-n}\|\nabla r\|_{L_H^pL_z^\infty}
 &\leqslant C_\alpha 2^{n(1/2-2/p-\alpha)},\\
 \|w[r]\|_{L_H^pL_z^\infty}
 &\leqslant C_\alpha 2^{n(1-2/p-\alpha)} .
\end{aligned}
\end{equation}
For each finite $p\geqslant2$, choosing $\max\{0,1/2-2/p\}<\alpha<1/2$
makes the first bound tend to zero, including the term with
$\sqrt t\,\nabla r$. For $2\leqslant p<4$, the choice
$1-2/p<\alpha<1/2$ gives decay of both bounds.

Apply the same interpolation to each heat packet with $j$ in place of
$n$. By \eqref{s-eq:carrier-l1l2} and $|k|/|h|\leqslant C$, the
$L_H^pL_z^\infty$ bound for the $j$th packet of $L$ or $w[L]$ is
$C2^{j(1/2-2/p)}e^{-c4^{j-n}}$, with a further factor $C2^j$ for one
derivative. On this packet $1-e^{-t|\omega|^2}\leqslant C\min\{1,t4^j\}$.
Thus for $2\leqslant p<4$,
\begin{align*}
 \|(u,w[u])(t)-(U_0,w[U_0])\|_{L_H^pL_z^\infty}
 &\leqslant C_\alpha2^{n(1-2/p-\alpha)}
      +C\sum_{j\geqslant j_0}2^{j(1/2-2/p)}\min\{1,t4^j\}\\
  &\leqslant C_\alpha2^{n(1-2/p-\alpha)}
   +C\Big(4^{-n}\sum_{j_0\leqslant j\leqslant n}2^{j(5/2-2/p)}
                +\sum_{j>n}2^{j(1/2-2/p)}\Big)\\
  &\leqslant C_\alpha2^{n(1-2/p-\alpha)}
   +C_p2^{n(1/2-2/p)}\longrightarrow0\qquad(t\downarrow0),
\end{align*}
where $\alpha>1-2/p$. The cases $1\leqslant p<2$ follow from $p=2$.
For $2\leqslant p\leqslant\infty$ the packet bounds also yield
\begin{align*}
 \|\nabla u\|_{L_H^pL_z^\infty}
 &\leqslant C_\alpha 2^{n(3/2-2/p-\alpha)}
           +C\sum_{j\geqslant j_0}2^{j(3/2-2/p)}e^{-c4^{j-n}}
 \leqslant C_p 2^{n(3/2-2/p)},\\
 \|L\|_\infty+\|w[L]\|_\infty
 &\leqslant C\sum_{j\geqslant j_0}2^{j/2}e^{-c4^{j-n}}
 \leqslant C2^{n/2}.
\end{align*}
In particular $\sqrt t\,\|\nabla u\|_{L_H^pL_z^\infty}
\leqslant C_p2^{n(1/2-2/p)}\to0$ for $2\leqslant p<4$, and the
case $p=2$ gives convergence for $1\leqslant p<2$. Moreover,
\[
 \|(u,w[u])\|_\infty
 \leqslant C2^{n/2}+C_\alpha 2^{n(1/2-\alpha)}
             +C_\alpha2^{n(1-\alpha)}
 \leqslant C_\alpha2^{n(1-\alpha)} .
\]
For $1\leqslant q<4$, choose $0<\alpha<1/2$ with $q(1-\alpha)<2$. Then
\[
 \int_0^{4T}\|(u,w[u])\|_\infty^q\,dt
 \leqslant C_\alpha\sum_{n\geqslant n_0}2^{n(q(1-\alpha)-2)}<\infty .
\]

\medskip\noindent\textbf{The borderline norms.}
By \eqref{s-eq:isolated-mode}, the coefficient of $L(t)$ at $h_{n,2}$ is
$2^{n/2}\sqrt{|\beta|/2}\,e^{-t h_{n,2}^2}(e^{t\Delta_H}f_n)e_2$.
On $I_n$, $t|k|^2\leqslant1$ on the support of $\widehat f_n$.
The ball used after \eqref{s-eq:isolated-mode} and Parseval give
\[
 c4^{-n}\leqslant e^{-2}\|f_n\|_2^2
 \leqslant\|e^{t\Delta_H}f_n\|_2^2
 \leqslant\|f_n\|_1\|e^{t\Delta_H}f_n\|_\infty
 \leqslant 4^{-n}\|f\|_{L^1(\mathbb R^2)}\|e^{t\Delta_H}f_n\|_\infty .
\]
The last two inequalities follow from $L^1$ contraction and
\eqref{s-eq:periodic}. Hence $\|e^{t\Delta_H}f_n\|_\infty\geqslant c$.
To compare this coefficient with the correction, use the original
exponent of the contraction. By \eqref{s-eq:phys-trajectory} and
\eqref{s-eq:liftinverse},
\[
 2^{-n/2}\|r(t)\|_\infty
 \leqslant\|r[x_n]\|_{[1/4,1]}
 \leqslant C_\alpha\delta_0^2+C(1+n)2^{-n/2}.
\]
The coefficient at $h_{n,2}$ and $th_{n,2}^2\leqslant9$ now give
\begin{align*}
 \pi^{-1}\|u(t)\|_{L_H^\infty L_z^1}
 &\geqslant 2^{n/2}\sqrt{|\beta|/2}\,e^{-th_{n,2}^2}
      \|e^{t\Delta_H}f_n\|_\infty-\|r(t)\|_\infty\\
 &\geqslant 2^{n/2}\big(c-C_\alpha\delta_0^2-C(1+n)2^{-n/2}\big).
\end{align*}
Choosing $\delta_0$ small and then $n_0$ large gives
\[
 c2^{n/2}\leqslant\|u(t)\|_{L_H^\infty L_z^1}
 \leqslant\pi\|u(t)\|_\infty\leqslant C2^{n/2}.
\]
Thus $T_*=T$ suffices for large $n_0$. For $1\leqslant q\leqslant\infty$,
\[
 ct^{-1/4}\leqslant\pi^{-1}\|u(t)\|_{L_H^\infty L_z^1}
 \leqslant\pi^{-1/q}\|u(t)\|_{L_H^\infty L_z^q}
 \leqslant\|u(t)\|_\infty\leqslant Ct^{-1/4}.
\]
In particular $\|u\|_\infty\in L^{4,\infty}(0,T)\setminus L^4(0,T)$.
Positivity and conservation of mass give
$\|L(t)\|_{\infty,z}\leqslant e^{t\Delta_H}\|U_0\|_{\infty,z}$.
For $A>0$, by convexity and Proposition~\ref{s-prop:endpoint},
\begin{align*}
 A|\{\|L(t)\|_{\infty,z}>2A\}|
 &\leqslant\int_{\Omega_H}(\|L(t)\|_{\infty,z}-A)_+\,dx_H
 \leqslant\int_{\Omega_H}(\|U_0\|_{\infty,z}-A)_+\,dx_H\\
 &=\int_A^\infty|\{\|U_0\|_{\infty,z}>s\}|\,ds\leqslant C A^{-3}.
\end{align*}
Hence by \eqref{s-eq:mixed-physical-trace} at $p=4$,
\[
 |\{\|u(t)\|_{\infty,z}>3A\}|
 \leqslant |\{\|L(t)\|_{\infty,z}>2A\}|
       +A^{-4}\|r(t)\|_{L_H^4L_z^\infty}^4\leqslant CA^{-4}
 \qquad (0<t\leqslant4T).
\]
This gives the weak $L^4$ bound near zero. For any $t>0$ and all
sufficiently large $A>2\pi\|u(t)\|_\infty$,
\[
 |\{\|u(t)-U_0\|_{1,z}>A/2\}|
 \geqslant|\{\|U_0\|_{1,z}>A\}|\geqslant cA^{-4}.
\]
Consequently, uniformly in $t>0$,
\[
 \|u(t)-U_0\|_{L_H^{4,\infty}L_z^1}
 \geqslant \tfrac A2|\{\|u(t)-U_0\|_{1,z}>A/2\}|^{1/4}
 \geqslant \tfrac12 c^{1/4}.
\]

\medskip\noindent\textbf{The solution map.}
Fix $t>0$. For every member of the family and every $s>0$,
the strong solution with initial velocity $u(s)$ takes the value
$u(t+s)$ at time $t$. For $1\leqslant p<4$,
\[
 u(s)\to U_0\quad\text{in }L^2\cap L_H^pL_z^\infty,\qquad
 u(t+s)\to u(t)\quad\text{in }L^2\qquad(s\downarrow0).
\]
Yet \eqref{s-eq:physical-reading} and Proposition~\ref{prop:restart}
give $u^{(\theta)}(t)\ne u^{(\theta')}(t)$ whenever $\theta\ne\theta'$.
Thus the solution map has no continuous extension at $U_0$, even with
values in distributions. Returning to the original units proves
Theorem~\ref{s-thm:main} and Corollary~\ref{s-cor:full-velocity}.\hfill$\square$

\part{Nonuniqueness at the endpoint}\label{part:e}

\section{Oscillations near the walls}\label{sec:wall}

Return to $\Omega_H=(\mathbb R/2\mathbb Z)^2$ and $-1<z<1$.
The layers of the initial velocity \eqref{data} near the two walls
are reflections of one another across $z=0$.

\subsection{Finite approximations}\label{profiles}

On $1<|Y|<2$ the cutoff in \S\ref{intro:wall-data} equals one.
By the choice of the even, nonnegative function $\psi_0$,
\[
 \int\psi_0(\xi)e^{\mathrm iY\cdot\xi}\,d\xi
 =\int\psi_0(\xi)\cos(Y\cdot\xi)\,d\xi
 \geqslant\cos(1/64)\int\psi_0(\xi)\,d\xi=\cos(1/64).
\]
Since $\cos(Y_1/8-\phi)$ does not vanish identically on this annulus,
$|a_{H,0}|$ is bounded away from zero on some ball in it.
The choice of $N$ places the horizontal supports inside the centered
period cell. More precisely, on the support of the $i$th layer,
\[
 r_i/H\leqslant |x_H|\leqslant H^2r_i,\qquad
 10Nr_i<1-|z|<40Nr_i,\qquad 40Nr_{i+1}=5Nr_i .
\]
Thus the layers are disjoint in height. At a given $x_H\ne0$,
\[
 r_i/H\leqslant |x_H|\leqslant H^2r_i
 \quad\Longleftrightarrow\quad
 |x_H|/H^2\leqslant 8^{-i}r_0\leqslant H|x_H|,
\]
so that each column meets at most $1+\lfloor\log_8(H^3)\rfloor$ layers.

All layers have the same $\gamma,\phi,H$. Lemma~\ref{split} determines
$\gamma,\phi$. The choice of $H$ in Section~\ref{proof} precedes that of $N$.

\medskip\noindent\textbf{The finest layer.}
Retain $V_0,\ldots,V_n$ as receivers and add at each wall a source
of horizontal scale $r_{n+1}$. For the source, replace $a_{H,k}$
in \eqref{data} by real smooth amplitudes supported in
$1/H\leqslant |Y|\leqslant H^2$, depending affinely on a finite-dimensional
parameter at that wall. For fixed $H$, the functions entering the affine
combinations in Subsection~\ref{source} are independent of $N,n$.
On fixed closed parameter balls the amplitudes have uniformly bounded
$C^1$ norms and depend continuously on the parameters in $H^3$.

The primitive in \S\ref{intro:wall-data} vanishes at both ends of
each band, including the source bands. Thus every approximation has
zero vertical mean. By disjointness in height,
\[
 \|V_i\|_2^2\leqslant C_H\frac{Nr_i^3}{Nr_i^2}=C_Hr_i,\qquad
 \Big\|U_0-\sum_{i=0}^n V_i\Big\|_2^2
 =\sum_{i>n}\|V_i\|_2^2
 \leqslant C_H r_{n+1}\sum_{j\geqslant0}8^{-j}.
\]
The squared norm of the added layer is at most $C_Hr_{n+1}$ as well.
Thus the approximations converge to $U_0$ in $L^2$, uniformly in both
parameters.

\subsection{Idea of the proof}\label{wall:idea}

\noindent\textbf{Vertical displacement.}
In a layer of horizontal size $r_i$ the vertical wavelength is of
order $r_i$, whereas the thickness is of order $Nr_i$. The sizes of
the kinetic energy and of the stress integrated along a column are
therefore
\[
 \frac{r_i^2\,Nr_i}{(\sqrt N\,r_i)^2}=r_i,\qquad
 \frac{Nr_i}{(\sqrt N\,r_i)^2}=\frac1{r_i}.
\]
In particular, $\sum_i r_i<\infty$. With only one horizontal
variable the energy per layer would be of order
$r_i\,Nr_i/(\sqrt N\,r_i)^2=1$.

The vertical velocity at time zero is only of order
$1/(\sqrt N\,r_i)$, owing to the oscillations in \eqref{data}.
For $t>0$, \eqref{eq:column-stress} gives
\[
 (\partial_t-\Delta)w
 =-\operatorname{div}_H\operatorname{div}_H
   \int_z^1\big(u^{\otimes2}-\overline{u^{\otimes2}}\big)\,dy
   +\operatorname{div}_H(wu).
\]
The two horizontal derivatives of the integrated stress can give a
term of order $r_i^{-3}$. Over a time $r_i^2$ the corresponding scales
of the vertical velocity, displacement and change of phase are
\[
 r_i^2 r_i^{-3}=r_i^{-1},\qquad
 r_i^2 r_i^{-1}=r_i,\qquad
 \frac{n_k}{10Nr_i}\,r_i\sim1,
\]
respectively. Proposition~\ref{prop:motion} gives the estimate for
the vertical velocity.

\medskip\noindent\textbf{From phase to stress.}
A common phase shift leaves the squared modulus unchanged. Horizontal
diffusion averages columns with different phase shifts. For two columns,
varying the phase of the second gives
\begin{align*}
 \left.\frac{d}{ds}\right|_{s=0}
 \big|a_{H,k}(Y)+e^{-\mathrm i s}a_{H,k}(Y')\big|^2
 &=2\operatorname{Re}\big[-\mathrm i a_{H,k}(Y')
       (a_{H,k}(Y)+a_{H,k}(Y'))^*\big]\\
 &=2\operatorname{Im}\big[a_{H,k}(Y')a_{H,k}(Y)^*\big].
\end{align*}
Since $a_{H,k}$ is real for $k\ne0$,
\begin{align*}
 \operatorname{Im}\sum_k a_{H,k}(Y')a_{H,k}(Y)^*
 &=\operatorname{Im}\big[a_{H,0}(Y')a_{H,0}(Y)^*\big]\\
 &
 =\gamma\rho_H(Y)\rho_H(Y')
 \big(f_\phi(Y)g_\phi(Y')-g_\phi(Y)f_\phi(Y')\big).
\end{align*}
For the full lattice without cutoffs, the choice of the real amplitudes
makes the freely evolving stress independent of the horizontal position
by \eqref{cov}. Thus its horizontal derivatives vanish, although the
phase derivative above need not vanish.

\medskip\noindent\textbf{Passage between layers.}
The integral of the stress minus its vertical mean from a wall to
the near side of a layer includes all finer layers at that wall.
Section~\ref{chan} gives bounds independent of the number of layers
and determines the vertical velocity induced by this integral.
After rescaling, the integral at the far side of one layer gives
the integral at the near side of the next larger layer.

The phase derivative above determines the linear part of the map
between successive layers. Section~\ref{amplification} establishes
the existence of an expanding subspace. If the space-time $L^2$ norm
of the vertical velocity induced by the incoming stress is at most one,
Lemma~\ref{transfer} bounds the remainder by a constant times the square
of this norm plus an arbitrarily small error, uniformly in the number of layers.

In Section~\ref{proof} the contracting part is summed from small to
large scales and the expanding part in the reverse order. Adjusting
only the finest layer then gives opposite nonzero projections at the
two walls in the outermost layer. The energy of the finest layer tends
to zero while the difference at the outermost scale persists.
Reflection and the continuous dependence of a Fourier coefficient on
the source parameters yield the interval in Theorem~\ref{main}.
Subsection~\ref{walls} proves Proposition~\ref{prop:motion}.

\section{The evolution of a layer}\label{chan}

At scale $r_i$ the finer layers enter through the stress integrated
from the wall. Bounds independent of the number of layers allow
the identification of this stress as $N\to\infty$.

\subsection{Estimates for the heat semigroup}\label{pre:heat}

\noindent\textbf{The projected heat semigroup.}
Extend a smooth horizontal field $f$ by even reflection across the
walls with period $4$ in $z$. For every $\tau>0$,
\begin{equation}\label{eq:projected-bounds}
 \|\nabla e^{\tau\Delta}\Prh f\|_X
   \leqslant C\tau^{-1/2}\|f\|_X .
\end{equation}
Even reflection doubles both column integrals, since the modulus of
the reflected gradient is even. Periodizing the Gaussian in all
three variables gives
\[
 \|\nabla e^{\tau\Delta} f\|_X
 \leqslant \|f\|_X\int_{\mathbb R^3}
 \frac{|x|}{2\tau}\frac{e^{-|x|^2/(4\tau)}}{(4\pi\tau)^{3/2}}\,dx
 \leqslant C\tau^{-1/2}\|f\|_X .
\]
The projection term is independent of $z$ and satisfies
\[
 \nabla_H e^{\tau\Delta_H}\nabla_H\Delta_H^{-1}
                 \operatorname{div}_H\bar f
 =-\int_\tau^\infty\nabla_H^2e^{s\Delta_H}
                 \operatorname{div}_H\bar f\,ds .
\]
Both sides vanish at zero frequency. Summing the planar Gaussians
over the lattice $2\mathbb Z^2$ gives
\begin{align*}
 \|\nabla e^{\tau\Delta}(\mathrm{Id}-\Prh) f\|_X
 &\leqslant 2\|\bar f\|_{\infty,H}
       \int_\tau^\infty \int_{\Omega_H}|\nabla_H^3 e^{s\Delta_H}(x_H)|\,dx_H\,ds\\
 &\leqslant 2C\|\bar f\|_{\infty,H}\int_\tau^\infty s^{-3/2}\,ds
 \leqslant C\tau^{-1/2}\|f\|_X ,
\end{align*}
where the absolute value refers to the differentiated heat kernel.

\medskip\noindent\textbf{The initial velocity.}

\begin{lemma}\label{lem:datum}
Fix any positive amplitude factor, real phase and integer $H\geqslant2$
in \S\ref{intro:wall-data}. For all sufficiently large $N$ as in
\eqref{data}, $U_0\in\mathcal H$ is
nonzero, even in $z$, with zero second component and zero vertical
mean. Moreover $w[U_0]\in L^2$ and, for $1\leqslant p,q\leqslant\infty$,
\[
 U_0\in L_H^pL_z^q\quad\Longleftrightarrow\quad
 2/p+1/q>1\quad\text{or}\quad(p,q)=(\infty,1).
\]
For every Leray--Hopf weak solution from $U_0$ and every $t>0$,
\[
 c_H\sqrt N\leqslant\|u(t)-U_0\|_X,\qquad
 \|U_0\|_X\leqslant C_H\sqrt N,
\]
where $c_H>0$ and $C_H$ are independent of $N,t$ and the solution.
\end{lemma}

\begin{proof}
Each $V_i$ is even, has zero second component and integrates to zero
on each half-column by the primitive in \S\ref{intro:wall-data}.
With $D$ as in \eqref{data}, integration on the upper half-column
and odd reflection give
\begin{align*}
 w[V_i](x_H,z)&=\int_z^1\partial_1(V_i\cdot e_1)(x_H,y)\,dy\\
 &=\operatorname{sgn}(z)\frac{10\sqrt N}{r_i}
 \operatorname{Re}\sum_k\frac{\mathrm i}{n_k}
 (\partial_1 a_{H,k})(x_H/r_i)\chi(D)e^{-\mathrm i n_kD}.
\end{align*}
Thus $V_i$ and $w[V_i]$ are supported in the same pair of bands.
Their horizontal support has area at most $C_Hr_i^2$ and each band
has thickness $30Nr_i$. Since $n_k\geqslant N$,
\begin{align*}
 \|V_i\|_\infty+\|w[V_i]\|_\infty
 &\leqslant C_H/(\sqrt N\,r_i),\\
 \|V_i\|_2^2+\|w[V_i]\|_2^2
 &\leqslant C_H\frac{Nr_i^3}{Nr_i^2}=C_Hr_i .
\end{align*}
By disjointness in height,
\[
 \left\|\sum_{j>i} V_j\right\|_2^2+
 \left\|\sum_{j>i} w[V_j]\right\|_2^2
 \leqslant C_H\sum_{j>i}r_j\leqslant C_Hr_{i+1}.
\]
Both series converge in $L^2$. Passing to the limit in the mean
and in \eqref{eq:diagnostic} in distributions gives
\[
 \overline{U_0}=\sum_i\overline{V_i}=0,\qquad
 U_0\in\mathcal H,\qquad w[U_0]=\sum_i w[V_i]\in L^2 .
\]

The support bounds also give
\[
 \|V_i\|_{L_H^pL_z^q}
 \leqslant C_H\frac{r_i^{2/p}(Nr_i)^{1/q}}{\sqrt N\,r_i}
 =C_HN^{1/q-1/2}r_i^{2/p+1/q-1}.
\]
This is summable for $2/p+1/q>1$. At the endpoint, by the horizontal
supports in \eqref{data}, for $x_H\ne0$,
\[
 \int |U_0(x_H,z)|\,dz
 \leqslant\sum_{|x_H|/H^2\leqslant r_i\leqslant H|x_H|}
 \frac{C_HNr_i}{\sqrt N\,r_i}
 \leqslant C_H(1+\log_8(H^3))\sqrt N .
\]

Conversely, only layer $i$ contributes on $1/2<D<4$ near the
upper wall. Uniformly in $i$ and in $Y$ with $r_iY$ in the
centered period cell,
\begin{equation}\label{square}
 \int_{1/2}^4\left|\sqrt N\,r_i U_0(r_iY,1-10Nr_iD)\right|^2
          \,dD
 =\tfrac12\sum_k|a_{H,k}(Y)|^2+O_H(N^{-1/2}).
\end{equation}
For this and the subsequent averaging in depth, let $A_k$ be a
finite family of continuous functions of $D$. Then
\begin{align*}
 \int_{1/2}^\zeta\left|\operatorname{Re}\sum_k A_k e^{-\mathrm i n_kD}\right|^2dD
 -\tfrac12\int_{1/2}^\zeta\sum_k|A_k|^2\,dD
 &=\tfrac12\operatorname{Re}\sum_{j,k}\int_{1/2}^\zeta
       A_j A_k e^{-\mathrm i(n_j+n_k)D}\,dD\\
 &\quad+\tfrac12\operatorname{Re}\sum_{j\ne k}\int_{1/2}^\zeta
       A_j A_k^* e^{-\mathrm i(n_j-n_k)D}\,dD .
\end{align*}
For $C^1$ amplitudes, integration by parts gives
\[
 \left|\int_{1/2}^\zeta A_j A_k e^{-\mathrm i(n_j+n_k)D}\,dD\right|
 \leqslant\frac{2\|A_jA_k\|_\infty+\|\partial_D(A_jA_k)\|_1}{n_j+n_k}.
\]
For the second sum the same bound holds with $A_k^*$ in place of
$A_k$ and denominator $|n_j-n_k|\geqslant\sqrt N$. Thus both sums
are $O(N^{-1/2})$ for fixed $C^1$ amplitudes and, by uniform
approximation, $o(1)$ for continuous amplitudes, uniformly for
$1/2\leqslant\zeta\leqslant4$. For $A_k=\chi a_{H,k}(Y)$,
\[
 \tfrac12\int_{1/2}^4\sum_k |A_k|^2\,dD
 =\tfrac12\sum_k |a_{H,k}(Y)|^2,\qquad
 \sum_k\|\chi' a_{H,k}(Y)/n_k\|_\infty\leqslant C_H/N .
\]
The terms containing $\chi'/n_k$ therefore contribute $O_H(N^{-1})$
to the square, proving \eqref{square}.

On the ball in $1<|Y|<2$ from Subsection~\ref{profiles},
$|a_{H,0}|\geqslant c_H>0$. For large $N$ the right hand side of
\eqref{square} is at least $c_H^2/4$. Since
$|dz|/(\sqrt N\,r_i)^2=(10/r_i)\,dD$ in the change of variables,
on the $r_i$-dilate of the ball,
\begin{align*}
 \frac{c_H}{r_i}
 &\leqslant\int_{10Nr_i<1-z<40Nr_i}|U_0(x_H,z)|^2\,dz\\
 &\leqslant\frac{C_H}{\sqrt N\,r_i}
          \int_{10Nr_i<1-z<40Nr_i}|U_0(x_H,z)|\,dz\\
 &\leqslant\frac{C_H}{\sqrt N\,r_i}(30Nr_i)^{1-1/q}
                    \|U_0(x_H,\cdot)\|_{q,z}.
\end{align*}
In particular,
\[
 U_0\ne0,\qquad \|U_0(x_H,\cdot)\|_{q,z}
 \geqslant c_H N^{1/q-1/2}r_i^{1/q-1}.
\]
For $q>1$ the lower bound tends to infinity with $i$, excluding
$p=\infty$. For $p<\infty$ the dilates are disjoint and have area
proportional to $r_i^2$. Hence, if $2/p+1/q\leqslant1$,
\[
 \|U_0\|_{L_H^pL_z^q}^p
 \geqslant c_H\sum_{i\geqslant0} r_i^2
 (c_H N^{1/q-1/2}r_i^{1/q-1})^p
 =c_H(c_H N^{1/q-1/2})^p\sum_{i\geqslant0}r_i^{2+p(1/q-1)}=\infty .
\]

The first two lines of the band estimate give
\[
 \int_{10Nr_i<1-z<40Nr_i}|U_0(x_H,z)|\,dz\geqslant c_H\sqrt N
\]
on the same dilate. For fixed $t>0$, $\|u(t)\|_\infty<\infty$
by Proposition~\ref{prop:restart}. On these columns,
\begin{align*}
 \|u(t)-U_0\|_X
 &\geqslant\int_{10Nr_i<1-z<40Nr_i}
       \big(|U_0(x_H,z)|-|u(t,x_H,z)|\big)\,dz\\
 &\geqslant c_H\sqrt N-30Nr_i\|u(t)\|_\infty
 \longrightarrow c_H\sqrt N\qquad(i\to\infty).
\end{align*}
\end{proof}

\subsection{Uniform estimates in the channel}\label{uniform}

\noindent\textbf{Rescaling near a wall.}

Consider a finite approximation from Subsection~\ref{profiles}.
For fixed $n,N$ its initial velocity depends continuously in $H^3$
on the two source parameters. By the proof of Proposition~\ref{prop:restart}
the same holds for the solution in $C([0,T];H^3)$ for every finite $T$.
At the $i$th scale write
\[
 (t,x_H,z)=(r_i^2s,r_iY,10r_iZ),\qquad
 U=\sqrt N\,r_i u,\qquad W=r_iw/10 .
\]
Consider first the upper wall. Reflection gives the same equations
at the lower wall with the sign of $W$ reversed. Write
\[
 |Z|<MN,\qquad M=\frac1{10Nr_i}=\frac{8^iN}{20},\qquad
 \zeta=M-Z/N,\qquad D=\min(\zeta,2M-\zeta).
\]
Here $\zeta$ measures depth from the upper wall and $D$ from the
nearer wall as in \eqref{data}. The argument $\zeta$ in a velocity
field stands for $Z=N(M-\zeta)$. In the centered horizontal cell
$|Y|$ is the distance to zero on the torus. Both horizontal periods
are $2/r_i=20NM$.

Only the deviation of the stress from its vertical average enters
the equation for $W$. Accordingly, put
\[
 J(\zeta)=\int_0^\zeta
 \big(U^{\otimes2}(s,Y,y)-\overline{U^{\otimes2}}(s,Y)\big)\,dy,
 \qquad
 \overline{U^{\otimes2}}=\frac1{2M}\int_0^{2M} U^{\otimes2}(s,Y,y)\,dy .
\]
In particular $J(0)=J(2M)=0$. Since $\partial_z=(10r_i)^{-1}\partial_Z$,
the equations in these variables, with $\nabla=(\nabla_Y,\partial_Z)$, are
\begin{equation}\label{eqs}
\begin{aligned}
 (\partial_s-\Delta_Y-\tfrac1{100}\partial_Z^2)U
 &=-\frac{U\cdot\nabla_Y U}{\sqrt N}-W\partial_Z U
       +\frac{\mathrm{Id}-\Prh}{\sqrt N}\operatorname{div}_Y\overline{U^{\otimes2}},\\
 (\partial_s-\Delta_Y-\tfrac1{100}\partial_Z^2)W
 &=-\operatorname{div}_Y\operatorname{div}_Y J(\zeta)
       +\frac1{\sqrt N}\operatorname{div}_Y(WU),\\
 W&=\frac1{\sqrt N}\operatorname{div}_Y\int_Z^{MN}U\,dZ' .
\end{aligned}
\end{equation}
Indeed, the diagnostic relation and the wall conditions give
\begin{align*}
 \partial_Z W&=-N^{-1/2}\operatorname{div}_YU,\qquad
 \operatorname{div}_Y\bar U=0,\\
 N^{-1/2} U\cdot\nabla_YU+W\partial_ZU
 &=N^{-1/2}\operatorname{div}_YU^{\otimes2}+\partial_Z(WU),\\
 \overline{N^{-1/2} U\cdot\nabla_YU+W\partial_ZU}
 &=N^{-1/2}\operatorname{div}_Y\overline{U^{\otimes2}} .
\end{align*}
On fields independent of $Z$,
\[
 \mathrm{Id}-\Prh=\nabla_Y\Delta_Y^{-1}\operatorname{div}_Y,\qquad
 (\mathrm{Id}-\Prh)(\partial_s-\Delta_Y)\bar U=0 .
\]
Applying $\mathrm{Id}-\Prh$ to the mean equation therefore gives the
pressure term in \eqref{eqs}. For the second equation, integrate
the first from $Z$ to $MN$ and apply $N^{-1/2}\operatorname{div}_Y$.
Since $\partial_ZU=W=0$ at $MN$,
\begin{align*}
 N^{-1/2}\operatorname{div}_Y\int_Z^{MN}\partial_{Z'}^2U\,dZ'
 &=-N^{-1/2}\operatorname{div}_Y\partial_Z U=\partial_Z^2 W,\\
 -N^{-1/2}\operatorname{div}_Y\int_Z^{MN}\partial_{Z'}(WU)\,dZ'
 &=N^{-1/2}\operatorname{div}_Y(WU),\\
 -N^{-1}\operatorname{div}_Y\int_Z^{MN}
 \big(\operatorname{div}_Y U^{\otimes2}
 -(\mathrm{Id}-\Prh)\operatorname{div}_Y\overline{U^{\otimes2}}\big)\,dZ'
 &=-\operatorname{div}_Y\operatorname{div}_Y J(\zeta).
\end{align*}
The last identity follows from
$\operatorname{div}_Y(\mathrm{Id}-\Prh)=\operatorname{div}_Y$ on the mean and
\[
 \frac1N\int_Z^{MN}\big(U^{\otimes2}-\overline{U^{\otimes2}}\big)\,dZ'
 =\int_0^{M-Z/N}\big(U^{\otimes2}-\overline{U^{\otimes2}}\big)\,dy
 =J(\zeta),\qquad Z'=N(M-y).
\]

\begin{lemma}\label{bounds}
Put $r=r(s)=\sqrt{(r_{n+1}/r_i)^2+s}$. For sufficiently large
$N$, on $10r\leqslant M$,
\begin{equation}\label{point}
 |U|+r|\nabla U|\leqslant \frac C{r+|Y|+D},\qquad
 |W|\leqslant\frac C{r+|Y|}.
\end{equation}
The constants and the lower bound on $N$ depend only on the fixed
profiles and the parameter ball. They are independent of $i,n$.
\end{lemma}

\begin{proof}
\noindent\textbf{Initial bounds.}
In the coordinates of scale $r_i$, the $j$th band lies in
$r_j/r_i<D<4r_j/r_i$, $|Y|\leqslant H^2r_j/r_i$.
In its own coordinates, at scale $r_j$, $\partial_Z D=-1/N$ near
the upper wall. The primitive in \S\ref{intro:wall-data} satisfies
\[
 \left(\chi(D)+\frac{\mathrm i}{n_k}\chi'(D)\right)e^{-\mathrm i n_kD}
 =-\partial_Z\left(\frac{\mathrm i N}{n_k}\chi(D)e^{-\mathrm i n_kD}\right).
\]
The primitive vanishes in both gaps and changes sign at the opposite wall.
Since $1\leqslant n_k/N<2$, the velocity, its gradient and the horizontal
divergence of the primitive are bounded in these variables.
Rescaling to $r_i$ multiplies the velocities by $r_i/r_j$ and
their gradients by $(r_i/r_j)^2$. Thus on the $j$th band,
\[
 |U(0)|+\frac{r_j}{r_i}|\nabla U(0)|+\sqrt N\,|W(0)|
 \leqslant C\frac{r_i}{r_j}.
\]
Off the bands all three terms vanish. Since on each band
\[
 r(0)=r_{n+1}/r_i\leqslant r_j/r_i,\qquad
 r(0)+|Y|+D\leqslant(1+H^2+4)r_j/r_i,
\]
it follows that
\[
 |U(0)|+r(0)|\nabla U(0)|+\sqrt N\,|W(0)|\leqslant C/(r(0)+|Y|+D).
\]

\medskip\noindent\textbf{Heat estimates.}
For $0\leqslant s'<s$, $\tau=s-s'$, $0<\beta<2$ and $j=0,1,2$,
the horizontal heat kernel on the scaled torus satisfies
\begin{equation}\label{ker}
 \big|\nabla_Y^j e^{\tau\Delta_Y}\big|*(r(s')+|Y|)^{-\beta}
       \leqslant C_{j,\beta}\tau^{-j/2}(r+|Y|)^{-\beta}.
\end{equation}
The absolute values refer to the kernels. For $\beta=1$,
\eqref{ker} holds also for the projected kernel in the second
line below. Indeed, for $0<\tau\leqslant M^2/100$,
\begin{align*}
 |\nabla_Y^j e^{\tau\Delta_Y}|&\leqslant C_j\tau^{-1-j/2}e^{-c|Y|^2/\tau},
                 && j=0,1,2,\\
 |\nabla_Y^{j-1}e^{\tau\Delta_Y}(\mathrm{Id}-\Prh)\operatorname{div}_Y|
       &\leqslant C_j(\sqrt\tau+|Y|)^{-2-j},&& j=1,2 .
\end{align*}
Indeed, at a point in the centered cell every translate by a nonzero lattice
index $k$ is at distance at least $\max(|Y|,c|k|/r_i)$ from zero.
Summing the Gaussian bounds gives the first line. For the second,
as in Subsection~\ref{pre:heat}, integrate the planar kernel first.
At distance $|Y|$ its absolute value is bounded by
\[
 C_j\int_\tau^\infty v^{-2-j/2}e^{-c|Y|^2/v}\,dv
 \leqslant C_j(\sqrt\tau+|Y|)^{-2-j}.
\]
Here $j=1,2$ and $\sqrt\tau+|Y|\leqslant M/10+\sqrt2/r_i\leqslant C/r_i$.
Hence the sum over the other translates is at most
\[
 C_j\sum_{k\ne0}(\sqrt\tau+c|k|/r_i)^{-2-j}
 \leqslant C_j r_i^{2+j}\sum_{k\ne0}|k|^{-2-j}
 \leqslant C_j(\sqrt\tau+|Y|)^{-2-j}.
\]
Each differentiated Gaussian has zero integral, as required at frequency zero.
Both kernels have $L^1$ norm at most $C_j\tau^{-j/2}$.
On $|Y'|<(\sqrt\tau+|Y|)/2$ both kernels at $Y-Y'$ are bounded by
$C_j\tau^{-j/2}(\sqrt\tau+|Y|)^{-2}$. For $0<\beta<2$, polar integration gives
\begin{align*}
 &\int_{|Y'|<(\sqrt\tau+|Y|)/2}(r(s')+|Y'|)^{-\beta}\,dY'\\
 &\quad\leqslant C_\beta(\sqrt\tau+|Y|)^2
  \min\{r(s')^{-\beta},(\sqrt\tau+|Y|)^{-\beta}\}\\
 &\quad\leqslant C_\beta(\sqrt\tau+|Y|)^2(r(s')+\sqrt\tau+|Y|)^{-\beta}.
\end{align*}
On the complement,
\[
 (r(s')+|Y'|)^{-\beta}
 \leqslant 2^\beta(r(s')+\sqrt\tau+|Y|)^{-\beta}
 \leqslant 2^\beta(r+|Y|)^{-\beta}.
\]
The $L^1$ bound on the kernels now gives \eqref{ker}.

For $0<\tau=s-s'\leqslant r^2/4$, $r(s')^2=r^2-\tau\geqslant3r^2/4$. The
distance to the nearer wall divided by $N$ remains $1/N$-Lipschitz
after reflection. Thus, using the periodically reflected weights,
\[
 \frac{r+|Y|+D(Z)}{r(s')+|Y'|+D(Z')}
 \leqslant C\left(1+\frac{|Y-Y'|+|Z-Z'|/N}{r}\right).
\]
Integrating against the full Gaussian or its first derivative gives
\[
 \left|\nabla^j e^{\tau(\Delta_Y+\partial_Z^2/100)}\right|*
 \frac{1}{r(s')+|Y|+D}
 \leqslant \frac{C\tau^{-j/2}(1+\sqrt\tau/r)}{r+|Y|+D}
 \leqslant \frac{C\tau^{-j/2}}{r+|Y|+D},\qquad j=0,1.
\]

\medskip\noindent\textbf{The gradient of the horizontal velocity.}
Let $R\geqslant2$ be independent of $i,n,N$, with its value to
be fixed below. The constants $C$ are independent of $R$.
Suppose that up to time $s$,
\[
 (r+|Y|+D)|U|\leqslant R,\qquad
 (r+|Y|)|W|\leqslant R^4,\qquad
 r(r+|Y|+D)|\nabla U|\leqslant R^7 .
\]
The initial estimates give strict inequalities for large $R$.
To improve the gradient bound on the last $\min(s,r^2/R^{10})$
units of time, first integrate the stress in \eqref{eqs} in depth.
Since $D=\min(y,2M-y)$ at depth $y$,
\begin{align*}
 \int_0^{2M}|U|^2\,dy
 &\leqslant 2R^2\int_0^M\frac{dy}{(r+|Y|+y)^2}\leqslant \frac{2R^2}{r+|Y|},\\
 \int_0^{2M}|\nabla_Y(U^{\otimes2})|\,dy
 &\leqslant \frac{4R^8}r\int_0^M\frac{dy}{(r+|Y|+y)^2}
 \leqslant \frac{4R^8}{r(r+|Y|)} .
\end{align*}
Using $0\leqslant \zeta\leqslant2M$ in the definition of $J$ gives
\begin{equation}\label{stress}
 |J|+M|\overline{U^{\otimes2}}|\leqslant CR^2/(r+|Y|),\qquad
 |\nabla_YJ|+M|\nabla_Y\overline{U^{\otimes2}}|
       \leqslant CR^8/[r(r+|Y|)] .
\end{equation}
On this time interval $r(s')\sim r$. Hence
\begin{align*}
 |N^{-1/2}U\cdot\nabla_Y U+W\partial_Z U|
 &\leqslant \frac{C(R/\sqrt N+R^4)}{r+|Y|}
             \frac{R^7}{r(r+|Y|+D)}
 \leqslant\frac{CR^{11}}{r^2(r+|Y|+D)} .
\end{align*}
For $s\leqslant r^2/R^{10}$, $r(0)\sim r$ and the initial gradient
bound applies. Otherwise the derivative on the free heat kernel
costs $C(r^2/R^{10})^{-1/2}=CR^5/r$. In the pressure term the
vertical derivative vanishes and one horizontal derivative falls
on the mean stress. By \eqref{stress} and \eqref{ker},
\begin{align*}
 |\nabla U(s)|
 &\leqslant \frac{CR^6}{r(r+|Y|+D)}
 +C\int_0^{r^2/R^{10}}
 \left(\frac{R^{11}}{r^2(r+|Y|+D)}
 +\frac{R^8}{M\sqrt N\,r(r+|Y|)}\right)\frac{d\tau}{\sqrt\tau},\\
 r(r+|Y|+D)|\nabla U(s)|
 &\leqslant CR^6+\frac{C}{R^5}(R^{11}+R^8/\sqrt N)
 \leqslant CR^6 .
\end{align*}
Here
\[
 \int_0^{r^2/R^{10}}\frac{d\tau}{\sqrt\tau}=\frac{2r}{R^5},
 \qquad
 \frac{r+|Y|+D}{M(r+|Y|)}
 \leqslant\frac1M+\frac1{r+|Y|}\leqslant\frac2r .
\]

\medskip\noindent\textbf{Comparison in each column.}
The contribution of the pressure to the horizontal velocity $U$ is
\[
 p_0=N^{-1/2}\int_0^s e^{(s-s')\Delta_Y}(\mathrm{Id}-\Prh)\operatorname{div}_Y
                  \overline{U^{\otimes2}}(s')\,ds' .
\]
By \eqref{ker} and \eqref{stress},
\begin{equation}\label{press}
 |p_0|\leqslant\frac{CR^2}{M\sqrt N(r+|Y|)}
 \int_0^s\frac{ds'}{\sqrt{s-s'}}\leqslant\frac{CR^2r}{M\sqrt N(r+|Y|)} .
\end{equation}
Put $d=(2M/\pi)\cos(\pi Z/(2MN))$. Then
\[
 \frac{2D}{\pi}\leqslant d=\frac{2M}{\pi}\sin\frac{\pi D}{2M}
 \leqslant D,\qquad |d'|\leqslant N^{-1},\qquad
 |d''|=\frac{\pi^2d}{4M^2N^2}\leqslant\frac{C}{MN^2}.
\]
Since $p_0$ is independent of $Z$, subtracting its equation from
\eqref{eqs} and then multiplying by $d$ gives
\begin{align*}
 &(\partial_s-\Delta_Y-\tfrac1{100}\partial_Z^2+W\partial_Z)(U-p_0)
 =-N^{-1/2}U\cdot\nabla_Y U,\\
 &(\partial_s-\Delta_Y-\tfrac1{100}\partial_Z^2+W\partial_Z)(d(U-p_0))\\
 &\qquad=-N^{-1/2}dU\cdot\nabla_Y U+
 (Wd'-d''/100)(U-p_0)-d'\partial_ZU/50 .
\end{align*}
By the bootstrap bounds and \eqref{press},
\begin{align*}
 &N^{-1/2}(r+|Y|+d)|U||\nabla_YU|
  +(|Wd'|+|d''|/100)|U-p_0|+|d'\partial_Z U|/50\\
 &\qquad\leqslant
 \frac{C_R}{\sqrt N\,r(r+|Y|+D)}
 +\frac{C_R}{N(r+|Y|)}
   \left(\frac1{r+|Y|}+\frac1{MN}\right)
 \leqslant\frac{C_R}{\sqrt N\,r(r+|Y|)} .
\end{align*}
For the first equation, division by $r+|Y|$ gives
\[
 N^{-1/2}|U\cdot\nabla_Y U|
 \leqslant\frac{C_R}{\sqrt N\,r(r+|Y|)^2}
 \leqslant\frac{C_R}{\sqrt N\,r^{3/2}(r+|Y|)^{3/2}}.
\]
Regularization of the modulus by $(|\cdot|^2+\delta^2)^{1/2}$
gives the subsolution inequalities with the corresponding absolute
sources. A horizontal heat majorant has zero vertical drift term,
satisfies the Neumann condition in the first comparison and dominates
the zero boundary values in the second. Since
\[
 \int_0^s r(s')^{-3/2}\,ds'=4(\sqrt r-\sqrt{r(0)}),\qquad
 \int_0^s r(s')^{-1}\,ds'=2(r-r(0)),
\]
comparison and \eqref{ker} yield
\begin{align*}
 |U-p_0|(s)&\leqslant\frac{C}{r+|Y|}
 +\frac{C_R}{\sqrt N(r+|Y|)^{3/2}}\int_0^s r(s')^{-3/2}\,ds'
 \leqslant\frac{C+C_R/\sqrt N}{r+|Y|},\\
 d|U-p_0|(s)&\leqslant C
 +\frac{C_R}{\sqrt N(r+|Y|)}\int_0^s r(s')^{-1}\,ds'
 \leqslant C+2C_R/\sqrt N,\\
 (r+|Y|+D)|p_0|&\leqslant CN^{-1/2} R^2
      \left(\frac rM+\frac r{r+|Y|}\right)\leqslant CN^{-1/2} R^2 .
\end{align*}
Consequently, by $D\leqslant\pi d/2$,
\begin{align*}
 (r+|Y|+D)|U|
 &\leqslant (r+|Y|)|U-p_0|+\tfrac\pi2 d|U-p_0|+
                 (r+|Y|+D)|p_0|\\
 &\leqslant C+N^{-1/2} C_R,
\end{align*}
where $C$ depends only on the initial bounds.

\medskip\noindent\textbf{The vertical velocity.}
In the Dirichlet heat formula for $W$, the vertical kernel has mass
at most one. For $\tau=s-s'\geqslant r^2/R^{10}$ both horizontal
derivatives may fall on the kernel. For $\tau<r^2/R^{10}$ leave
one on $J$, with $r(s')\sim r$. By \eqref{ker} and \eqref{stress},
the stress contribution to $(r+|Y|)|W|$ is bounded by
\[
 CR^2\int_{r^2/R^{10}}^{r^2}\frac{d\tau}{\tau}
 +\frac{CR^8}{r}\int_0^{r^2/R^{10}}\frac{d\tau}{\sqrt\tau}
 \leqslant C(R^2\log R+R^3).
\]
For the last term of the second equation in \eqref{eqs}, use
\[
 |WU|\leqslant\frac{R^5}{(r+|Y|)^2}
 \leqslant \frac{R^5}{r^{1/2}(r+|Y|)^{3/2}} .
\]
Since
\[
 \int_0^s(s-s')^{-1/2}(s')^{-1/4}\,ds'
 =s^{1/4}\int_0^1 (1-y)^{-1/2}y^{-1/4}\,dy\leqslant Cs^{1/4},
\]
the corresponding contribution to $(r+|Y|)|W|$ is at most
\[
 \frac{CN^{-1/2} R^5}{(r+|Y|)^{1/2}}
 \int_0^s\frac{ds'}{(s-s')^{1/2}(r(0)^2+s')^{1/4}}
 \leqslant CN^{-1/2} R^5\,\frac{s^{1/4}}{(r+|Y|)^{1/2}}
 \leqslant CN^{-1/2} R^5.
\]
Including the initial term gives
\[
 (r+|Y|)|W|\leqslant C(R^2\log R+R^3)+C(1+R^5)/\sqrt N .
\]
First choose $R$ large enough for the initial bounds and for
\[
 C<R/2,\qquad CR^6<R^7/2,\qquad
 C(R^2\log R+R^3)<R^4/2 .
\]
Then choose $N$ so large that $C_R/\sqrt N<R/2$ and
$C(1+R^5)/\sqrt N<R^4/2$. All three bounds improve strictly,
independently of $i,n$. The result follows by continuity.
\end{proof}

\subsection{The stress at adjacent scales}\label{adjacent:stress}

Before passing to the limit in \eqref{eqs}, consider the stress at two
successive scales. For functions of $(s,Y)$, let $\|\cdot\|$ denote the norm in
$L^2((0,\infty)\times\mathbb R^2)$. To recover the vertical velocity
from the stress and to pass to the next scale, respectively, put
\[
 \mathcal P f(s)=-\int_0^s e^{(s-s')\Delta_Y}
        \operatorname{div}_Y\operatorname{div}_Y f(s')\,ds',\qquad
 \mathcal D f(s,Y)=8f(64s,8Y).
\]
Identify a scalar $f$ with the matrix having $f$ in the $(1,1)$
entry and zeros elsewhere, so that $\mathcal P$ uses
$-\partial_{Y_1}^2 f$. At horizontal frequency $k$,
\begin{align*}
 |\widehat{\mathcal P f}(s,k)|
 &\leqslant\int_0^s |k|^2e^{-(s-s')|k|^2}|\widehat f(s',k)|\,ds',\\
 \|\widehat{\mathcal P f}(\cdot,k)\|_{L^2(0,\infty)}
 &\leqslant\left(\int_0^\infty |k|^2 e^{-\tau|k|^2}\,d\tau\right)
       \|\widehat f(\cdot,k)\|_{L^2(0,\infty)}\leqslant\|\widehat f(\cdot,k)\|_{L^2(0,\infty)}
\end{align*}
by Young's inequality. Plancherel's identity gives
$\|\mathcal P f\|\leqslant\|f\|$, also on any initial time interval
by zero extension of the input. A change of variables gives
\begin{align*}
 (\mathcal D\mathcal P f)(s,Y)
 &=-8\int_0^{64s}\big(e^{(64s-s')\Delta_Y}
                \operatorname{div}_Y\operatorname{div}_Y f(s')\big)(8Y)\,ds'\\
 &=-\frac{8\cdot64}{8^2}\int_0^s e^{(s-s')\Delta_Y}
        \operatorname{div}_Y\operatorname{div}_Y[f(64s',8\cdot)](Y)\,ds'
   =(\mathcal P\mathcal D f)(s,Y),\\
 \|\mathcal D f\|^2&=\frac{8^2}{64\cdot8^2}\|f\|^2=\frac1{64}\|f\|^2.
\end{align*}

\medskip\noindent\textbf{Comparison of adjacent scales.}
For $T>64$ put
\[
 c_T(s)=
 \begin{cases}
 1,&0\leqslant s\leqslant T,\\
 \log(T^2/s)/\log T,&T<s<T^2,\\
 0,&s\geqslant T^2 .
 \end{cases}
\]
Lemma~\ref{bounds} applies at every scale up to physical time
$T_*=r_0^2T^2=4T^2/N^4$ for large $N$. Indeed, for $i\leqslant n+1$,
\[
 \frac{T_*}{r_i^2}=64^iT^2,\qquad
 \frac{10r(64^iT^2)}M
 =\frac{200}{8^iN}\sqrt{(r_{n+1}/r_i)^2+64^iT^2}
 \leqslant\frac{200(1+T)}N\longrightarrow0 .
\]
A superscript $(i)$ indicates the scale $r_i$. Extend inputs to planar
operators by zero outside the centered cell. Suppressing $(s,Y)$ in
$J^{(i)}(\zeta),W^{(i)}(\zeta)$ and leaving the two source parameters
implicit, put at either wall
\[
 F_i=\mathcal P(c_T J^{(i)}(1/2)),\qquad 0\leqslant i\leqslant n+1 .
\]
For fixed $n,N$, continuous dependence in $C_tH^3$ up to $T_*$ gives
continuity of the cut-off stresses in $L^2$ in both parameters,
hence of $F_i$ by boundedness of $\mathcal P$.

The periods and depth scale by eight. Since
$U^{(i-1)}(s,Y,y)=8U^{(i)}(64s,8Y,8y)$,
\begin{align*}
 \overline{(U^{(i-1)})^{\otimes2}}(s,Y)
 &=64\,\overline{(U^{(i)})^{\otimes2}}(64s,8Y),\\
 J^{(i-1)}(s,Y,1/2)
 &=8\int_0^4\big((U^{(i)})^{\otimes2}
             -\overline{(U^{(i)})^{\otimes2}}\big)(64s,8Y,y)\,dy\\
 &=8J^{(i)}(64s,8Y,4).
\end{align*}
This holds after zero extension. Commuting $\mathcal D$ with $\mathcal P$ gives, for $i\geqslant1$,
\begin{equation}\label{adjacent}
 F_{i-1}=\mathcal D\mathcal P\big(c_T(s/64)J^{(i)}(4)\big).
\end{equation}
The input on the right uses times up to $64T^2$ at scale $r_i$,
and $64T^2r_i^2\leqslant T_*$. For $0\leqslant y\leqslant M$,
$D=y$ and $r\geqslant\sqrt s$. Thus \eqref{point} gives
\[
 \|U^{(i)}(s,y)^{\otimes2}\|_{2,Y}
 \leqslant C_H\left(\int_{\mathbb R^2}
     \frac{dY}{(\sqrt s+|Y|+y)^4}\right)^{1/2}
 \leqslant \frac{C_H}{\sqrt s+y}.
\]
Here $C_H$ allows dependence on the fixed finite lists. The same
bound holds at $2M-y$. Since $(\sqrt s+y)^{-1}$ is decreasing,
for $0\leqslant\zeta\leqslant4\leqslant M$,
\begin{equation}\label{log}
 \begin{aligned}
 \|J^{(i)}(s,\zeta)\|_{2,Y}
 &\leqslant C_H\left(\int_0^\zeta\frac{dy}{\sqrt s+y}
             +\frac{\zeta}{M}\int_0^M\frac{dy}{\sqrt s+y}\right)\\
 &\leqslant 2C_H\log(1+\zeta/\sqrt s).
 \end{aligned}
\end{equation}
The slope of $c_T$ in logarithmic time gives
\[
 |c_T(s/64)-c_T(s)|\leqslant\frac{\log64}{\log T}\,\mathbf1_{[T,64T^2]}(s).
\]
Hence, by \eqref{adjacent}, \eqref{log} and $\log(1+x)\leqslant x$
for $x\geqslant0$,
\begin{align}
 \|F_{i-1}-\mathcal D\mathcal P(c_TJ^{(i)}(4))\|
 &\leqslant \tfrac18\|(c_T(s/64)-c_T(s))J^{(i)}(4)\|\notag\\
 &\leqslant \frac{C_H}{\log T}
       \left(\int_T^{64T^2}\frac{ds}s\right)^{1/2}
 \leqslant\frac{C_H}{\sqrt{\log T}} .\label{slow}
\end{align}
This estimate is uniform even when $n-i$ tends to infinity.

\subsection{The limiting equations}\label{limit}

\noindent\textbf{Compactness of the stress.}
Fix $H,T$. Let $N\to\infty$, allowing the truncation index $n$,
the index $0\leqslant i\leqslant n+1$, the wall and the two parameters
to vary with $N$. On a subsequence the parameters converge, the wall
is fixed and the chosen layer is either always a receiver or always the
source. Along a further subsequence,
\begin{equation}\label{strong}
 J^{(i)}\longrightarrow J\quad\text{in }
 C([0,4]_\zeta;L^2((0,T^2)\times\mathbb R^2)).
\end{equation}

For $\delta\leqslant s<s+h\leqslant T^2$, $\delta>0$, restart
the first equation of \eqref{eqs} at $s$. The first moment of the
reflected heat kernel, \eqref{point} and the projected kernel bound
above give, respectively,
\begin{align*}
 \|U^{(i)}(s+h)-U^{(i)}(s)\|_\infty
 &\leqslant C\sqrt h\|\nabla U^{(i)}(s)\|_\infty
 +C_{H,T,\delta}\left(h+\int_s^{s+h}\frac{ds'}{\sqrt{s+h-s'}}\right)\\
 &\leqslant C_{H,T,\delta}\sqrt h .
\end{align*}
Thus for $0\leqslant\zeta\leqslant4$,
\begin{align*}
 |J^{(i)}(s+h,Y,\zeta)-J^{(i)}(s,Y,\zeta)|
 &\leqslant 2\zeta\|(U^{(i)}(s+h))^{\otimes2}-(U^{(i)}(s))^{\otimes2}\|_\infty\\
 &\leqslant C_{H,T,\delta}\|U^{(i)}(s+h)-U^{(i)}(s)\|_\infty
 \leqslant C_{H,T,\delta}\sqrt h ,
\end{align*}
while \eqref{stress} and \eqref{point} give
\[
 |\nabla_Y J^{(i)}|+|\partial_\zeta J^{(i)}|
 =|\nabla_Y J^{(i)}|
 +|(U^{(i)})^{\otimes2}-\overline{(U^{(i)})^{\otimes2}}|
 \leqslant C_{H,\delta}.
\]
Every fixed horizontal ball eventually lies in the cell. Compactness
on each such ball and a diagonal extraction give $J^{(i)}\to J$
locally uniformly in $(s,Y)$ for $s>0$, uniformly in
$0\leqslant\zeta\leqslant4$. By \eqref{log} and \eqref{point},
\begin{align*}
 \sup_{0\leqslant \zeta\leqslant4}\int_0^\delta
       \|J^{(i)}(s,\zeta)\|_{2,Y}^2\,ds
 &\leqslant C_H\int_0^\delta\log^2(1+4/\sqrt s)\,ds
       \longrightarrow0\quad(\delta\downarrow0),\\
 \sup_{0\leqslant \zeta\leqslant4}\|\mathbf1_{|Y|>K}J^{(i)}(s,\zeta)\|_{2,Y}^2
 &\leqslant C_H\int_{|Y|>K}|Y|^{-4}\,dY\leqslant C_H/K^2
       \qquad(K\geqslant1).
\end{align*}
For the second estimate integrate $|\partial_\zeta J^{(i)}|\leqslant C_H|Y|^{-2}$
over at most four units of depth. Both bounds pass to $J$ by Fatou's
lemma. Using the uniform convergence on $[\delta,T^2]\times\{|Y|\leqslant K\}$
gives
\[
 \limsup_{N\to\infty}\sup_{0\leqslant\zeta\leqslant4}
 \int_0^{T^2}\|J^{(i)}(s,\zeta)-J(s,\zeta)\|_{2,Y}^2\,ds
 \leqslant C_H\int_0^\delta\log^2(1+4/\sqrt s)\,ds+\frac{C_HT^2}{K^2}.
\]
Letting $\delta\downarrow0$ and $K\to\infty$ proves \eqref{strong}.

\medskip\noindent\textbf{The vertical velocity at fixed depth.}
For $1/2\leqslant\zeta\leqslant4$ write $Z=N(M-\zeta)+\xi$,
where $\xi\in\mathbb R$ is the vertical displacement in the $Z$ variable.
Extend the input $J$ of $\mathcal P$ by zero past $T^2$. Then,
uniformly for $1/2\leqslant\zeta\leqslant4$ and locally uniformly in
$(s,Y,\xi)$ for $0<s\leqslant T^2$,
\[
 W^{(i)}(s,Y,\zeta-\xi/N)\longrightarrow W(s,Y,\zeta)
      =(\mathcal P J(\zeta))(s,Y).
\]
In the heat formula for $W^{(i)}$ the initial term and the flux
$N^{-1/2}W^{(i)}U^{(i)}$ contribute at most $C_H/\sqrt{Ns}$
by the last estimates in Lemma~\ref{bounds}. For $s\geqslant\delta$
and $0<h<\delta/2$, the two ends of the stress integral are bounded,
using \eqref{stress}, by
\[
 C_H\int_0^h\frac{ds'}{(s-s')\sqrt{s'}}
 +C_{H,\delta}\int_{s-h}^s\frac{ds'}{\sqrt{s-s'}}
 \leqslant C_{H,\delta}\sqrt h .
\]
Indeed, near $s'=0$ both derivatives fall on the kernel, while
near $s'=s$ one remains on the stress. The same bounds hold for
the limit since the horizontal Lipschitz bound passes to $J$ away
from zero.

On $h\leqslant s'\leqslant s-h$ put $\tau=s-s'$. Extend $J^{(i)}$
periodically in $Y$ and oddly across the two walls in $Z$. For bounded
$\xi'$ and large $N$, \eqref{point} gives
\[
 |J^{(i)}(s',Y,\zeta-\xi'/N)-J(s',Y,\zeta)|
 \leqslant C_{H,h}|\xi'|/N+|J^{(i)}(s',Y,\zeta)-J(s',Y,\zeta)|,
\]
since $\partial_\zeta J^{(i)}$ is bounded also on
$1/4\leqslant\zeta\leqslant5$. Both walls recede to infinity in the
variable $\xi'$. The vertical Gaussian has integral one, and
$\tau\geqslant h$ allows both horizontal derivatives to fall on
the planar Gaussian. Thus
\begin{align*}
 &-\int_h^{s-h}\operatorname{div}_Y\operatorname{div}_Y e^{\tau\Delta_Y}
 \left[\int_{\mathbb R}\frac{5e^{-25(\xi-\xi')^2/\tau}}{\sqrt{\pi\tau}}
 J^{(i)}(s',\cdot,\zeta-\xi'/N)\,d\xi'\right](Y)\,ds'\\
 &\qquad\longrightarrow
 -\int_h^{s-h}\operatorname{div}_Y\operatorname{div}_Y e^{\tau\Delta_Y}
 J(s',\cdot,\zeta)(Y)\,ds'.
\end{align*}
The convergence on bounded sets of integration is uniform, and
\eqref{stress} bounds the Gaussian tails uniformly. To identify the
limit with $\mathcal P J(\zeta)$ in $L^2$, observe that
\[
 \|\mathcal P(\mathbf1_{(0,h)}J(\zeta))\|
 \leqslant\|\mathbf1_{(0,h)}J(\zeta)\|\longrightarrow0 .
\]
For $0<s-s'<h$ the time kernel at frequency $k$ has integral
$\int_0^h |k|^2e^{-\tau|k|^2}\,d\tau=1-e^{-h|k|^2}$.
Young's inequality in time and Plancherel's identity yield
\begin{align*}
 &\left\|\int_{\max(0,s-h)}^s e^{(s-s')\Delta_Y}
  \operatorname{div}_Y\operatorname{div}_Y J(s',\cdot,\zeta)\,ds'\right\|\\
 &\qquad\leqslant\|J(\zeta)-e^{h\Delta_Y}J(\zeta)\|
 \longrightarrow0\qquad(h\downarrow0).
\end{align*}
This identifies the limit for each $\zeta$. Combining the two end
estimates with the convergence on the middle interval gives, for fixed $K$,
\[
 \limsup_{N\to\infty}
 \sup_{\substack{\delta\leqslant s\leqslant T^2,\ |Y|,|\xi|\leqslant K\\
                  1/2\leqslant\zeta\leqslant4}}
 \left|W^{(i)}(s,Y,\zeta-\xi/N)-(\mathcal P J(\zeta))(s,Y)\right|
 \leqslant C_{H,T,\delta}\sqrt h .
\]
Letting $h\downarrow0$ proves the claim and gives the continuous
representative of $\mathcal P J$ for $0<s\leqslant T^2$.

At depth $1/2$, by \eqref{strong},
\[
 \|F_i-\mathcal P(c_T J(1/2))\|
 \leqslant\|c_T(J^{(i)}(1/2)-J(1/2))\|\longrightarrow0.
\]
Since $\mathcal P(c_T J(1/2))=W(1/2)$ up to $T$, for every fixed
$\psi\in C_c^\infty((0,T)\times\mathbb R^2)$,
\begin{align*}
 \left|\int\psi\big(W^{(i)}(1/2)-F_i\big)\right|
 &\leqslant\|\psi\|_1\sup_{\operatorname{supp}\psi}|W^{(i)}(1/2)-W(1/2)|\\
 &\quad+\|\psi\|_2\|F_i-\mathcal P(c_T J(1/2))\|\longrightarrow0 .
\end{align*}
It follows that
\begin{equation}\label{obs}
 \int\psi\big(W^{(i)}(1/2)-F_i\big)\longrightarrow0
\end{equation}
uniformly in the wall, the indices and both parameters. A sequence
on which the absolute value stayed bounded below by a positive number
would admit the preceding subsequence, on which it tends to zero.

\medskip\noindent\textbf{The horizontal velocity in the fast variable.}
Write $A=(A_k)_k$, $|A|^2=\sum_k|A_k|^2$, and take $A(0,Y,\zeta)$
to be $\chi(\zeta)$ times the limiting list of amplitudes of the
chosen layer. At a fixed depth $\zeta$, the integral equation for
$(\partial_s-\Delta_Y+1/100)A=-\mathrm iW(\zeta)A$ reads
\[
 A(s,\zeta)=e^{-s/100}e^{s\Delta_Y}A(0,\zeta)
 -\mathrm i\int_0^s e^{-(s-s')/100}e^{(s-s')\Delta_Y}
                 \big(W(s',\zeta)A(s',\zeta)\big)\,ds'.
\]
In $L^2_Y$ and $L^\infty_Y$ the term with $j$ factors of $W$ is
bounded by the initial norm times
\[
 \frac1{j!}\left(\int_0^s\|W(s',\zeta)\|_\infty\,ds'\right)^j
 \leqslant\frac{(C_H\sqrt s)^j}{j!}.
\]
Summing over $j\geqslant1$ gives
\[
 \|A(s,\zeta)-e^{-s/100}e^{s\Delta_Y}A(0,\zeta)\|_{2,Y}
 \leqslant(e^{C_H\sqrt s}-1)\|A(0,\zeta)\|_{2,Y}\longrightarrow0
 \qquad(s\downarrow0).
\]
Thus $A$ has a strong $L^2_Y$ trace. Dominated convergence in
each iterate and uniform convergence of the series give joint
continuity.

Let $p_0$ be the velocity contribution estimated in \eqref{press},
at scale $r_i$. For $1/2\leqslant\zeta\leqslant4$ and $Z=N(M-\zeta)+\xi$,
compare $U^{(i)}-p_0$ with the wave
\[
 e_1\operatorname{Re}\left(e^{\mathrm i\xi}
              \sum_k e^{-\mathrm i n_k\zeta} A_k(s,Y,\zeta)\right).
\]
On $|Y|,|\xi|\leqslant K$ only the chosen layer contributes initially
for large $N$. Indeed the finer bands end at depth at most
$\sup\operatorname{supp}\chi/8<1/2$, and the coarser bands start beyond
depth $8$. The initial error tends uniformly to zero by convergence
of the parameters and the bounds
\begin{align*}
 \left|\chi(\zeta-\xi/N)-\chi(\zeta)\right|
 +\frac{|\chi'(\zeta-\xi/N)|}{n_k}
 &\leqslant\frac{K+1}{N}\|\chi'\|_\infty,\\
 \left|e^{-\mathrm i n_k(\zeta-\xi/N)}
        -e^{-\mathrm i n_k\zeta}e^{\mathrm i\xi}\right|
 &\leqslant K|n_k/N-1|\leqslant C_HK/\sqrt N .
\end{align*}
In this box evaluate $U^{(i)},W^{(i)}$ at depth $\zeta-\xi/N$,
keeping $\zeta$ fixed. Since $\partial_Z p_0=0$, \eqref{eqs} and
the equation for $A$ give
\begin{align*}
 &\left(\partial_s-\Delta_Y-\tfrac1{100}\partial_\xi^2+
                W^{(i)}\partial_\xi\right)(U^{(i)}-p_0)
   =-N^{-1/2}U^{(i)}\cdot\nabla_Y U^{(i)},\\
 &\left(\partial_s-\Delta_Y-\tfrac1{100}\partial_\xi^2+
                W^{(i)}\partial_\xi\right)(e^{\mathrm i\xi}A_k)
   =\mathrm i e^{\mathrm i\xi}(W^{(i)}-W(\zeta))A_k .
\end{align*}
For $N>4K$ the depth is at least $1/4$. By \eqref{point} the absolute
value of the source for the difference is bounded by
\[
 N^{-1/2}|U^{(i)}||\nabla_Y U^{(i)}|
 +C_{H,T}|W^{(i)}-W(\zeta)|
 \leqslant C_{H,T}\big((Ns)^{-1/2}+|W^{(i)}-W(\zeta)|\big).
\]
For fixed $K$, the bound $|W^{(i)}|+|W(\zeta)|\leqslant C_H/\sqrt s$
and the local uniform convergence give
\begin{align*}
 &\int_0^{T^2}\sup_{|Y|,|\xi|\leqslant K}
 \big((Ns)^{-1/2}+|W^{(i)}-W(\zeta)|\big)\,ds\\
 &\quad\leqslant\frac{2T}{\sqrt N}+C_H\sqrt\delta
 +T^2\sup_{\substack{\delta\leqslant s\leqslant T^2\\ |Y|,|\xi|\leqslant K}}
       |W^{(i)}-W(\zeta)| .
\end{align*}
The right hand side tends to zero as $N\to\infty$ and then
$\delta\downarrow0$, uniformly in $\zeta$.
On the lateral boundary the difference is bounded by $C_{H,T}$
independently of $K$ by \eqref{point} and \eqref{press}. Moreover,
\begin{align*}
 &\left(\partial_s-\Delta_Y-\tfrac1{100}\partial_\xi^2+
      W^{(i)}\partial_\xi\right)\big(|Y|^2+\xi^2+C_H(s+K\sqrt s)\big)\\
 &\qquad=-4-\tfrac1{50}+2\xi W^{(i)}
          +C_H(1+K/(2\sqrt s))\geqslant0
\end{align*}
for large $C_H$, since $|W^{(i)}|\leqslant C/\sqrt s$ with $C$
depending on the fixed profiles. Multiply this barrier by $C_{H,T}/K^2$
and add the initial error and the time integral of the supremum of
the source. The resulting function bounds both signs of each component
of the difference. To justify comparison, first smooth $A$ locally
in $s,Y$ away from zero. Continuity of $W$ makes the commutator tend
uniformly to zero on compact sets. Continuity at zero then allows
the initial time to decrease to zero. At $\xi=0$, \eqref{press} gives
\begin{align*}
 &\left|U^{(i)}(s,Y,\zeta)
    -e_1\operatorname{Re}\sum_k e^{-\mathrm i n_k\zeta}A_k(s,Y,\zeta)\right|\\
 &\qquad\leqslant \frac{C_H}{M\sqrt N}
       +\frac{C_{H,T}}{K^2}\big(|Y|^2+C_H(s+K\sqrt s)\big)+o(1)
       \qquad(N\to\infty).
\end{align*}
Letting first $N\to\infty$ and then $K\to\infty$ gives convergence
to zero uniformly for bounded $Y$, $1/2\leqslant\zeta\leqslant4$ and
$0<s\leqslant T^2$.

\medskip\noindent\textbf{Integration across the layer.}
For fixed $s>0,Y$, it follows from \eqref{stress} that
\[
 \sup_{1/2\leqslant\zeta\leqslant4}
 \left|(\zeta-1/2)\overline{(U^{(i)})^{\otimes2}}\right|
 \leqslant\frac{C_H}{M\sqrt s}\longrightarrow0 .
\]
The preceding comparison and the averaging identity in the proof of
\eqref{square}, applied to the continuous functions $A_k(s,Y,\cdot)$, give
\begin{align*}
 J^{(i)}(\zeta)-J^{(i)}(1/2)
 &=\int_{1/2}^\zeta (U^{(i)})^{\otimes2}(s,Y,y)\,dy+o(1)\\
 &=e_1\otimes e_1\int_{1/2}^\zeta
   \left|\operatorname{Re}\sum_k e^{-\mathrm i n_ky}A_k(s,Y,y)\right|^2dy+o(1)\\
 &=\tfrac12 e_1\otimes e_1\int_{1/2}^\zeta\sum_k|A_k(s,Y,y)|^2\,dy+o(1).
\end{align*}
Thus on $1/2\leqslant\zeta\leqslant4$ the limiting equations are
\begin{equation}\label{phase}
 J(\zeta)=J(1/2)+\tfrac12 e_1\otimes e_1\int_{1/2}^\zeta |A(s,Y,y)|^2dy,\qquad
 W(\zeta)=\mathcal P J(\zeta).
\end{equation}
It remains to determine $J(1/2)$ for the finest layer. Fix
$0<\zeta<1/2$. For fixed $K$ and sufficiently large $N$, the box
$|Y|,|\xi|\leqslant K$ lies between the wall and the support of the
initial velocity. Here $r(0)=1$. Hence, by \eqref{point},
\[
 |U^{(i)}|+|\nabla_Y U^{(i)}|+|W^{(i)}|\leqslant C_H,\qquad
 N^{-1/2}|U^{(i)}\cdot\nabla_Y U^{(i)}|\leqslant C_H/\sqrt N .
\]
Comparison of $U^{(i)}-p_0$ with zero using the same barrier and
\eqref{press} gives at $\xi=0$
\[
 |U^{(i)}(s,Y,\zeta)|\leqslant
 \frac{C_H}{M\sqrt N}+\frac{C_Hs}{\sqrt N}
 +\frac{C_{H,T}}{K^2}\big(|Y|^2+C_H(s+K\sqrt s)\big).
\]
Letting $N\to\infty$ and then $K\to\infty$ gives convergence to
zero for each such $\zeta$. The bound on $U^{(i)}$ holds uniformly
down to the wall. Thus, by dominated convergence and \eqref{stress},
\[
 |J^{(i)}(1/2)|\leqslant
 \int_0^{1/2}|U^{(i)}(s,Y,y)|^2\,dy+\frac{C_H}{M\sqrt s}
 \longrightarrow0,\qquad J(1/2)=0 .
\]

\section{Amplification between layers}\label{amplification}

\subsection{An expanding subspace}\label{spectral}

Throughout this section $\partial_1=\partial_{Y_1}$. To compute
the change of stress due to a small vertical velocity in a layer
with the profiles of \S\ref{intro:wall-data}, put
\[
 (f\wedge g)(Y,Y')=f(Y)g(Y')-g(Y)f(Y'),\qquad
 S=\gamma f_\phi\wedge g_\phi .
\]
Here $\rho_H S\rho_H$ stands for the kernel
$\rho_H(Y)S(Y,Y')\rho_H(Y')$. Applying the heat semigroup in
both variables to the imaginary part calculated in
Subsection~\ref{wall:idea} yields
\[
 \operatorname{Im}\sum_k
 (e^{s'\Delta_Y}a_{H,k})(Y')\,(e^{s\Delta_Y}a_{H,k})(Y)^*
 =\big(e^{s\Delta_Y+s'\Delta_{Y'}}(\rho_H S\rho_H)\big)(Y,Y').
\]
For a prescribed real vertical velocity $f$ at depth $\zeta$,
substitution of
\[
 W=f,\qquad A(s',\zeta)=\chi(\zeta)e^{-s'/100}e^{s'\Delta_Y}a_H
\]
in the integral term of the heat formula in Subsection~\ref{limit}
gives the term linear in $f$. Pairing it with the free amplitude at
time $s$ and taking the real part after multiplication by $-\mathrm i$
gives the preceding imaginary part with the factor
\[
 \chi(\zeta)^2 e^{-(s-s')/100}e^{-s'/100}e^{-s/100}
 =\chi(\zeta)^2 e^{-s/50}.
\]
For a bounded antisymmetric kernel $S$, define $K_S$ and $L_S$ on
$L^2((0,\infty)\times\mathbb R^2)$ by
\begin{equation}\label{linear}
 \begin{aligned}
 K_S f&=\mathcal P\Big[e^{-s/50}\int_0^s\!\!\int
       \frac{e^{-|Y-Y'|^2/(4(s-s'))}}{4\pi(s-s')}\\
      &\qquad\qquad{}\times(e^{s\Delta_Y+s'\Delta_{Y'}}S)(Y,Y')f(s',Y')\,dY'\,ds'\Big],\\
 L_S&=\mathcal D\exp K_S .
 \end{aligned}
\end{equation}
Thus the first variation of $|A|^2/2$ in the direction
$f$, followed by $\mathcal P$, is $\chi(\zeta)^2K_{\rho_H S\rho_H}f$.
Keeping this term in \eqref{phase} and omitting the cutoffs in
the kernel gives
\begin{align*}
 f(\zeta)&=f(1/2)+\int_{1/2}^{\zeta}\chi(y)^2 K_S f(y)\,dy,\\
 f(\zeta)&=\exp\left(K_S\int_{1/2}^{\zeta}\chi(y)^2\,dy\right)f(1/2).
\end{align*}
Indeed, differentiation of the exponential series gives
$\partial_\zeta f=\chi(\zeta)^2 K_S f$. Thus
\[
 \int_{1/2}^4\chi(y)^2\,dy=1,\qquad
 \mathcal D f(4)=\mathcal D\exp(K_S)f(1/2)=L_S f(1/2).
\]
Subsection~\ref{expansion} estimates the error in this approximation.

\medskip\noindent\textbf{Compactness.}
Work first on the complexification. For bounded
$S\in L^2(\mathbb R^2\times\mathbb R^2)$, the part of the integral
inside $\mathcal P$ in \eqref{linear} with $0<s-s'<d$ has norm
at most $d\|S\|_\infty$. Indeed, heat contraction in both variables
and Young's inequality give
\[
 \int_0^\infty\!\left(\int_{\max(0,s-d)}^s
       \|S\|_\infty\|f(s')\|_2\,ds'\right)^2ds
 \leqslant d^2\|S\|_\infty^2\|f\|^2 .
\]
For $s-s'\geqslant d$, heat contraction in $L^2$ bounds the squared
Hilbert--Schmidt norm by
\[
 C\|S\|_2^2\int_0^\infty e^{-s/25}
          \int_{0<s'<s-d}(s-s')^{-2}\,ds'\,ds\leqslant C d^{-1}\|S\|_2^2 .
\]
Since $\|\mathcal P\|\leqslant1$, letting $d\downarrow0$ gives
compactness. The same splitting gives
\[
 \|K_S\|\leqslant d\|S\|_\infty+C d^{-1/2}\|S\|_2 .
\]
For two kernels the same bound applies to their difference. First
choosing $d$ small and then taking the $L^2$ limit gives operator
norm convergence under a uniform $L^\infty$ bound.

\medskip\noindent\textbf{Dependence on the kernel.}
For smooth antisymmetric $S$, with $\nabla S$ taken in $(Y,Y')$,
\[
 (e^{s'(\Delta_Y+\Delta_{Y'})}S)(Y',Y')=0,\qquad
 \|\nabla_Y e^{s'(\Delta_Y+\Delta_{Y'})}S\|_\infty
 \leqslant\|\nabla S\|_\infty .
\]
Applying the heat kernel in the first variable for time $s-s'$ gives
\begin{align*}
 |(e^{s\Delta_Y+s'\Delta_{Y'}}S)(Y,Y')|
 &\leqslant\|\nabla S\|_\infty
 \int \frac{e^{-|Y-Y''|^2/(4(s-s'))}}{4\pi(s-s')}|Y''-Y'|\,dY''\\
 &\leqslant C\|\nabla S\|_\infty(|Y-Y'|+\sqrt{s-s'}).
\end{align*}
Using the first moment of the Gaussian once more bounds the $L^2_Y$ norm
of the input to $\mathcal P$ in \eqref{linear} at time $s$ by
\[
 C\|\nabla S\|_\infty e^{-s/50}
          \int_0^s\sqrt{s-s'}\,\|f(s')\|_2\,ds' .
\]
For $\sigma(s)=100(1-e^{-s/100})$, $0\leqslant s'\leqslant s$ and
$b\geqslant1$,
\begin{align*}
 \sigma(s)-\sigma(s')&=\int_{s'}^s e^{-y/100}\,dy
 \geqslant e^{-s/100}(s-s'),\\
 (1+b(s-s'))^2e^{-s/50-b(\sigma(s)-\sigma(s'))}
 &\leqslant(1+b(\sigma(s)-\sigma(s')))^2e^{-b(\sigma(s)-\sigma(s'))}
 \leqslant C .
\end{align*}
As $e^{-b\sigma}$ decreases, the frequency estimate in
Subsection~\ref{adjacent:stress} gives
$\|e^{-b\sigma}\mathcal P f\|\leqslant\|e^{-b\sigma}f\|$.
Young's inequality therefore yields
\[
 \|e^{-b\sigma}K_S f\|\leqslant
 C\|\nabla S\|_\infty\|e^{-b\sigma}f\|
 \int_0^\infty\frac{\sqrt{s'}}{(1+b s')^2}\,ds'
 \leqslant Cb^{-3/2}\|\nabla S\|_\infty\|e^{-b\sigma}f\|.
\]
Iteration and $0\leqslant\sigma\leqslant100$ give
\begin{align*}
 \|e^{-b\sigma}K_S^j f\|
 &\leqslant (Cb^{-3/2}\|\nabla S\|_\infty)^j\|e^{-b\sigma}f\|,\\
 \|L_S f\|
 &\leqslant \tfrac18 e^{100b}
 \sum_{j\geqslant0}\frac{\|e^{-b\sigma}K_S^j f\|}{j!}
 \leqslant\tfrac18 e^{100b+Cb^{-3/2}\|\nabla S\|_\infty}\|f\|.
\end{align*}
Taking $b=(1+\|\nabla S\|_\infty)^{2/5}$ yields
$\|L_S\|\leqslant \exp(C(1+\|\nabla S\|_\infty)^{2/5})$.

Take $S=\gamma f_\phi\wedge g_\phi$ as above.
\begin{lemma}\label{split}
One can choose $\gamma>0$, $|\phi|<\pi/2$ so that there are complementary
real projections $P,Q$ which commute with $L_S$ and satisfy $0<\dim QL^2<\infty$ and
\begin{equation}\label{powers}
 \sum_{j\geqslant0}(\|L_S^jP\|+\|L_S^{-j}Q\|)<\infty ,
\end{equation}
where the inverse acts on $QL^2$.
\end{lemma}

\begin{proof}
\noindent\textbf{An expanding direction.}
Take the complex kernel with Fourier transform
\[
 \widehat S_+(\xi,\xi')=
 \psi_0(\xi-e_1/8)\psi_0(\xi'+e_1)-
 \psi_0(\xi+e_1)\psi_0(\xi'-e_1/8).
\]
Let $q\in\mathbb R^2$ be the output frequency. For $n,l$ in the
supports of $\psi_0(n-e_1/8)$ and $\psi_0(l-e_1)$, respectively,
the two frequency pairs are $(n,-l)$ and $(-l,n)$. The input frequency
is $p=q+l-n$, and the intermediate frequencies are $p-l$ and $p+n$.
At times $0<s''<s'$ the corresponding exponents are
\begin{align*}
 -s'|n|^2-s''|l|^2-(s'-s'')|p-l|^2
 &=-s'(|n|^2+|l|^2)-(s'-s'')|p|^2+2(s'-s'')p\cdot l,\\
 -s'|l|^2-s''|n|^2-(s'-s'')|p+n|^2
 &=-s'(|n|^2+|l|^2)-(s'-s'')|p|^2-2(s'-s'')p\cdot n .
\end{align*}
Thus Fourier transformation of \eqref{linear} gives
\begin{align*}
 \widehat{K_{S_+} f}(s,q)
 &=\int_{0<s''<s'<s}\iint q_1^2 e^{-(s-s')|q|^2-s'/50}
   \psi_0(n-e_1/8)\psi_0(l-e_1)\\
 &\quad{}\times e^{-s'(|n|^2+|l|^2)-(s'-s'')|p|^2}
 (e^{2(s'-s'')p\cdot l}-e^{-2(s'-s'')p\cdot n})\widehat f(s'',p)\,dn\,dl\,ds''\,ds' .
\end{align*}
Each heat product before factoring is at most one. Before the time
convolution with $q_1^2 e^{-(s-s')|q|^2}$, Minkowski's inequality
in $n,l,s''$ bounds the $L^2_q$ norm at $s'$ by
\[
 2e^{-s'/50}\int_0^{s'}\|\widehat f(s'')\|_2\,ds''
 \leqslant 2\sqrt{s'}\,e^{-s'/50}\|\widehat f\|_{L^2_{s'',q}} .
\]
This and the bound for $\mathcal P$ justify the formula by density.

For $q_1>0$ and $|q_2|\leqslant q_1$,
\begin{align*}
 p_1&\geqslant q_1+7/8-2/128,\qquad |p_2|\leqslant q_1+2/128<p_1,\\
 p\cdot(n+l)&\geqslant p_1(9/8-2/128)-|p_2|\,2/128>0 .
\end{align*}
The difference of the exponentials is positive and the value on
the cone depends only on values in the same cone.
For $\gamma_+>0$, take $\widehat f$ to be the indicator of
$[1/2,1]\times B(e_1,1/16)$. For $(s,\xi)$ in this set, restrict
the integral defining $\widehat{K_{S_+}f}(64s,\xi/8)$ to
$1/2\leqslant s''\leqslant1$ and $2\leqslant s'\leqslant3$.
Then $q=\xi/8$ and
\[
 |p-e_1|\leqslant\tfrac18|\xi-e_1|+|l-e_1|+|n-e_1/8|
 \leqslant 3/128<1/16 .
\]
On this set $q_1\geqslant15/128$ and the heat factors have a
positive lower bound. Moreover,
\[
 e^{2(s'-s'')p\cdot l}-e^{-2(s'-s'')p\cdot n}
 =e^{-2(s'-s'')p\cdot n}
   \big(e^{2(s'-s'')p\cdot(n+l)}-1\big)\geqslant c>0 .
\]
Since $\widehat{\mathcal D f}(s,\xi)=\widehat f(64s,\xi/8)/8$,
\[
 \widehat{L_{\gamma_+ S_+} f}\geqslant \gamma_+\,\widehat{\mathcal D K_{S_+}f}
 \geqslant c\gamma_+\,\widehat f\quad\text{on the cone} .
\]
Indeed each power of $K_{S_+}$ preserves nonnegativity of the Fourier
transform on the cone, regardless of its values outside. This property
passes to the exponential by $L^2$ convergence of the partial sums and
is preserved by the dilation. With $r$ denoting the spectral radius,
iteration gives
\[
 \widehat{L_{\gamma_+ S_+}^{\,m} f}\geqslant(c\gamma_+)^m\widehat f
 \quad\text{on the cone},\qquad
 \|L_{\gamma_+ S_+}^{\,m} f\|\geqslant(c\gamma_+)^m\|f\|,\qquad
 r(L_{\gamma_+ S_+})\geqslant c\gamma_+.
\]

\medskip\noindent\textbf{Real parameters.}
The subscripts on $f_\phi,g_\phi$ now specify the phase in
\S\ref{intro:wall-data}. Choose $\gamma_+>0$ with $c\gamma_+>2$ and put
\[
 S(\tau)=\tfrac12 \gamma_+\|\psi_0\|_2^2
 (f_0+\tau f_{\pi/2})\wedge(g_0+\tau g_{\pi/2}).
\]
In $f_0+\mathrm i f_{\pi/2}$ the trigonometric factor is
$e^{\mathrm iY_1/8}$, and in $g_0+\mathrm i g_{\pi/2}$ it is
$e^{-\mathrm iY_1}$. Thus $S(\mathrm i)=\gamma_+ S_+$. For real $\tau$,
\[
 f_0+\tau f_{\pi/2}=\sqrt{1+\tau^2}\, f_{\arctan\tau},
 \qquad g_0+\tau g_{\pi/2}=\sqrt{1+\tau^2}\,g_{\arctan\tau}.
\]
Hence $\phi=\arctan\tau$ and $\gamma=\gamma_+\|\psi_0\|_2^2(1+\tau^2)/2$.
For complex $\tau$ the powers $L_{S(\tau)}^m$ are entire in operator norm and
\[
 \|L_{S(\tau)}^m\|^{1/m}
 \leqslant\exp\big(C(1+\|\nabla S(\tau)\|_\infty)^{2/5}\big)
 \leqslant\exp\big(C_{\gamma_+}(1+|\tau|)^{4/5}\big).
\]
By submultiplicativity and the spectral radius formula,
\[
 2^{-m}\log\|L_{S(\tau)}^{2^m}\|\ \downarrow\ \log r(L_{S(\tau)}).
\]
Each term is subharmonic by the scalar submean inequality applied
to a norming functional at the center of the disk. The limit is
subharmonic since $L_{S(\tau)}$ is invertible and
\[
 -\log\|L_{S(\tau)}^{-1}\|
 \leqslant 2^{-m}\log\|L_{S(\tau)}^{2^m}\|
 \leqslant C_{\gamma_+}(1+|\tau|)^{4/5}
\]
with both bounds locally uniform in $\tau$ and independent of $m$. Suppose $r(L_{S(\tau)})\leqslant2$ for
real $\tau$. On the upper semicircle $|\tau|=R$, the principal
power satisfies, for each fixed $\varepsilon>0$ and all large $R$,
\begin{align*}
 \log\big(r(L_{S(\tau)})/2\big)
 -\varepsilon\operatorname{Re}\big((-\mathrm i\tau)^{9/10}\big)
 &\leqslant C_{\gamma_+}(1+R)^{4/5}
 -\varepsilon R^{9/10}\cos(9\pi/20)<0 .
\end{align*}
The left hand side is nonpositive on the diameter. The maximum
principle on the half-disk at $\tau=\mathrm i$ gives
\[
 0<\log\big(r(L_{\gamma_+ S_+})/2\big)\leqslant\varepsilon .
\]
Letting $\varepsilon\downarrow0$ gives a contradiction. Thus
$r(L_S)>2$ for some $|\phi|<\pi/2$ and $\gamma>0$.

\medskip\noindent\textbf{Separation from the unit circle.}
Fix this phase and let $\gamma$ vary from zero to the value just
obtained. Since $K_S$ is compact, so is
$L_S-\mathcal D=\mathcal D(\exp K_S-\mathrm{Id})$. For $|\lambda|>1/8$,
\[
 \lambda-L_S=\big[\mathrm{Id}-(L_S-\mathcal D)(\lambda-\mathcal D)^{-1}\big]
                   (\lambda-\mathcal D).
\]
The bracket is invertible for large $|\lambda|$. By the analytic
Fredholm theorem \cite[Theorem~VI.14]{RS} the singular points are
isolated, hence finite outside each circle of radius greater than $1/8$.
The corresponding Riesz projections \cite[Chap.~III]{Kpert} have
finite rank. Indeed,
\[
 (\lambda-L_S)^{-1}-(\lambda-\mathcal D)^{-1}
 =(\lambda-L_S)^{-1}(L_S-\mathcal D)(\lambda-\mathcal D)^{-1}
\]
is compact, and $(\lambda-\mathcal D)^{-1}$ has zero integral
around each such point. Thus each projection is compact.
Consequently $\max(1/4,r(L_S))$ is continuous, by upper semicontinuity
and persistence of an isolated outermost eigenvalue under a small
perturbation of its Riesz projection. Consider the interval from zero
to the first value at which $r(L_S)=2$.
There exists an integer $m\geqslant1$ such that $\|L_S^m\|\leqslant3^m$
throughout this interval.
Indeed, the spectral radius formula gives such a power locally
with strict inequality. A common multiple for a finite cover works
on the whole interval. On the Hilbert tensor product,
\begin{align*}
 &\|L_S^m\otimes L_S^m-
  (L_S^m-\mathcal D^m)\otimes(L_S^m-\mathcal D^m)\|\\
 &=\|L_S^m\otimes\mathcal D^m+\mathcal D^m\otimes L_S^m
                              -\mathcal D^m\otimes\mathcal D^m\|\\
 &\leqslant 2\|L_S^m\|\|\mathcal D^m\|+\|\mathcal D^m\|^2
 \leqslant2(3/8)^m+64^{-m}<1.
\end{align*}
The norm remains below one in a connected complex neighborhood
of the segment. The subtracted tensor is compact and analytic in
$\gamma$. Factoring out the invertible identity minus the difference
above, the analytic Fredholm theorem shows that
$\mathrm{Id}-L_S^m\otimes L_S^m$ fails to be invertible at only finitely many
points of the segment, since it is invertible at zero. For real
$\gamma$ the operator $L_S$ is real. Hence $L_S f=\lambda f$,
$f\ne0$, $|\lambda|=1$ would imply
\[
 (L_S^m\otimes L_S^m)(f\otimes f^*)
 =|\lambda|^{2m} f\otimes f^*
 =f\otimes f^* .
\]
The open set of parameters with $1<r(L_S)<2$ is nonempty.
Outside the finitely many exceptional points the unit circle
therefore lies in the resolvent set.

The inner and outer spectral projections $P,Q$ for the unit circle
are real, $Q$ has positive finite rank, and
\[
 r(L_S|_{PL^2})<1,\qquad r((L_S|_{QL^2})^{-1})<1 .
\]
The spectral radius formula gives \eqref{powers}. The separation
persists under small perturbations, so $\gamma$ and $\phi/\pi$
can both be chosen rational.
\end{proof}

\subsection{The unperturbed stress}
Fix the parameters of Lemma~\ref{split}. The real amplitudes make
the vertical velocity due to the free evolution small without changing
the first variation of the stress with respect to the relative phase.
Fill the central hole of $\rho_H$ by setting $\varphi_H=1$ on $|Y|\leqslant 2/H$
and $\varphi_H=\rho_H$ elsewhere. On $H<|Y|<H^2$ the chain rule gives
$|\nabla_Y\varphi_H|\leqslant C/(|Y|\log H)$, whence
\[
 \|\nabla_Y\varphi_H\|_2^2
 \leqslant\frac{2\pi C^2}{(\log H)^2}\int_H^{H^2}\frac{dr}r
 =\frac{2\pi C^2}{\log H}.
\]

Extend the finite list $y_k$ of \S\ref{intro:wall-data} to an
enumeration of $(\pi/2)\mathbb Z^2$ by adjoining the remaining
points in any order. In this subsection let $a$ denote the list
obtained by using the full lattice and omitting $\rho_H$.
Extend $a_H$ by zero at the added points.
In $L^2([-2,2]^2)$ the functions
$\widehat f_\phi^*,\widehat g_\phi^*$ are orthonormal, since the four
translates of $\psi_0$ have disjoint supports and coefficients of
modulus $1/(\sqrt2\|\psi_0\|_2)$. Since $\widehat B=1$ on these supports,
\[
 \int \widehat B(\xi)e^{\mathrm i Y\cdot\xi}
       \binom{\widehat f_\phi(\xi)}{\widehat g_\phi(\xi)}\,d\xi
 =\binom{f_\phi(Y)}{g_\phi(Y)} .
\]
The coefficient of the orthogonal remainder along
$e^{\mathrm i y_k\cdot\xi}/4$ is therefore
\begin{align*}
 &\tfrac14\int_{[-2,2]^2}
 \big(\widehat B(\xi)e^{\mathrm iY\cdot\xi}
      -f_\phi(Y)\widehat f_\phi(\xi)^*-g_\phi(Y)\widehat g_\phi(\xi)^*\big)
                   e^{-\mathrm i y_k\cdot\xi}\,d\xi\\
 &\quad=\tfrac14\big(B(Y-y_k)-f_\phi(Y)f_\phi(y_k)-g_\phi(Y)g_\phi(y_k)\big)
 =\frac{a_k(Y)}{\sqrt\gamma}\qquad(k\geqslant1),
\end{align*}
since $f_\phi,g_\phi$ are real. Parseval's identity in this basis gives
\begin{align*}
 \gamma^{-1}\sum_{k\geqslant1}a_k(Y')a_k(Y)
 &=\int|\widehat B(\xi)|^2e^{\mathrm i(Y'-Y)\cdot\xi}\,d\xi
   -f_\phi(Y')f_\phi(Y)-g_\phi(Y')g_\phi(Y),\\
 \gamma^{-1}a_0(Y')a_0(Y)^*
 &=f_\phi(Y')f_\phi(Y)+g_\phi(Y')g_\phi(Y)+\mathrm i\gamma^{-1}S(Y,Y').
\end{align*}
Adding these identities yields
\begin{equation}\label{cov}
 \sum_k a_k(Y')a_k(Y)^*
 =\gamma\int|\widehat B(\xi)|^2e^{\mathrm i(Y'-Y)\cdot\xi}\,d\xi
    +\mathrm i S(Y,Y').
\end{equation}
At $Y'=Y$ this gives $|a_H(Y)|^2\leqslant|a(Y)|^2=\gamma\|\widehat B\|_2^2$
in the Euclidean norm of the list. For $|Y|\leqslant H^2$ and
$|j|_\infty>H^2$,
\[
 |Y-\pi j/2|\geqslant \tfrac\pi2|j|_\infty-H^2
 \geqslant(\tfrac\pi2-1)|j|_\infty .
\]
Rapid decay bounds each omitted component by $C|j|_\infty^{-3}$. Hence
\[
 \|a_H-\varphi_H a\|_2
 \leqslant C|\{|Y|<2/H\}|^{1/2}
   +CH^2\Big(\sum_{l>H^2} l\cdot l^{-6}\Big)^{1/2}\leqslant C/H .
\]

\medskip\noindent\textbf{The free stress.}
For the unperturbed finest layer take $a$ to consist of finitely
many pairs $(\cos(\xi_j\cdot Y),\sin(\xi_j\cdot Y))$ and put
$a_H=\rho_H a$, padding with zeros. The uncut covariance is
$\sum_j\cos(\xi_j\cdot(Y'-Y))$. Here $|a|^2$ equals the number of pairs, and
$\|a_H-\varphi_H a\|_2\leqslant C/H$ since the difference is supported
on $|Y|<2/H$.
For either list put $A^0(s,\zeta)=\chi(\zeta)e^{-s/100}e^{s\Delta_Y}a_H$.
With $o_H(1)$ denoting a quantity tending to zero as $H\to\infty$,
the desired bound is
\begin{equation}\label{free}
 \sup_\zeta\|\mathcal P(|A^0(\cdot,\zeta)|^2/2)\|=o_H(1).
\end{equation}
First keep only the outer cutoff. In the square of the heat evolution
the two real heat kernels and cutoffs are symmetric in the two integration
variables. The antisymmetric part of \eqref{cov} integrates to zero, giving
\[
 |e^{s\Delta_Y}(\varphi_Ha)(Y)|^2
 =\gamma\int |\widehat B(\xi)|^2
   \left|\int \frac{e^{-|Y'|^2/(4s)}}{4\pi s}e^{-\mathrm i\xi\cdot Y'}
                      \varphi_H(Y-Y')\,dY'\right|^2d\xi .
\]
For the finest layer the right hand side is the sum of the same
squared moduli at $\xi_j$. The inner integral has modulus at most
one. Differentiation in $Y$ acts only on $\varphi_H$, so the gradient has $L^2_Y$ norm at most
\[
 \int\frac{e^{-|Y'|^2/(4s)}}{4\pi s}\,
 \|\nabla_Y\varphi_H(\cdot-Y')\|_2\,dY'
 =\|\nabla_Y\varphi_H\|_2 .
\]
Hence
\[
 \big\|\nabla_Y |e^{s\Delta_Y}(\varphi_Ha)|^2\big\|_2
 \leqslant C\|\nabla_Y\varphi_H\|_2 .
\]
For a scalar input $f$, Minkowski's inequality and Plancherel give
\[
 \|\mathcal P f\|
 \leqslant\int_0^\infty
 \left(\int_0^\infty\|\partial_{11}e^{s\Delta_Y} f(s')\|_2^2\,ds\right)^{1/2}ds'
 \leqslant 2^{-1/2}\int_0^\infty\|\nabla_Y f(s')\|_2\,ds' ,
\]
since $\int_0^\infty k_1^4 e^{-2s|k|^2}ds\leqslant|k|^2/2$.
For the error, heat contraction in $L^\infty$ and $L^2$ gives
\[
 \big\||e^{s\Delta_Y}a_H|^2-|e^{s\Delta_Y}(\varphi_Ha)|^2\big\|_2
 \leqslant C\|a_H-\varphi_H a\|_2\leqslant C/H .
\]
Splitting the free stress accordingly and applying
$\|\mathcal P\|\leqslant1$ to the difference give
\begin{align*}
 \sup_\zeta\|\mathcal P(|A^0(\cdot,\zeta)|^2/2)\|
 &\leqslant C\int_0^\infty e^{-s/50}
          \big\|\nabla_Y |e^{s\Delta_Y}(\varphi_H a)|^2\big\|_2\,ds
          +\frac CH\left(\int_0^\infty e^{-s/25}\,ds\right)^{1/2}\\
 &\leqslant C\|\nabla_Y\varphi_H\|_2+C/H
 \leqslant C(\log H)^{-1/2}+C/H .
\end{align*}
This proves \eqref{free} for both lists.

\subsection{Choice of the finest layer}\label{source}

The real span of the functions
\[
 \mathcal D\mathcal P\left(e^{-s/50}
            (e^{s\Delta_Y}v)(e^{s\Delta_Y}h)\right),\qquad
 v=\cos(\xi\cdot Y)\ \text{or}\ \sin(\xi\cdot Y),
\]
with $\xi\in\mathbb Q^2$ and real $h\in C_c^\infty(\mathbb R^2)$ supported away from zero,
is dense in real $L^2((0,\infty)\times\mathbb R^2)$.
To prove this, first note that the scalar operator $\mathcal P$
has dense range.
Indeed, for every smooth compactly supported test function $\psi$
with support in positive time,
\[
 \mathcal P((\partial_s-\Delta_Y)\psi)=-\partial_{11}\psi .
\]
A function orthogonal to these outputs has zero second derivative in
$Y_1$ in distributions. Its horizontal Fourier transform is supported
on the null set $k_1=0$. Since $\mathcal D$ is invertible,
it suffices to prove density before applying $\mathcal D\mathcal P$.

Let $w$ be orthogonal to all the products before this application.
For complex $h$ and the combination $\cos(\xi\cdot Y)+\mathrm i\sin(\xi\cdot Y)$, Plancherel's
identity gives
\[
 0=\int_{\mathbb R^2}\widehat h(k-\xi)
    \int_0^\infty e^{-s(\tfrac1{50}+|\xi|^2+|k-\xi|^2)}
           \widehat w(s,k)^*\,ds\,dk .
\]
By Cauchy--Schwarz the modulus of the inner integral is at most
\[
 \left(\int_0^\infty e^{-s/25}\,ds\right)^{1/2}
           \|\widehat w(\cdot,k)\|_{L^2_s}
 =5\|\widehat w(\cdot,k)\|_{L^2_s}.
\]
For each fixed $\xi$, the functions $\widehat h(\cdot-\xi)$ are
dense in $L^2_k$ by Plancherel since a point has measure zero. Thus
the inner integral vanishes for almost every $k$. Countability of
$\mathbb Q^2$ permits a single exceptional null set. Fix $k$ outside
this set with $\widehat w(\cdot,k)\in L^2_s$. The exponents
\[
 \tfrac1{50}+|\xi|^2+|k-\xi|^2
 =\tfrac1{50}+|k|^2/2+2|\xi-k/2|^2
\]
are dense in $[\tfrac1{50}+|k|^2/2,\infty)$. The Laplace transform of
$\widehat w(\cdot,k)^*$ is analytic in the right half-plane
and therefore zero there. On the line of real part one this is the
Fourier transform of $e^{-s}\widehat w(s,k)^*$ extended by
zero to negative time. Fourier uniqueness gives $w=0$.

Since $QL^2$ is finite dimensional, the images of the products
under $Q\mathcal D\mathcal P$ span $QL^2$. Choose a real basis
among them and write $\eta\in QL^2$ as
\[
 \eta=\sum_j\eta_j Q\mathcal D\mathcal P
   \left(e^{-s/50}(e^{s\Delta_Y}v_j)(e^{s\Delta_Y}h_j)\right).
\]
For each $j$ take the cosine and sine pair at the frequency of $v_j$.
Replace $v_j$ by $v_j+\eta_jh_j$ before multiplying by $\rho_H$.
The two walls have separate parameters.
Before multiplication by $\chi$, the increment of the list satisfies
\[
 \sum_j|\eta_j|^2\|\rho_H h_j\|_2^2\leqslant C\|\eta\|^2,\qquad
 \Big(\sum_j|\eta_j|^2\|\rho_H h_j\|_\infty^2\Big)^{1/2}
 \leqslant C\|\eta\| .
\]
The constants depend on the fixed basis and functions $h_j$.
All these choices precede $H$, so the pairs fit in the list for large $H$.

Here $\langle\cdot,\cdot\rangle$ denotes the pointwise inner product
of amplitude lists, linear in the first entry. The perturbation
affects only $v_j$ in each pair.
Since $\int\chi^2=1$, the linear change in the integrated free stress is
\begin{align*}
 &\int_{1/2}^4\langle e^{-s/100}e^{s\Delta_Y}(A(0,\zeta)-A^0(0,\zeta)),A^0(s,\zeta)\rangle\,d\zeta\\
 &\qquad=\sum_j\eta_j e^{-s/50}
       \big(e^{s\Delta_Y}(\rho_Hv_j)\big)\big(e^{s\Delta_Y}(\rho_Hh_j)\big).
\end{align*}
For large $H$, $\rho_Hh_j=h_j$ by the choice of support. The first
heat factor is bounded by one and converges pointwise to $e^{s\Delta_Y}v_j$.
Subtracting the formula for $\eta$ yields
\begin{align*}
 &\left\|Q\mathcal D\mathcal P\int_{1/2}^4
 \langle e^{-s/100}e^{s\Delta_Y}(A(0,\zeta)-A^0(0,\zeta)),A^0(s,\zeta)\rangle
 \,d\zeta-\eta\right\|\\
 &\qquad\leqslant C\sum_j|\eta_j|\,
 \left\|e^{-s/50}\big(e^{s\Delta_Y}((\rho_H-1)v_j)\big)
                     (e^{s\Delta_Y}h_j)\right\|=o_H(1).
\end{align*}
Indeed, by heat contraction,
\[
 \int_0^\infty e^{-s/25}\|e^{s\Delta_Y}h_j\|_2^2\,ds
 \leqslant 25\|h_j\|_2^2 .
\]
Dominated convergence applies to each term. The sum is finite and
$\sum_j|\eta_j|\leqslant C\|\eta\|$, so the error is uniform on
the unit ball.

\subsection{The nonlinear estimate}\label{expansion}

Consider a limit from Subsection~\ref{limit} for fixed $H,T$ and parameters
in the closed unit ball. For receivers $A(0,\zeta)=A^0(0,\zeta)$.
For a source with limiting parameter $\eta$, Subsection~\ref{source} gives
\[
 \sup_\zeta\big(\|A(0,\zeta)-A^0(0,\zeta)\|_2+
            \|A(0,\zeta)-A^0(0,\zeta)\|_\infty\big)\leqslant C\|\eta\| .
\]

\medskip\noindent\textbf{The time cutoff.}
Since $W$ is real, the amplitude equation gives
\begin{align*}
 (\partial_s-\Delta_Y+\tfrac1{50})|A|^2
 &=2\operatorname{Re}\langle-\mathrm iWA,A\rangle-2|\nabla_YA|^2\\
 &=-2|\nabla_YA|^2 .
\end{align*}
On $[\delta,T^2]$ the heat formula restarted at $\delta/2$ bounds
$\nabla_Y A$ by the integrability of $(s-s')^{-1/2}$. Thus the identity
holds in distributions by smoothing in $s,Y$. For $0<\delta<s<T^2$,
\begin{align*}
 |A(s,\zeta)|^2
 +2\int_\delta^s e^{-(s-s')/50}e^{(s-s')\Delta_Y}
                |\nabla_Y A(s',\zeta)|^2\,ds'
 &=e^{-(s-\delta)/50}e^{(s-\delta)\Delta_Y}|A(\delta,\zeta)|^2 .
\end{align*}
At each fixed depth, the strong $L^2_Y$ trace gives
\[
 \big\||A(\delta,\zeta)|^2-|A(0,\zeta)|^2\big\|_1
 \leqslant\big(\|A(\delta,\zeta)\|_2+\|A(0,\zeta)\|_2\big)
           \|A(\delta,\zeta)-A(0,\zeta)\|_2
 \longrightarrow0 .
\]
Dropping the nonnegative integral and letting $\delta\downarrow0$ give
\[
 |A(s,\zeta)|^2\leqslant e^{-s/50}e^{s\Delta_Y}|A(0,\zeta)|^2 .
\]
At $Y'=Y$, \eqref{cov} bounds the squared length of the uncut list
by $\gamma\|\widehat B\|_2^2$. Truncation only decreases this length.
For the source the number of pairs is fixed before $H$ is chosen.
Together with the initial perturbation bound this yields
\begin{align*}
 \|A(s,\zeta)\|_\infty+\|A^0(s,\zeta)\|_\infty&\leqslant Ce^{-s/100},\\
 \|A(s,\zeta)\|_2+\|A^0(s,\zeta)\|_2&\leqslant C_H e^{-s/100}.
\end{align*}
The bounds for $A^0$ hold on the whole half-line. Put
\[
 F(\zeta)=\mathcal P(c_TJ(\zeta)),\qquad 1/2\leqslant\zeta\leqslant4 .
\]
Only the input to $\mathcal P$ is cut off. Thus $F=W$ up to $T$ by
causality. For a receiver assume $\|F(1/2)\|\leqslant1$.
For the finest layer $F(1/2)=0$ by Subsection~\ref{limit}.
By \eqref{phase}, with $c_T|A|^2$ extended by zero past $T^2$ in the $(1,1)$ entry,
\begin{align*}
 F(\zeta)-F(1/2)
 &=\tfrac12\mathcal P\int_{1/2}^\zeta c_T|A(\cdot,y)|^2\,dy,\\
 \left\|F(\zeta)-F(1/2)-\tfrac12\mathcal P\int_{1/2}^\zeta
       \mathbf1_{s<T}|A(\cdot,y)|^2\,dy\right\|
 &\leqslant C_H\left(\int_T^{T^2}e^{-s/25}\,ds\right)^{1/2}
 \leqslant C_H e^{-T/50}.
\end{align*}
The same estimate with upper limit $\infty$ bounds the tail of
$|A^0|^2$ on the half-line.

\medskip\noindent\textbf{The quadratic error.}
At fixed depth $\zeta$ write $A(s)$ and $A^0(s)$ for
$A(s,\cdot,\zeta)$ and $A^0(s,\cdot,\zeta)$. Thus $A(0)$ is the
initial amplitude, while $F(1/2)$ denotes the function of $(s,Y)$ at depth $1/2$. The subscripts $4/3,2,4$ on norms
refer to $(0,T)\times\mathbb R^2$, whereas $\|F(\zeta)\|$ is the
$L^2$ norm on $(0,\infty)\times\mathbb R^2$.
The kernel in the heat formula for $A$ is in $L^1\cap L^{4/3}$, since
\[
 \int_0^\infty\int_{\mathbb R^2}
 \left(e^{-s/100}\frac{e^{-|Y|^2/(4s)}}{4\pi s}\right)^{4/3}dY\,ds
 =C\int_0^\infty e^{-s/75}s^{-1/3}\,ds<\infty .
\]
Young's inequality therefore gives
\begin{align*}
 \|A-A^0\|_2+\|A-A^0\|_4
 &\leqslant C\big(\|A(0)-A^0(0)\|_{L^2_Y\cap L^\infty_Y}+\|FA\|_2\big)\\
 &\leqslant C\big(\|A(0)-A^0(0)\|_{L^2_Y\cap L^\infty_Y}+\|F(\zeta)\|\big).
\end{align*}
For the free term, heat contraction gives
\[
 \int_0^T e^{-s/25}\int_{\mathbb R^2}|e^{s\Delta_Y}(A(0)-A^0(0))|^4\,dY\,ds
 \leqslant25\|A(0)-A^0(0)\|_{\infty,Y}^2\|A(0)-A^0(0)\|_{2,Y}^2 .
\]
By the cutoff estimate, \eqref{free} and
$\big||A|^2-|A^0|^2\big|\leqslant C|A-A^0|$,
\begin{align*}
 \|F(\zeta)\|&\leqslant\|F(1/2)\|+o_H(1)+C_H e^{-T/50}
              +C\int_{1/2}^\zeta\|A(\cdot,y)-A^0(\cdot,y)\|_2\,dy\\
 &\leqslant\|F(1/2)\|+o_H(1)+C_H e^{-T/50}
      +C\sup_y\|A(0,y)-A^0(0,y)\|_{L^2_Y\cap L^\infty_Y}
      +C\int_{1/2}^\zeta\|F(y)\|\,dy .
\end{align*}
Gronwall's inequality in depth and the estimate for $A-A^0$ now give
\begin{equation}\label{first}
 \|F(\zeta)\|+\|A-A^0\|_2+\|A-A^0\|_4
 \leqslant o_H(1)+C_H e^{-T/50}+
 \begin{cases}
  C\|F(1/2)\| &\text{for a receiver},\\
  C\|\eta\| &\text{for the finest layer}.
 \end{cases}
\end{equation}
The constant $C$ is independent of $H,T$, since convolution acts
on the Euclidean norm of the list with the same scalar majorant.

For $s\leqslant T$ the heat formula separates the two linear terms
from the remainder,
\begin{align*}
 A(s)-A^0(s)
 &=e^{-s/100}e^{s\Delta_Y}(A(0)-A^0(0))\\
 &\quad-\mathrm i\int_0^s e^{-(s-s')/100}e^{(s-s')\Delta_Y}
                         (FA^0)(s')\,ds'\\
 &\quad-\mathrm i\int_0^s e^{-(s-s')/100}e^{(s-s')\Delta_Y}
                         \big(F(A-A^0)\big)(s')\,ds'.
\end{align*}
In the identity
\[
 \tfrac12(|A|^2-|A^0|^2)
 =\operatorname{Re}\langle A-A^0,A^0\rangle+\tfrac12|A-A^0|^2,
\]
the last integral and the square satisfy, by the $L^{4/3}$ kernel
bound and H\"older's inequality,
\begin{align*}
 &\left\|\operatorname{Re}\left\langle
  -\mathrm i\int_0^s e^{-(s-s')/100}e^{(s-s')\Delta_Y}
       \big(F(A-A^0)\big)(s')\,ds',A^0(s)\right\rangle
       +\tfrac12|A-A^0|^2\right\|_2\\
 &\qquad\leqslant C\|F(A-A^0)\|_{4/3}+\tfrac12\|A-A^0\|_4^2
 \leqslant C\|F(\zeta)\|\|A-A^0\|_4+\tfrac12\|A-A^0\|_4^2 .
\end{align*}
Extend the first two terms in the formula for $A-A^0$ to the
half-line. Heat contraction and the $L^1$ kernel bound give
\begin{align*}
 &\left\|e^{-s/100}e^{s\Delta_Y}(A(0)-A^0(0))\right\|
 +\left\|\int_0^s e^{-(s-s')/100}e^{(s-s')\Delta_Y}
                 (FA^0)(s')\,ds'\right\|\\
 &\qquad\leqslant C\big(\|A(0)-A^0(0)\|_{2,Y}+\|F(\zeta)\|\big).
\end{align*}
Pairing with $A^0$ on $s>T$ gains the factor
$\sup_{s>T}\|A^0(s)\|_{\infty,Y}\leqslant Ce^{-T/100}$.
It remains to integrate in depth and apply $\mathcal P$.

\medskip\noindent\textbf{The finest layer.}
Since $F$ and $A^0$ are real,
\[
 \operatorname{Re}\left\langle
 -\mathrm i\int_0^s e^{-(s-s')/100}e^{(s-s')\Delta_Y}
       (FA^0)(s')\,ds',A^0(s)\right\rangle=0 .
\]
The initial term gives $\eta+o_H(1)$ after integration and application
of $Q\mathcal D\mathcal P$ by Subsection~\ref{source}.
Thus $F(1/2)=0$, \eqref{free} and \eqref{first} yield
\begin{align*}
 \|\mathcal D F(4)\|&\leqslant \tfrac18\|F(4)\|
 \leqslant C\|\eta\|+o_H(1)+C_H e^{-T/50},\\
 \|Q\mathcal D F(4)-\eta\|
 &\leqslant o_H(1)+C_H e^{-T/100}\\
 &\quad+C\int_{1/2}^4\big(\|F(y)\|+\|A(\cdot,y)-A^0(\cdot,y)\|_4\big)
                        \|A(\cdot,y)-A^0(\cdot,y)\|_4\,dy\\
 &\leqslant C\|\eta\|^2+o_H(1)+C_H e^{-T/100}.
\end{align*}

\medskip\noindent\textbf{The receivers.}
Here $A(0)=A^0(0)$ and $A^0(s,\zeta)=
\chi(\zeta)e^{-s/100}e^{s\Delta_Y}a_H$. By the calculation leading to
\eqref{linear}, the remaining linear term is
\begin{align*}
 &\mathcal P\operatorname{Re}\left\langle
 -\mathrm i\int_0^s e^{-(s-s')/100}e^{(s-s')\Delta_Y}
       (F A^0)(s',\zeta)\,ds',A^0(s,\zeta)\right\rangle\\
 &\quad=\chi(\zeta)^2\mathcal P\left[e^{-s/50}\int_0^s\!\!\int
       \frac{e^{-|Y-Y'|^2/(4(s-s'))}}{4\pi(s-s')}
       F(s',Y',\zeta)\right.\\
 &\hspace{44mm}\left.{}\times\operatorname{Im}\langle
       (e^{s'\Delta_Y}a_H)(Y'),(e^{s\Delta_Y}a_H)(Y)\rangle\,dY'\,ds'\right]\\
 &\quad=\chi(\zeta)^2 K_{\rho_H S\rho_H}F(\zeta).
\end{align*}
By Subsection~\ref{spectral}, for each $d>0$,
\[
 \|K_{\rho_H S\rho_H}-K_S\|
 \leqslant 2d\|S\|_\infty+Cd^{-1/2}\|\rho_H S\rho_H-S\|_2 .
\]
Dominated convergence as $H\to\infty$ followed by $d\downarrow0$
gives convergence in operator norm. Since $\int\chi^2=1$, the
free stress, the change of kernel and the quadratic error give
\begin{align*}
 &\left\|F(\zeta)-F(1/2)-\int_{1/2}^\zeta\chi(y)^2K_S F(y)\,dy\right\|\\
 &\quad\leqslant o_H(1)+C_H e^{-T/100}
       +\|K_{\rho_H S\rho_H}-K_S\|\sup_y\|F(y)\|\\
 &\qquad+C\int_{1/2}^\zeta\big(\|F(y)\|+\|A(\cdot,y)-A^0(\cdot,y)\|_4\big)
                    \|A(\cdot,y)-A^0(\cdot,y)\|_4\,dy\\
 &\quad\leqslant C\|F(1/2)\|^2+o_H(1)+C_H e^{-T/100}
\end{align*}
by \eqref{free}, \eqref{first} and $\|F(1/2)\|\leqslant1$.
In fact, the contribution of the last integral is bounded by
\[
 C\big(C\|F(1/2)\|+o_H(1)+C_H e^{-T/50}\big)^2
 \leqslant C\|F(1/2)\|^2+o_H(1)+C_H e^{-T/25}.
\]
Thus the coefficient of the quadratic term is independent of $H,T$.
Let $f$ solve the linear equation in Subsection~\ref{spectral}
with $f(1/2)=F(1/2)$. Subtraction gives
\begin{align*}
 \|F(\zeta)-f(\zeta)\|
 &\leqslant C\|F(1/2)\|^2+o_H(1)+C_H e^{-T/100}\\
 &\quad+\|K_S\|\int_{1/2}^\zeta\chi(y)^2\|F(y)-f(y)\|\,dy .
\end{align*}
Gronwall's inequality in depth now yields
\[
 \sup_{1/2\leqslant\zeta\leqslant4}
 \big\|F(\zeta)-e^{K_S\int_{1/2}^\zeta\chi^2}F(1/2)\big\|
 \leqslant e^{\|K_S\|}\big(C\|F(1/2)\|^2+o_H(1)+C_H e^{-T/100}\big).
\]
At $\zeta=4$, application of $\mathcal D$ gives
\[
 \|\mathcal D F(4)-L_S F(1/2)\|
 \leqslant C\|F(1/2)\|^2+o_H(1)+C_H e^{-T/100}.
\]

\medskip\noindent\textbf{Return to the channel.}
\begin{lemma}\label{transfer}
For every $\sigma>0$ there is a choice of $H$, followed by $T$,
such that at each wall,
for all sufficiently large perfect squares $N$, all $n$ and both
source parameters in the closed unit ball,
\begin{equation}\label{est}
 \begin{aligned}
 \|F_{i-1}-L_S F_i\|&\leqslant C\|F_i\|^2+\sigma
           &&(1\leqslant i\leqslant n,\ \|F_i\|\leqslant1),\\
 \|F_n\|&\leqslant C\|\eta\|+\sigma,\qquad
 \|QF_n-\eta\|\leqslant C\|\eta\|^2+\sigma .
 \end{aligned}
\end{equation}
Here $\eta$ is the local source parameter and $C$ is independent of
$H,T,N,n,\sigma$. Once $H$ is fixed as below, any sufficiently large
$T$ is admissible. The lower bound on $N$ may depend on $H,T,\sigma$.
\end{lemma}

\begin{proof}
Take $C$ larger than the constants in the three preceding estimates.
First fix $H$ so large that the $o_H(1)$ errors in each estimate
sum to less than $\sigma/4$. With this $H$ fixed, choose $T$ so
large that the exponential tails together with
$(1+\|Q\|)C_H/\sqrt{\log T}$ in \eqref{slow} are less than $\sigma/4$.
Suppose that \eqref{est} fails along a sequence $N\to\infty$, where
$n,i$ and both source parameters may vary. A subsequence has
the same failing inequality at the same wall, convergent parameters
and the strong convergence \eqref{strong}. Boundedness of $\mathcal P$ gives
\[
 F_i\longrightarrow F(1/2),\qquad
 \mathcal D\mathcal P(c_TJ^{(i)}(4))\longrightarrow\mathcal D F(4)
 \quad\text{in }L^2 .
\]
For a receiver $\|F_i\|\leqslant1$ implies $\|F(1/2)\|\leqslant1$.
The strong limits and \eqref{slow} give
\begin{align*}
 &\limsup_{N\to\infty}\big(\|F_{i-1}-L_S F_i\|-C\|F_i\|^2\big)\\
 &\qquad\leqslant \|\mathcal D F(4)-L_S F(1/2)\|-C\|F(1/2)\|^2
      +\frac{C_H}{\sqrt{\log T}}\leqslant \sigma/2 .
\end{align*}
For the finest layer take $i=n+1$. By \eqref{slow} again,
\[
 \limsup_{N\to\infty}\|F_n-\mathcal D F(4)\|
 \leqslant\frac{C_H}{\sqrt{\log T}} .
\]
Since the source parameters converge, the two estimates for the
finest layer yield
\begin{align*}
 \limsup_{N\to\infty}\big(\|F_n\|-C\|\eta\|\big)
 &\leqslant o_H(1)+C_H e^{-T/50}
              +\frac{C_H}{\sqrt{\log T}}\leqslant\sigma/2,\\
 \limsup_{N\to\infty}\big(\|QF_n-\eta\|-C\|\eta\|^2\big)
 &\leqslant o_H(1)+C_H e^{-T/100}
              +\frac{\|Q\| C_H}{\sqrt{\log T}}\leqslant\sigma/2 .
\end{align*}
In each case failure of \eqref{est} would give a lower limit at
least $\sigma$.
This proves \eqref{est} with a single lower bound on $N$ for all $n$.
\end{proof}

\section{Nonuniqueness for the wall layers}\label{proof}

\subsection{Matching the layers at the two walls}

Lemma~\ref{split} gives two directions of summation, from the finest
receiver to the largest for $P$ and in reverse order for $Q$. Each
wall has its own parameter $\eta$, but both parameters enter each $F_i$.

Here $(\cdot,\cdot)$ and $\|\cdot\|$ are the inner product and norm
in real $L^2((0,\infty)\times\mathbb R^2)$. Take $C_0\geqslant3$ larger than the sum in \eqref{powers} and the
constant in \eqref{est}. Fix a real unit vector $v_*$ in the range of
$Q$ and denote the Hilbert space adjoint of $Q$ by $Q^*$. Choose
$\sigma>0$ sufficiently small and a real
$\psi\in C_c^\infty((0,\infty)\times\mathbb R^2)$ such that
\[
 C_0(4C_0^2+6)\sigma<\sqrt{\sigma/C_0}<1,\qquad
 \|\psi-Q^*v_*\|\leqslant\sqrt\sigma/4 .
\]
Prescribe $QF_0=\pm\sigma v_*$, with $+$ at the upper wall
and $-$ at the lower wall. For this $\sigma$, choose $H$ and then
$T>64$ as in Lemma~\ref{transfer}, with
$\operatorname{supp}\psi\subset(0,T)\times\mathbb R^2$.
For large $N$ this support fits in the centered cell at scale $r_0$,
\eqref{est} holds and the error in \eqref{obs} is less than $\sigma/4$
at both walls, uniformly in $n$.

For fixed $n$ the measurements depend continuously on both parameters
by Subsection~\ref{adjacent:stress}. Take the closed ball $\|\eta\|\leqslant4C_0\sigma$
in the range of $Q$ at each wall. Since $4C_0\sigma<\sqrt{\sigma/C_0}$,
\eqref{est} gives on the product of these balls
\[
 \|F_n\|\leqslant (4C_0^2+1)\sigma,\qquad
 \|\eta-QF_n\|\leqslant C_0\|\eta\|^2+\sigma\leqslant2\sigma .
\]
At intermediate scales the estimate requires a bound on $F_i$.
For $1\leqslant i\leqslant n$ let $E_i$ be the radial projection of
$F_{i-1}-L_S F_i$ onto the closed ball of radius $2\sigma$ in space-time
$L^2$. By \eqref{est},
\[
 \|F_i\|\leqslant\sqrt{\sigma/C_0}
 \quad\Longrightarrow\quad
 \|F_{i-1}-L_S F_i\|\leqslant C_0\|F_i\|^2+\sigma\leqslant2\sigma .
\]
In this case $E_i=F_{i-1}-L_S F_i$.
On the product of the two parameter balls define a map whose coordinate
at each wall is
\[
 \eta-QF_n\ \pm\ \sigma L_S^{-n}v_*
       -\sum_{k=1}^n L_S^{k-n-1}QE_k .
\]
All inverse powers act on the range of $Q$. Each coordinate depends
continuously on both parameters and has norm at most
\[
 2\sigma+C_0\sigma+2\sigma\sum_{j=1}^n\|L_S^{-j}Q\|
 \leqslant (2+3C_0)\sigma<4C_0\sigma .
\]
The product is compact and convex since $Q$ has finite rank.
Brouwer's theorem gives a common fixed point.

At the fixed point the projection leaves every error unchanged.
Indeed, descending induction on $i=n,\ldots,0$ gives
\begin{align*}
 PF_i&=L_S^{n-i}PF_n+\sum_{k=i+1}^n L_S^{k-i-1}PE_k,\\
 QF_i&=\pm\sigma L_S^{-i}v_*-\sum_{k=1}^i L_S^{k-i-1}QE_k .
\end{align*}
For $i=n$ the first sum is empty and the second identity is the fixed
point equation. If both identities hold at $i$, then by \eqref{powers},
\begin{align*}
 \|PF_i\|&\leqslant\|L_S^{n-i}P\|\|F_n\|
       +2\sigma\sum_{j=0}^{n-i-1}\|L_S^jP\|
 \leqslant C_0(\|F_n\|+2\sigma),\\
 \|QF_i\|&\leqslant\sigma\|L_S^{-i}Q\|
       +2\sigma\sum_{j=1}^i\|L_S^{-j}Q\|\leqslant3C_0\sigma,\\
 \|F_i\|&\leqslant C_0\big((4C_0^2+1)\sigma+2\sigma\big)+3C_0\sigma
 =C_0(4C_0^2+6)\sigma<\sqrt{\sigma/C_0}.
\end{align*}
Thus for $i\geqslant1$, $E_i=F_{i-1}-L_S F_i$. Substitution gives
\begin{align*}
 PF_{i-1}&=L_S PF_i+PE_i
  =L_S^{n-i+1}PF_n+\sum_{k=i}^n L_S^{k-i}PE_k,\\
 QF_{i-1}&=L_S QF_i+QE_i
  =\pm\sigma L_S^{1-i}v_*-\sum_{k=1}^{i-1}L_S^{k-i}QE_k .
\end{align*}
This proves both identities for the actual stresses at the two walls.
At $i=0$, $QF_0=\pm\sigma v_*$ and $\|F_0\|\leqslant\sqrt\sigma$.
Consequently,
\[
 \pm(\psi,F_0)
 \geqslant\pm(v_*,QF_0)
        -\|\psi-Q^*v_*\|\|F_0\|\geqslant\sigma-\tfrac{\sqrt\sigma}4\sqrt\sigma
        =3\sigma/4 .
\]
Using \eqref{obs} with the sign convention of Subsection~\ref{uniform} gives
\begin{equation}\label{gap}
 \pm\int\psi(s,Y) W^{(0)}(s,Y,1/2)\,dY\,ds\geqslant\sigma/2
\end{equation}
at the respective walls.

\subsection{Nonuniqueness for a common initial velocity}

Let $v_n$ denote the solution at the fixed point in the original
variables $x=(x_H,z)$, with $\nabla=(\nabla_H,\partial_z)$ and
$\Delta=\Delta_H+\partial_z^2$. At the lower wall, depth increases
upwards and $w$ changes sign. Thus at the respective walls,
\[
 W^{(0)}(s,Y,1/2)=\tfrac1{10}\operatorname{div}_Y
    \int_{1-5Nr_0}^1v_n(r_0^2s,r_0Y,\pm z)\,dz .
\]
Here $r_0\operatorname{div}_H=\operatorname{div}_Y$. Integrating by
parts in $Y$ in \eqref{gap} and adding the inequalities yields
\[
 \sigma\leqslant-\frac1{10}\int\nabla_Y\psi\cdot
 \int_{1-5Nr_0}^1
 \big(v_n(r_0^2s,r_0Y,z)-v_n(r_0^2s,r_0Y,-z)\big)\,dz\,dY\,ds .
\]
At fixed $N$ this volume integral is continuous under weak space-time
$L^2$ convergence.

For every choice of parameters in the two balls, the source bound
in Subsection~\ref{profiles} and disjointness give
\[
 \|v_n(0)-U_0\|_2^2\leqslant Cr_{n+1}+2\sum_{i>n}\|V_i\|_2^2
 \leqslant Cr_{n+1}\longrightarrow0 .
\]
By Proposition~\ref{prop:restart} a subsequence converges to a global
Leray--Hopf weak solution $u$ from $U_0$, strongly in space-time $L^2$ on
bounded intervals and weakly in $L^2$ at every time. The gradients
and vertical velocities converge weakly in space-time $L^2$.
For the fixed points, the volume integral retains its lower bound
$\sigma$ in the limit. Since $\psi$ vanishes outside $0<s<T$,
averaging in $s$ gives, for some $s\in(0,T)$ and
$t_0=r_0^2s<r_0^2T<T_*$,
\[
 -\int\nabla_Y\psi(s,Y)\cdot
 \int_{1-5Nr_0}^1
 \big(u(t_0,r_0Y,z)-u(t_0,r_0Y,-z)\big)\,dz\,dY
 \geqslant\frac{10\sigma}{T}.
\]
Since $\int\nabla_Y\psi(s,Y)\,dY=0$, the odd part of $u(t_0)$ has
a nonzero horizontal frequency.
Reflection multiplies the $m$th vertical mode by $(-1)^m$, as
\[
 \cos\!\left(\frac{m\pi(1-z)}2\right)
 =(-1)^m\cos\!\left(\frac{m\pi(1+z)}2\right).
\]
Hence there exists a normalized real Fourier mode $e$ of nonzero
horizontal frequency and odd vertical index with
\[
 (v_n(t_0),e)\longrightarrow(u(t_0),e)>a>0 .
\]
Reflection in $z$ interchanges the two sources and fixes the receivers.
By \eqref{eq:diagnostic} and the pressure equation,
\[
 w[u(t,\cdot,-\,\cdot\,)](x_H,z)=-w[u](t,x_H,-z),\qquad
 p_{\mathrm s}=(-\Delta_H)^{-1}\operatorname{div}_H\operatorname{div}_H
         \overline{u\otimes u}
\]
with $p_{\mathrm s}$ unchanged under reflection. Join the pair of source parameters
to its interchange by a line segment in the product of the balls.
By smooth uniqueness the other endpoint gives the reflected solution.
For all large $n$ in the subsequence,
\[
 \big(v_n(t_0,\cdot,-\,\cdot\,),e\big)=-(v_n(t_0),e)<-a<a<(v_n(t_0),e).
\]
By Subsection~\ref{uniform} the coefficient varies continuously along
the segment. Fix $t_0,e,a$ as above. For each $\lambda\in[-a,a]$ and
each sufficiently large $n$ of this subsequence, choose a point on
the segment with coefficient $\lambda$. For the corresponding solutions,
again denoted by $v_n$, a further subsequence depending on $\lambda$
satisfies
\[
 v_n(0)\longrightarrow U_0\quad\text{in }L^2,\qquad
 v_n(t_0)\rightharpoonup u_\lambda(t_0)\quad\text{in }L^2,\qquad
 (u_\lambda(t_0),e)=\lim_n(v_n(t_0),e)=\lambda .
\]
The estimate at time zero gives $u_\lambda(0)=U_0$ for every choice
of the points and the subsequence. For $-a$ take the reflections of the
sequence for $a$ along the same subsequence. Then
\[
 u_{-a}(t,x_H,z)=u_a(t,x_H,-z),\qquad
 \overline{u_{-a}\otimes u_{-a}}=\overline{u_a\otimes u_a},
\]
so the pressures agree.

Proposition~\ref{prop:restart} gives the energy equality from zero
and smoothness for $t>0$. By forward and backward uniqueness,
\[
 u_\lambda(t)=u_\mu(t)\quad(t>0)
 \quad\Longrightarrow\quad
 \lambda=(u_\lambda(t_0),e)=(u_\mu(t_0),e)=\mu .
\]
Lemma~\ref{lem:datum} gives the properties of the datum
and the lower bound for the distance to it in the endpoint norm.

\medskip\noindent\textbf{Separation before $t_0$.}
Write $\delta(z)=1-|z|$ and let $|x_H|$ denote distance to zero
on the torus. In physical units the three lengths in the denominator
of \eqref{point} are $\sqrt{t+r_{n+1}^2}$, $|x_H|$ and $\delta(z)/(10N)$.
Replacing $\sqrt{t+r_{n+1}^2}$ by $\sqrt t$ weakens both bounds.
On every closed subinterval of $(0,T_*]$ the resulting pointwise
constraints on $(u,\nabla u,w)$ define a closed convex subset of
space-time $L^2$. Weak closedness and Proposition~\ref{prop:restart}
give the bounds almost everywhere in the limit. By smoothness, every
member of the family satisfies
\begin{equation}\label{phys}
 |u|+\sqrt t|\nabla u|\leqslant
 \frac{C}{\sqrt N(\sqrt t+|x_H|+\delta(z)/(10N))},
 \qquad |w|\leqslant\frac C{\sqrt t+|x_H|}.
\end{equation}
In particular,
\[
 \|\nabla_Hu\|_\infty\leqslant\frac C{\sqrt N\,t},
 \qquad \|\delta\partial_z u\|_\infty\leqslant C\sqrt{N/t}.
\]
For $v=u_\lambda-u_\mu$, apply the one-dimensional Hardy inequality
on each half-column from the wall where $w[v]=0$. Summing the squares
and using horizontal Parseval gives
\[
 \|w[v]/\delta\|_2\leqslant2\|\partial_z w[v]\|_2
 =2\|\operatorname{div}_Hv\|_2\leqslant2\|\nabla_Hv\|_2 .
\]
In the difference equation, $\operatorname{div}_H\bar v=0$ eliminates
the pressure upon testing by $v$. The transport term vanishes since
\[
 \int_\Omega(u_\lambda,w[u_\lambda])\cdot\nabla |v|^2
 =-\int_\Omega(\operatorname{div}_H u_\lambda+\partial_z w[u_\lambda])|v|^2
 =0 .
\]
It follows that
\begin{align*}
 \tfrac12\partial_t\|v\|_2^2+\|\nabla v\|_2^2
 &=-\big(v\cdot\nabla_Hu_\mu+w[v]\partial_z u_\mu,v\big)\\
  &\leqslant\|\nabla_Hu_\mu\|_\infty\|v\|_2^2
   +\|w[v]/\delta\|_2\|\delta\partial_z u_\mu\|_\infty\|v\|_2\\
  &\leqslant \|\nabla_Hu_\mu\|_\infty\|v\|_2^2
     +2\|\delta\partial_z u_\mu\|_\infty\|\nabla_Hv\|_2\|v\|_2\\
 &\leqslant\tfrac12\|\nabla v\|_2^2+CNt^{-1}\|v\|_2^2 .
\end{align*}
Thus $\partial_t(t^{-2CN}\|v(t)\|_2^2)\leqslant0$. Integration from
$t$ to $t_0$ yields
\[
 |\lambda-\mu|=|(v(t_0),e)|\leqslant\|v(t_0)\|_2
 \leqslant(t_0/t)^{CN}\|v(t)\|_2 ,
\]
with $C$ independent of $N,\lambda,\mu$.

\subsection{Estimates in mixed norms}

\noindent\textbf{The endpoint norm.}
The bound for $|u|$ in \eqref{phys} holds also at $t=0$ by the disjoint
vertical supports in \eqref{data}. For $0\leqslant t\leqslant T_*$,
\begin{align*}
 |u|>\alpha
 &\ \Longrightarrow\quad
 |x_H|\leqslant C/(\sqrt N\alpha),\quad
 \delta(z)\leqslant C\sqrt N/\alpha,\\
 |\{|u|>\alpha\}|
 &\leqslant \frac C{N\alpha^2}\frac{\sqrt N}{\alpha}
 =CN^{-1/2}\alpha^{-3} .
\end{align*}
Consequently,
\[
 \sup_{0\leqslant t\leqslant T_*}\|u(t)\|_{L^{3,\infty}}
 \leqslant CN^{-1/6}.
\]
Since the constant is independent of $N$ and of the solution,
the weak $L^3$ bound can be made arbitrarily small by increasing $N$.

For the column integral, take the scalar product of \eqref{eq:pe}
with $u/(|u|^2+\varepsilon^2)^{1/2}$. Since
\[
 \Delta (|u|^2+\varepsilon^2)^{1/2}
 -\frac{u\cdot\Delta u}{(|u|^2+\varepsilon^2)^{1/2}}
 =\frac{(|u|^2+\varepsilon^2)|\nabla u|^2-\tfrac14\big|\nabla(|u|^2)\big|^2}
 {(|u|^2+\varepsilon^2)^{3/2}}\geqslant0 ,
\]
it follows that
\[
 (\partial_t-\Delta+u\cdot\nabla_H+w\partial_z)
     (|u|^2+\varepsilon^2)^{1/2}
 \leqslant -\frac{u\cdot\nabla_Hp_{\mathrm s}}{(|u|^2+\varepsilon^2)^{1/2}}
 \leqslant|\nabla_Hp_{\mathrm s}|.
\]
The Neumann condition removes the vertical diffusion after integration
in $z$. Since $w=0$ at both walls,
\[
 \int w\partial_z(|u|^2+\varepsilon^2)^{1/2}\,dz
 =\int(\operatorname{div}_Hu)(|u|^2+\varepsilon^2)^{1/2}\,dz .
\]
Using $|\nabla_H(|u|^2+\varepsilon^2)^{1/2}|\leqslant|\nabla_Hu|$
and letting $\varepsilon\downarrow0$ gives in distributions
\[
 (\partial_t-\Delta_H)\|u\|_{1,z}
 \leqslant C\int|u||\nabla_Hu|\,dz+2|\nabla_Hp_{\mathrm s}| .
\]
By \eqref{phys},
\begin{align*}
 \int|u||\nabla_Hu|\,dz
 &\leqslant\frac{C}{N\sqrt t}
   \int\frac{dz}{(\sqrt t+|x_H|+\delta(z)/(10N))^2}
  \\
  &\leqslant\frac{C}{\sqrt t}\int_0^\infty
  \frac{dy}{(\sqrt t+|x_H|+y)^2}
  =\frac C{\sqrt t(\sqrt t+|x_H|)},\\
 \left\|\int|u||\nabla_Hu|\,dz\right\|_{4,H}
 &\leqslant Ct^{-3/4}\left(\int_0^\infty
       \frac{y\,dy}{(1+y)^4}\right)^{1/4}
 \leqslant Ct^{-3/4}.
\end{align*}
Taking the horizontal divergence after vertical averaging gives
$-\Delta_Hp_{\mathrm s}=\operatorname{div}_H\operatorname{div}_H\overline{u\otimes u}$.
By the $L^4$ bound for the horizontal double Riesz transforms,
\[
 2\|\nabla_Hp_{\mathrm s}\|_{4,H}
 \leqslant 2C\|\nabla_H\overline{u\otimes u}\|_{4,H}
 \leqslant C\left\|\int |u||\nabla_Hu|\,dz\right\|_{4,H}
 \leqslant Ct^{-3/4}.
\]

Comparing with the horizontal heat evolution from $0<t'<t\leqslant T_*$
and applying the $L_H^4$ to $L_H^\infty$ heat bound to the two terms gives
\begin{align*}
 \|u(t)\|_X
 &\leqslant\big\|e^{(t-t')\Delta_H}\|u(t')\|_{1,z}\big\|_{\infty,H}
   +C\int_{t'}^t (t-y)^{-1/4}
   \left(\left\|\int|u||\nabla_Hu|\,dz\right\|_{4,H}
           +2\|\nabla_Hp_{\mathrm s}\|_{4,H}\right)(y)\,dy\\
 &\leqslant\big\|e^{(t-t')\Delta_H}\|u(t')\|_{1,z}\big\|_{\infty,H}
   +C\int_{t'}^t(t-y)^{-1/4}y^{-3/4}\,dy .
\end{align*}
For $0<t'<t/2$, horizontal heat smoothing gives
\begin{align*}
 \big\|e^{(t-t')\Delta_H}\|u(t')\|_{1,z}\big\|_{\infty,H}
 &\leqslant\|U_0\|_X+Ct^{-1/2}
   \big\|\|u(t')\|_{1,z}-\|U_0\|_{1,z}\big\|_{2,H}\\
 &\leqslant\|U_0\|_X+Ct^{-1/2}\sqrt{2}\|u(t')-U_0\|_2 .
\end{align*}
Letting $t'\downarrow0$ at fixed $t$ and using the strong $L^2$ trace
and Lemma~\ref{lem:datum} yields
\[
 \|u(t)\|_X\leqslant\|U_0\|_X+C\int_0^1(1-y)^{-1/4}y^{-3/4}\,dy
 \leqslant C\sqrt N .
\]

To estimate the gradient, take $0<t'<t''\leqslant t\leqslant T_*$.
On $[t',t'']$ the solution is smooth and \eqref{eq:pe} gives
\[
 \frac{d}{dy}\big(e^{(t''-y)\Delta}u(y)\big)
 =-e^{(t''-y)\Delta}\Prh\big[(u\cdot\nabla_H)u+w\partial_z u\big](y).
\]
Since $\Prh u(t')=u(t')$, integration and \eqref{eq:projected-bounds}
give, by \eqref{phys} and the preceding bound,
\begin{align*}
 \|\nabla u(t'')\|_X
 &\leqslant\frac{C\|u(t')\|_X}{\sqrt{t''-t'}}
   +C\int_{t'}^{t''}\frac{(\|u(y)\|_\infty+\|w(y)\|_\infty)
                         \|\nabla u(y)\|_X}{\sqrt{t''-y}}\,dy\\
 &\leqslant\frac{C\sqrt N}{\sqrt{t''-t'}}
   +C\int_{t'}^{t''}\frac{\|\nabla u(y)\|_X}{\sqrt{t''-y}\sqrt y}\,dy .
\end{align*}
The integral term satisfies
\begin{align*}
 &\sqrt{t''-t'}\int_{t'}^{t''}
 \frac{\|\nabla u(y)\|_X}{\sqrt{t''-y}\sqrt y}\,dy\\
 &\qquad\leqslant
 \sqrt{\frac{t-t'}{t'}}\sup_{t'<y\leqslant t}\sqrt{y-t'}\|\nabla u(y)\|_X
 \int_{t'}^{t''}\frac{dy}{\sqrt{(t''-y)(y-t')}} .
\end{align*}
The substitution $y=t'+(t''-t')\sin^2 s$ gives
\[
 \int_{t'}^{t''}\frac{dy}{\sqrt{(t''-y)(y-t')}}=
 2\int_0^{\pi/2}ds=\pi .
\]
Taking the supremum in $t''$ gives
\[
 \sup_{t'<y\leqslant t}\sqrt{y-t'}\|\nabla u(y)\|_X
 \leqslant C\sqrt N+C\pi\sqrt{\frac{t-t'}{t'}}
       \sup_{t'<y\leqslant t}\sqrt{y-t'}\|\nabla u(y)\|_X .
\]
Fix $t'/t$ sufficiently close to one that $C\pi\sqrt{(t-t')/t'}\leqslant1/2$.
Absorption and evaluation at $y=t$ give
\[
 \sqrt t\|\nabla u(t)\|_X
 \leqslant (1-t'/t)^{-1/2}
 \sup_{t'<y\leqslant t}\sqrt{y-t'}\|\nabla u(y)\|_X
 \leqslant 2C(1-t'/t)^{-1/2}\sqrt N\leqslant C\sqrt N .
\]

\medskip\noindent\textbf{Continuity at the initial time.}
The case $q=\infty$ calls for convergence uniform in height at each
$x_H\ne0$. For $0<y<t\leqslant T_*$, \eqref{phys} gives
\begin{align*}
 |(u,w)\cdot\nabla u|(y)
 &\leqslant\frac C{\sqrt y(\sqrt y+|x_H|)^2}
 \leqslant\frac{Cy^{-3/4}}{(\sqrt y+|x_H|)^{3/2}},\\
 |\overline{u\otimes u}(y)|
 &\leqslant\frac{C}{2N}\int
 \frac{dz}{(\sqrt y+|x_H|+\delta(z)/(10N))^2}
 \leqslant\frac C{\sqrt y+|x_H|}.
\end{align*}
The kernel proof of \eqref{ker} applies on the physical torus with
lengths $\sqrt y$ and $\sqrt t$, since $\sqrt t\leqslant\sqrt y+\sqrt{t-y}$
and, for fixed $T$ and sufficiently large $N$,
$T_*=4T^2/N^4\leqslant1/100$.
For $0<t'<t$ the heat formula reads
\begin{align*}
 u(t)-e^{(t-t')\Delta}u(t')
 &=-\int_{t'}^t e^{(t-y)\Delta}
      \big((u,w)\cdot\nabla u\big)(y)\,dy\\
 &\quad+\int_{t'}^t e^{(t-y)\Delta_H}(\mathrm{Id}-\Prh)
          \operatorname{div}_H\overline{u\otimes u}(y)\,dy .
\end{align*}
For the first integral use vertical contraction and \eqref{ker} with
$j=0$ and weight exponent $3/2$. For the second use the projected kernel
with $j=1$ and weight exponent one. Heat smoothing and the strong $L^2$
trace give, on letting $t'\downarrow0$,
\begin{align*}
 |u(t)-e^{t\Delta}U_0|
 &\leqslant \frac C{(\sqrt t+|x_H|)^{3/2}}\int_0^t y^{-3/4}\,dy
     +\frac C{\sqrt t+|x_H|}\int_0^t(t-y)^{-1/2}\,dy\\
 &\leqslant \frac{Ct^{1/4}}{(\sqrt t+|x_H|)^{3/2}}
            +\frac{C\sqrt t}{\sqrt t+|x_H|}.
\end{align*}
Fix $N$ and $x_H\ne0$. Only finitely many layers meet the ball
of radius $|x_H|/2$ about $x_H$. The heat evolution of their smooth
sum converges uniformly to that sum. The remaining layers lie at
horizontal distance at least $|x_H|/2$. By the Gaussian bound and
Cauchy--Schwarz their total contribution at $x_H$ is at most
\[
 Ct^{-3/4}e^{-c|x_H|^2/t}
 \left(\sum_{i\geqslant0}\|V_i\|_2^2\right)^{1/2}
 =Ct^{-3/4}e^{-c|x_H|^2/t}\|U_0\|_2\longrightarrow0 .
\]
Thus $\|u(t,x_H,\cdot)-U_0(x_H,\cdot)\|_{\infty,z}\to0$.

For $1<q<\infty$, \eqref{phys} gives for $x_H\ne0$ and $0\leqslant t\leqslant T_*$,
\[
 \|u(t,x_H,\cdot)\|_{q,z}^q\leqslant
 C_{N,q}\int_0^\infty (|x_H|+y)^{-q}\,dy
 \leqslant C_{N,q}|x_H|^{1-q}.
\]
Together with the column bound for $q=1$ and \eqref{phys} for $q=\infty$,
this gives for $2/p+1/q>1$,
\[
 \|u(t,x_H,\cdot)-U_0(x_H,\cdot)\|_{q,z}^p
 \leqslant C_{N,p,q}|x_H|^{p(1/q-1)},\qquad p(1/q-1)>-2 .
\]
Dominated convergence now gives the strong trace in $L_H^pL_z^q$,
and smoothness gives continuity at positive times. This completes the proof of
Theorem~\ref{main}.\hfill$\square$

\subsection{Motion near the walls}\label{walls}

At the upper wall fix a receiver $i\leqslant n$ and return to the
variables of \eqref{eqs}, with $\partial_1=\partial_{Y_1}$. Both
estimates use the amplitudes of \S\ref{intro:wall-data} through
\[
 \varphi(Y)=\sum_k |a_{H,k}(Y)|^2 .
\]
Since $\varphi$ is compactly supported and nonzero,
$\|\partial_1\varphi\|_2>0$.

\medskip\noindent\textbf{The horizontal gradient.}
Integrate in $Y$ and $1/2<\zeta<4$. By \eqref{square},
\begin{align*}
 \int \partial_1 U^{(i)}(0)\cdot U^{(i)}(0)\partial_1\varphi
  &=-\tfrac12\int |U^{(i)}(0)|^2\partial_{11}\varphi\\
  &=-\tfrac14\int\varphi\,\partial_{11}\varphi\,dY+O_H(N^{-1/2})\\
  &=\tfrac14\|\partial_1\varphi\|_2^2+O_H(N^{-1/2}).
\end{align*}
Test the first equation of \eqref{eqs} by
$-\partial_1(U^{(i)}(0)\partial_1\varphi)$ extended by zero outside this strip.
It has zero vertical mean by \eqref{data}, so the pressure drops out.
Its derivatives in $Y,Z$ up to order two are uniformly bounded since
$\partial_Z=-N^{-1}\partial_\zeta$ and $n_k<2N$. Write the transport as
\[
 N^{-1/2}U^{(i)}\cdot\nabla_Y U^{(i)}+W^{(i)}\partial_Z U^{(i)}
 =N^{-1/2}\operatorname{div}_Y\big(U^{(i)}\otimes U^{(i)}\big)
  +\partial_Z\big(W^{(i)}U^{(i)}\big).
\]
Moving the derivatives in the diffusion and both fluxes onto the test
and applying \eqref{point} gives, for $0<s\leqslant1$,
\begin{align*}
 &\left|\int \partial_1(U^{(i)}(s)-U^{(i)}(0))\cdot U^{(i)}(0)\partial_1\varphi\right|\\
 &\quad\leqslant C_H\int_0^s\int_{|Y|\leqslant H^2}\int_{1/2}^4
 \big(|U^{(i)}|+N^{-1/2}|U^{(i)}|^2+|W^{(i)}U^{(i)}|\big)\,d\zeta\,dY\,ds'\\
 &\leqslant C_H\int_0^s(1+(s')^{-1/2})\,ds'\leqslant C_H\sqrt s .
\end{align*}
Combining these two estimates yields
\[
 \int\partial_1 U^{(i)}(s)\cdot U^{(i)}(0)\partial_1\varphi
 \geqslant\tfrac14\|\partial_1\varphi\|_2^2-C_H(N^{-1/2}+\sqrt s).
\]
For $e^{t\Delta}U_0$ the same test works at every scale $i\geqslant0$,
since the initial velocity on the strip is unchanged. Only the diffusion
term remains, and the rescaled heat evolution has column norm at most
$\|U_0\|_X/(10\sqrt N)$ by contraction over the full depth. Consequently
\[
 \tfrac14\|\partial_1\varphi\|_2^2-C_H(N^{-1/2}+s)
 \leqslant\frac{C_H r_i}{10\sqrt N}
           \|\nabla_H e^{r_i^2s\Delta}U_0\|_X .
\]

\medskip\noindent\textbf{The vertical velocity.}
Along any sequence $N\to\infty$ take the subsequence in
Subsection~\ref{limit}. Subtracting the values of $W$ at depths $4$
and $1/2$ in \eqref{phase} eliminates the stress above the receiver.
Since $A(0,Y,\zeta)=\chi(\zeta)a_H(Y)$ and
$\|W(s,\zeta)\|_\infty\leqslant C_H/\sqrt s$, the heat formula gives
\begin{align*}
 \|A(s,\zeta)-A(0,\zeta)\|_{2,Y}
 &\leqslant s\|(\Delta_Y-1/100)A(0,\zeta)\|_{2,Y}\\
 &\quad+\int_0^s\|W(s',\zeta)\|_\infty\|A(s',\zeta)\|_{2,Y}\,ds'\\
 &\leqslant C_H\left(s+\int_0^s(s')^{-1/2}\,ds'\right)\leqslant C_H\sqrt s
\end{align*}
uniformly on the strip, by smoothness of the profiles and the uniform
$L^2_Y$ bound on $A$. Since $\int\chi^2=1$,
\begin{align*}
 \left\|\int_{1/2}^4|A(s,\zeta)|^2\,d\zeta-\varphi\right\|_{1,Y}
 &\leqslant\int_{1/2}^4\|A(s,\zeta)-A(0,\zeta)\|_{2,Y}
 \big(\|A(s,\zeta)\|_{2,Y}+\|A(0,\zeta)\|_{2,Y}\big)\,d\zeta\\
 &\leqslant C_H\sqrt s .
\end{align*}
Moreover,
\[
 \|(e^{(s-s')\Delta_Y}-\mathrm{Id})\partial_{11}\varphi\|_\infty
 \leqslant(s-s')\|\Delta_Y\partial_{11}\varphi\|_\infty .
\]
Substitution into \eqref{phase} yields
\begin{align*}
 \int \varphi\big(W(s,4)-W(s,1/2)\big)\,dY
 &=-\tfrac12\int_0^s\int
 \big(e^{(s-s')\Delta_Y}\partial_{11}\varphi\big)
 \int_{1/2}^4|A(s',\zeta)|^2\,d\zeta\,dY\,ds'\\
 &=-\tfrac s2\int\varphi\,\partial_{11}\varphi\,dY
   +O_H\left(\int_0^s(\sqrt{s'}+s-s')\,ds'\right)\\
 &=\tfrac s2\|\partial_1\varphi\|_2^2+O_H(s^{3/2}).
\end{align*}

Choose $0<s_0<1$ so small that the error in the last line is at most
$\tfrac s4\|\partial_1\varphi\|_2^2$ for $0<s\leqslant s_0$ and
$C_H\sqrt{s_0}<\tfrac18\|\partial_1\varphi\|_2^2$ in the horizontal
estimate. For $s_0/64\leqslant s\leqslant s_0$ and all large $N$,
uniformly in the receiver and the source parameters,
\begin{align*}
 c_H
 &\leqslant\int\partial_1 U^{(i)}(s)\cdot U^{(i)}(0)\partial_1\varphi
 =-\int U^{(i)}(s)\cdot\partial_1\big(U^{(i)}(0)\partial_1\varphi\big),\\
 c_Hs
 &\leqslant\int\varphi\big(W^{(i)}(s,4)-W^{(i)}(s,1/2)\big)\,dY
 =-\sqrt N\int\nabla_Y\varphi\cdot\int_{1/2}^4 U^{(i)}(s,\zeta)\,d\zeta\,dY .
\end{align*}
The last equality follows from \eqref{eqs}. Failure of the second bound
along a sequence would contradict the expansion for $W$ by taking a
convergent subsequence of the times and using local uniform convergence
at both depths. For fixed $N,i,s$ the two right hand sides are weakly
continuous linear functionals of the velocity in $L^2$, since the initial
field on the strip is the same for every $n\geqslant i$. Hence both
bounds pass as $n\to\infty$ to each solution and, by linearity, to the
arithmetic mean of any two solutions. For $0<t\leqslant s_0r_0^2$
choose $i$ so that
\[
 s_0r_{i+1}^2<t\leqslant s_0r_i^2,\qquad
 s_0/64<t/r_i^2=s\leqslant s_0 .
\]
Taking norms in the scaled variables over the full channel gives
\[
 c_H\leqslant C_H\|\nabla_Y U^{(i)}(s)\|_{L^\infty_Y L^1_\zeta}
 =\frac{C_Hr_i}{10\sqrt N}\|\nabla_Hu(t)\|_X,\qquad
 c_Hs\leqslant2\|\varphi\|_1\|W^{(i)}(s)\|_\infty
 =\frac{r_i}{5}\|\varphi\|_1\|w(t)\|_\infty .
\]
Since $\sqrt t=r_i\sqrt s$, these bounds imply
\[
 \sqrt t\,\|\nabla_Hu(t)\|_X\geqslant c_H\sqrt{Ns}\geqslant c\sqrt N,\qquad
 \sqrt t\,\|w(t)\|_\infty\geqslant c_Hs^{3/2}\geqslant c,
\]
since $s\geqslant s_0/64$. This proves \eqref{motion}. Taking $s_0$ small
and $N$ large in the heat estimate gives, on the same time interval,
\[
 c_H\sqrt N\leqslant\sqrt t\,\|\nabla_H e^{t\Delta}U_0\|_X
 \leqslant\sqrt t\,\|\nabla e^{t\Delta}U_0\|_X
 \leqslant C\|U_0\|_X\leqslant C_H\sqrt N ,
\]
where the upper bound follows by differentiating the reflected Gaussian.
This proves Proposition~\ref{prop:motion}.\hfill$\square$

\medskip\noindent\textbf{The vertical velocity in weak $L^3$.}
For the remark following Proposition~\ref{prop:motion}, recall from
the proof of Lemma~\ref{lem:datum} that $V_i$ and $w[V_i]$ are
bounded by $C_H/(\sqrt N\,r_i)$. Both are supported
in two layers of thickness $30Nr_i$ over a horizontal set of area
at most $C_Hr_i^2$. The layers for different $i$ are disjoint. Thus, for $\alpha>0$,
\[
 \big|\{|(U_0,w[U_0])|>\alpha\}\big|
 \leqslant C_H N\sum_{r_i\leqslant C_H/(\sqrt N\,\alpha)}r_i^3
 \leqslant C_HN^{-1/2}\alpha^{-3}.
\]
This and \eqref{thm:bounds} give the asserted upper bound.

For the lower bound, recall that $\chi$ is compactly supported in
$(1,4)$. At any depth where $\chi$ vanishes, the integral equation
in Subsection~\ref{limit} gives
\[
 \|A(s,\zeta)\|_{2,Y}
 \leqslant C_H\int_0^s(s')^{-1/2}\|A(s',\zeta)\|_{2,Y}\,ds'.
\]
Since $\int_0^s(s')^{-1/2}\,ds'=2\sqrt s$, Gronwall's inequality
gives $A(s,\zeta)=0$. By \eqref{phase}, $J$ and hence $W$ are
constant in depth on each of $[1/2,1]$ and
$[\max\operatorname{supp}\chi,4]$. For $\zeta'$ in the
first interval and $\zeta$ in the second,
\begin{align*}
 \int\varphi\big(W(s,\zeta)-W(s,\zeta')\big)\,dY
 &=\int\varphi\big(W(s,4)-W(s,1/2)\big)\,dY\\
 &=\tfrac s2\|\partial_1\varphi\|_2^2+O_H(s^{3/2}).
\end{align*}
The convergence of $W^{(i)}$ in Subsection~\ref{limit} is uniform
on the support of $\varphi$ for $1/2\leqslant\zeta\leqslant4$ and
$s_0/64\leqslant s\leqslant s_0$ along the extracted subsequence.
Thus for all receivers and all sufficiently large $N$, uniformly
in the two depths and in $s$,
\begin{align*}
 c_Hs&\leqslant\int\varphi\big(W^{(i)}(s,\zeta)-W^{(i)}(s,\zeta')\big)\,dY\\
 &=-\sqrt N\int\nabla_Y\varphi\cdot
                \int_{\zeta'}^\zeta U^{(i)}(s,y)\,dy\,dY .
\end{align*}
Indeed, a sequence violating this estimate would have a subsequence
to which the preceding expansion applies. For fixed $N,i,s$ the
last expression is a bounded linear functional of the horizontal
velocity in $L^2$ at time $r_i^2s$. Thus the inequality passes to
each solution of Theorem~\ref{main} by weak convergence as $n\to\infty$.

Given $0<t\leqslant s_0r_0^2$, choose $i$ with
$s=t/r_i^2\in[s_0/64,s_0]$. Integrating in both depths, using
$\operatorname{supp}\varphi\subset\{|Y|\leqslant H^2\}$ and applying
\eqref{phys} gives
\begin{align*}
 c_H&\leqslant
 \int_{|Y|\leqslant H^2}\int_{1/2}^4 |W^{(i)}(s,Y,y)|\,dy\,dY,\\
 \|W^{(i)}(s)\|_\infty&=\tfrac{r_i}{10}\|w(t)\|_\infty
 \leqslant Cr_i/\sqrt t=C/\sqrt s\leqslant C_H .
\end{align*}
Splitting the integral at level $\alpha>0$ yields
\[
 c_H\leqslant C_H\alpha+C_H|\{|W^{(i)}|>\alpha\}|.
\]
Fix $\alpha$ with $C_H\alpha\leqslant c_H/2$. Since
$W^{(i)}=r_iw/10$ and the absolute Jacobian of
$(Y,\zeta)\mapsto(x_H,z)$ is $10Nr_i^3$,
\[
 |\{|w(t)|>10\alpha/r_i\}|=10Nr_i^3|\{|W^{(i)}|>\alpha\}|
 \geqslant c_HNr_i^3 .
\]
Consequently,
\[
 \|w(t)\|_{L^{3,\infty}}
 \geqslant \frac{10\alpha}{r_i}
        \big|\{|w(t)|>10\alpha/r_i\}\big|^{1/3}
 \geqslant \frac{10\alpha}{r_i}(c_HNr_i^3)^{1/3}
 \geqslant cN^{1/3} . \qquad\square
\]

\bookmarksetup{startatroot}
\section*{Acknowledgments}
We thank GPT-6 Pro, GPT-6.2 Astra, and GPT-6.3 Astra, whose continued
help made it possible to bring these results to light.

\bookmarksetup{startatroot}

\end{document}